\documentclass[12pt]{amsart}
\usepackage{mathrsfs}
\usepackage{amsmath,amssymb,amsthm,amscd}
\usepackage{array}
\usepackage[mathscr]{eucal}
\usepackage{xcolor}
\usepackage{mathtools}
\usepackage{verbatim}
\usepackage{graphicx}
\usepackage{tikz}
\usetikzlibrary{arrows,positioning,shapes.geometric,calc}
\definecolor{myblue}{RGB}{31,78,121}
\definecolor{myred}{RGB}{176,58,46}
\definecolor{mygreen}{RGB}{30,132,73}
\definecolor{myamber}{RGB}{185,119,14}
\definecolor{mypurple}{RGB}{108,52,131}
\definecolor{mygray}{RGB}{93,109,126}
\usepackage[
top=3.0cm,
bottom=2.0cm,
inner=2.5cm,
outer=3.5cm,
marginparsep=0pt,
marginparwidth=0pt
]{geometry}
\usepackage{microtype}
\usepackage{cite}
\usepackage[colorlinks, linkcolor=red, anchorcolor=blue, citecolor=blue]{hyperref}
\makeatletter
\renewcommand{\@biblabel}[1]{[#1]}
\makeatother

\theoremstyle{plain}
\newtheorem{thm}{Theorem}[section]
\newtheorem{lem}[thm]{Lemma}
\newtheorem{prop}[thm]{Proposition}
\newtheorem{corr}[thm]{Corollary}
\newtheorem{con}[thm]{Conjecture}

\newtheorem{hypH}{Hypothesis}

\theoremstyle{definition}
\newtheorem{defn}[thm]{Definition}
\newtheorem{exa}[thm]{Example}
\theoremstyle{remark}
\newtheorem{rem}[thm]{Remark}

\newenvironment{thmrestate}[1]
{%
  \begingroup
  \renewcommand{\thethm}{\ref{#1}}%
  \renewcommand{\theHthm}{restate.#1}%
  \begin{thm}%
}
{%
  \end{thm}%
  \addtocounter{thm}{-1}%
  \endgroup
}

\DeclareMathOperator{\spt}{spt}
\DeclareMathOperator{\dist}{dist}

\DeclareMathOperator{\Sing}{Sing}
\DeclareMathOperator{\Vol}{Vol}
\DeclareMathOperator{\Haus}{\mathcal{H}}

\newcommand{\PB}{\mathcal{P}B}
\newcommand{\Mf}{\mathcal{M}}

\numberwithin{equation}{section}

\title[Finiteness of Singular Components]{Finiteness of Connected Components of the Singular Set for Mean Curvature Flow with Cylindrical Singularities}
\author[L. Zeng]{Lingzhong Zeng}
\hypersetup{
  pdftitle={Finiteness of Connected Components of the Singular Set for Mean Curvature Flow with Cylindrical Singularities},
  pdfauthor={Lingzhong Zeng},
  pdfsubject={Mean curvature flow; cylindrical singularities; singular set},
  pdfkeywords={mean curvature flow, cylindrical singularity, singular set, connected components, Gaussian density}
}

\begin{document}

\begin{abstract}
In this paper, we prove a conditional finiteness theorem for the space-time singular set of a mean curvature flow with only cylindrical singularities. Two topological hypotheses suffice: local purity of the cylindrical strata and relative openness of the connected components within each stratum. The second condition is strictly weaker than local connectedness. Under these hypotheses, the singular set has finitely many connected components. Separately, if any two points of each component can be joined inside that component by a parabolic $\beta$-H\"older path for some $\beta\in(1/2,1]$, with both the exponent and the constant allowed to depend on the path, then every component lies in a single time-slice and the set of singular times is finite. We also derive an explicit high-mode energy estimate for the nonlinear graphical rescaled flow near a round cylinder and prove past-cone isolation at every cylindrical singularity directly from terminal cylindrical graphs. For mean-convex level set flows, we characterize the singular set through the critical set of the arrival time and obtain componentwise homeomorphic spatial projections directly from the arrival-time graph. For standard two-convex flows with surgery, we prove time-slice confinement directly from the discreteness of singular times and establish a fixed-scale packing bound for the initial neck-surgery regions.
\end{abstract}

\maketitle


\section{Introduction}\label{section:introduction}

\subsection{Research Background and the Conjecture}\label{subsection:research-background}

Brakke \cite{Brakke1978} introduced a geometric measure-theoretic formulation of motion by mean curvature using varifolds. In the smooth setting, the flow describes the evolution of a hypersurface in which each point moves with velocity equal to its mean curvature vector. Evans and Spruck \cite{Evans1991} constructed the unique weak solution for the level set formulation. The flow is governed by the evolution equation
\begin{equation}\label{equation:mcf-definition}
\frac{\partial X}{\partial t} = -H \nu,
\end{equation}
where $X: M \times [0, T) \to \mathbb{R}^{n+1}$ is an embedding of the initial closed hypersurface $M_0 = M$ and $H = \sum_{i=1}^n \kappa_i$ denotes the mean curvature, and $\nu$ is the outward unit normal vector \cite{Huisken1990}.
Mean curvature flow of closed embedded hypersurfaces develops finite-time singularities, and the structure of the singular set has been studied extensively. For compact initial data, the area is nonincreasing and enclosing-sphere barriers yield a finite extinction time \cite{Brakke1978}. Huisken \cite{Huisken1990} analyzed the asymptotic behavior of singularities via the monotonicity formula for the Gaussian surface area.
Reifenberg flatness plays a role in the regularity analysis. David, Kenig and Toro \cite{David2001} linked Reifenberg-vanishing sets to asymptotically optimally doubling measures. Naber and Valtorta \cite{Naber2017} established Rectifiable-Reifenberg criteria for $k$-rectifiability of singular strata. Colding and Minicozzi \cite{Colding2016} proved rectifiability and Lipschitz-submanifold decompositions for the singular strata of a flow with only cylindrical singularities, with a finite covering for the top stratum and countable decompositions together with lower-dimensional residual sets in the general formulation; their generic singularity theory was developed in \cite{Colding2012}. Reifenberg's earlier work \cite{Reifenberg1960} on the Plateau problem provides the elliptic counterpart.
Huang and Jiang \cite{HJ25} confirmed the bounded diameter conjecture of Haslhofer for mean curvature flow in $\mathbb{R}^3$, and derived quantitative estimates including finite $\mathcal{H}^1$-Hausdorff measure of the singular set and a weak $L^3$-bound for the second fundamental form.
In the related setting of area-minimizing submanifolds, Liu \cite{Liu2025} constructed area-minimizing submanifolds with fractal singular sets, resolving a conjecture of Almgren. White \cite[Theorem 1 and its Corollary]{White2003} established the convexity and spherical/cylindrical classification of tangent flows for $n\leq6$ and, in general dimensions, up to the first singular time; White \cite[Theorem 3(2)--(3)]{White2015} subsequently extended the conclusion to subsequent singularities. Thus every singularity of a mean-convex mean curvature flow is of convex type, with tangent flows that are shrinking spheres or cylinders, and the class of flows with only cylindrical singularities includes all mean-convex flows.

The structure of mean-convex flows was developed by White in \cite{White2000,White2003}, where the blowup classification and the dimension bound for the singular set were established. The convexity estimates behind the blowup analysis of mean-convex surfaces were proved by Huisken and Sinestrari \cite{HuiskenSinestrari1999a,HuiskenSinestrari1999b}, and the Harnack inequality for the flow is due to Hamilton \cite{Hamilton1995}. Ancient solutions, which model the high-curvature regions near singularities, have been analyzed in various settings: Haslhofer and Hershkovits \cite{HaslhoferHershkovits2016} constructed compact ancient noncollapsed solutions and studied their geometric properties; Angenent, Daskalopoulos and Sesum established unique asymptotics for compact noncollapsed ancient convex solutions with $O(1)\times O(n)$ symmetry \cite{AngenentDaskalopoulosSesum2019} and classified uniformly two-convex closed noncollapsed ancient solutions \cite{AngenentDaskalopoulosSesum2020}; Brendle and Choi classified noncompact strictly convex noncollapsed ancient solutions in $\mathbb R^3$ \cite{BrendleChoi2019} and noncompact uniformly two-convex noncollapsed ancient solutions in higher dimensions \cite{BrendleChoi2021}; and Choi, Haslhofer and Hershkovits \cite{ChoiHaslhoferHershkovits2022} classified ancient low-entropy flows in $\mathbb R^3$; see also \cite{ChoiHaslhoferHershkovitsWhite2022} for ancient asymptotically cylindrical flows. The uniqueness of tangent flows was addressed by Chodosh and Schulze \cite{ChodoshSchulze2021} in the asymptotically conical case and by Zhu \cite{Zhu2025} for cylindrical self-shrinkers through {\L}ojasiewicz inequalities. Hershkovits and White \cite{HershkovitsWhite2020} proved non-fattening of the level set flow at singularities of mean-convex type.

Explicit singularity models have been analyzed in detail: Angenent and Vel\'azquez \cite{AngenentVelazquez1997} constructed degenerate neckpinches, Gang and Sigal \cite{GangSigal2009} studied neck pinching dynamics, and Gang \cite{Gang2021} established mean convexity of space-time neighborhoods for the generic cylindrical singularities modeled on $S^1\times\mathbb R^3$ studied there. The extension problem of continuing the flow past singularities was studied by Li and Wang \cite{LiWang2019}; Du \cite{Du2021} proved a bound on the intrinsic diameter and a sharp $L^{n-1}$-bound for $|A|$ when all singularities are of neck or conical type, and Gianniotis and Haslhofer \cite{GianniotisHaslhofer2020} proved diameter and curvature control for globally two-convex noncollapsed flows. Wang \cite{WangXu2011} studied convex solutions to the flow, and Sesum \cite{Sesum2008} proved rate-of-convergence estimates. Ilmanen \cite{Ilmanen1995} analyzed the singularities of the flow of surfaces. Miura \cite{Miura2016} constructed a compact mean-convex initial hypersurface with a single singular point whose flow develops infinitely many singular epochs converging to the initial time, which shows that the smoothness of the initial data is essential for finiteness statements. Chodosh, Daniels-Holgate and Schulze \cite{ChodoshDanielsHolgateSchulze2024} studied the flow starting from conical singularities. In the related setting of Ricci flow, Kleiner and Lott \cite{KleinerLott2017} developed the theory of singular Ricci flows, whose structure results parallel the stratification analysis of mean curvature flow.

The historical development relevant to the conjecture begins with Huisken \cite{Huisken1984}, who proved that a smooth closed uniformly convex hypersurface contracts to a point and becomes round after normalization under mean curvature flow. His subsequent monotonicity formula \cite{Huisken1990} underlies the regularity theory used here. Ilmanen \cite{Ilmanen1994} developed elliptic regularization and partial regularity for weak mean curvature flow, and White \cite{White2005} proved the local regularity theorem used throughout this paper. Stone \cite{Stone1994} introduced a density function based on Huisken's monotonicity formula and used it to study the structure of the singular set.

Colding and Minicozzi \cite{Colding2012} classified the entropy-stable self-shrinkers in every dimension and proved that every nonspherical, noncylindrical compact singularity model can be removed by an arbitrarily small perturbation. Their genericity program therefore makes the cylindrical setting natural, while the full generic initial-data statement requires the subsequent developments cited below. Uniqueness of blowups at cylindrical singularities was established in \cite{Colding2015b} through a {\L}ojasiewicz inequality, and the rigidity of generic singularities was proved in \cite{Colding2015a}. The structure of weak flows with positive mean curvature was further studied by Schulze \cite{Schulze2008}, who developed a weak $H^k$-flow by elliptic regularization and obtained partial regularity of almost every level set under the hypotheses of that framework, and by Andrews \cite{Andrews2012}, who established noncollapsing estimates. White \cite{White2015} analyzed the subsequent singularities of mean-convex flows and showed that all such singularities are of convex type.

The quantitative stratification technique was introduced by Cheeger and Naber \cite{CheegerNaber2013} in the context of harmonic maps and minimal currents, and was extended to mean curvature flow by Cheeger, Haslhofer and Naber \cite{CheegerHaslhoferNaber2013}. The technique replaces the classical stratification, which is based on the symmetry of tangent flows, by a quantitative version that controls the flow at every scale in a fixed interval, leading to effective regularity estimates and dimension bounds.

Colding and Minicozzi \cite{Colding2016} proved that the singular set of a mean curvature flow with only cylindrical singularities is rectifiable and stratified regular, with Dini-regular distributions of approximating planes along the decomposition sets, and they conjectured that the space-time singular set has finitely many connected components. For compact surfaces obtained by rotating the graph of a function, Altschuler, Angenent and Giga \cite{Altschuler1995} showed that the level-set flow is smooth except at finitely many space-time points, and Soner and Souganidis \cite{Soner1993} investigated the uniqueness of cylindrically symmetric surfaces moving by mean curvature. The generic finiteness theorem of Daniels-Holgate, Hershkovits and Sz\'{e}kelyhidi \cite{DanielsHolgateHershkovitsSzekelyhidi2026} is used in Corollary \ref{corollary:generic-unconditional} to identify a class for which \ref{hyp:H1} and \ref{hyp:H2} hold automatically. The main component theorem is formulated for a prescribed flow satisfying \ref{hyp:H1} and \ref{hyp:H2}. By \cite{Colding2016}, the $k$-cylindrical singular set is contained in countably many $k$-dimensional Lipschitz submanifolds together with a residual set of parabolic Hausdorff dimension strictly less than $k$. Sun, Wang and Xue \cite[Theorem 1.1]{Sun2025} subsequently wrote the $k$-cylindrical set as $S_k=S_k^0\sqcup S_k^+$ in their notation: they proved $\dim_P S_k^0\leq k-1$ and local containment of $S_k^+$ in a $k$-dimensional $C^{2,\alpha}$ submanifold. The symbols $S_k^0$ and $S_k^+$ in this paragraph refer to their decomposition; normal-form nondegeneracy is the separate notion defined in \cite{SunXue2022}. Theorem \ref{theorem:main-finiteness} combines these geometric strata with compactness and component openness. Theorem \ref{theorem:damping} establishes the high-mode damping estimate in the self-similar normalization of the shrinking cylinder, while Theorem \ref{theorem:stability} uses only the curvature bound furnished by the terminal cylindrical graph. The density stratification $\mathcal S_k=\{\Theta\leq\Theta_k\}$ is analyzed through upper semi-continuity and the purity condition \ref{hyp:H1}.

The recent literature provides complementary inputs and also delineates the scope of the Euclidean problem. Generic finiteness is proved for compact surfaces in $\mathbb R^3$ and for generic compact mean-convex hypersurfaces in higher dimensions in \cite{DanielsHolgateHershkovitsSzekelyhidi2026}. First-time generic isolation and a surgery construction for compact surfaces appear in \cite{Szekelyhidi2026}. Structural regularity of cylindrical singular sets is developed in \cite{Sun2025,FangLi2025}, while normal forms and nondegeneracy are studied in \cite{SunXue2022}. Choi, Daskalopoulos and Sesum \cite[Theorem 1.5]{ChoiDaskalopoulosSesum2026} proved openness of nondegenerate neckpinches under $C^2$ perturbations, a structural-stability result distinct from component counting. Bamler and Lai \cite{BamlerLai2025} establish mean-convex neighborhoods at multiplicity-one cylindrical singularities. On $\mathbb R^{m+n}$ with suitably constructed metrics arbitrarily $C^\infty$-close to the Euclidean metric, Tsiamis \cite[Theorem 1.1]{Tsiamis2026} constructs mean-convex ancient flows whose singular set at the first singular time equals $K\times\{0\}\subset\mathbb R^n\times\mathbb R^m$ for any prescribed nonempty closed set $K$, where $m\ge2$; this geometric setting is distinct from the fixed Euclidean ambient space considered here. The component reduction below applies to a prescribed flow with only cylindrical singularities and separates the geometric hypotheses from the compactness and connectivity arguments.

Bamler, Schulze and Wang \cite{BamlerSchulzeWang2026} construct a smooth Morse resolution for a compact mean curvature flow with multiplicity-one cylindrical tangent flows, without assuming nondegeneracy or isolatedness. Their resolution replaces the spacetime track only near its singular set and agrees with it away from that neighborhood. This topological perturbation is distinct from counting connected components of the singular set of the original flow, and it does not verify \ref{hyp:H1} or \ref{hyp:H2} for that original flow.

We next recall the definitions from \cite{Colding2016}. A singularity $(x_0, t_0) \in S$ is \textit{cylindrical} if its tangent flow (limit of parabolic rescalings) is a multiplicity-one shrinking cylinder $\mathbb{R}^k \times S^{n-k}_{\sqrt{2(n-k)(-t)}}$ \cite{Colding2015b}. The space-time singular set $S = \{(x, t) \mid (x, t) \text{ is a singularity of } M_t\}$ is compact (Proposition \ref{proposition:singular-set-compactness}) and stratified as $S = \bigsqcup_{k=0}^{n-1} \mathcal{S}_k^*$, where $\mathcal{S}_k^*$ denotes singularities with tangent flow $\mathbb{R}^k \times S^{n-k}$ \cite{Colding2016}.

The following conjecture is \cite[Conjecture 1.6]{Colding2016}.

\begin{con}\label{conjecture:colding-minicozzi-2016}
Let $M_t \subset \mathbb{R}^{n+1}$ be a MCF with only cylindrical singularities starting from a closed smooth embedded hypersurface. Then the space-time singular set $S$ has only finitely many connected components.
\end{con}

\subsection{Motivation and Difficulties}\label{subsection:motivation-challenges}
Three aspects motivate the topological reduction of Conjecture \ref{conjecture:colding-minicozzi-2016} and its analytic companions.
\begin{itemize}
\item[(i)] \emph{Structural completeness.} Colding and Minicozzi \cite{Colding2016} established rectifiability and H\"{o}lder regularity of the singular set. Finiteness of connected components addresses the remaining topological question: whether singularities can proliferate into infinitely many disjoint clusters \cite{Colding2016}.
\item[(ii)] \emph{Application to surgery.} Huisken and Sinestrari \cite{Huisken2009} showed that $2$-convex mean curvature flow can be continued via surgery. The fixed-scale area packing of the initial neck-surgery regions is compared with the singular components. The surgery existence results used later are due to Huisken--Sinestrari in dimensions $n\geq3$ and to Brendle--Huisken and Haslhofer--Kleiner for surfaces \cite{Huisken2009,BrendleHuisken2016,HaslhoferKleiner2017}; Haslhofer and Kleiner also gave a new treatment of mean-convex and $k$-convex flows \cite{Haslhofer2017}. For two-convex level set flows with finitely many singular times, Guo established the singular-component structure and its type-preserving stability under additional geometric conditions \cite{Guo2024}; Sun and Xue separately established local stability of nondegenerate cylindrical models \cite{SunXue2026II}.
\item[(iii)] \emph{Parabolic model case.} Mean curvature flow is a model for geometric parabolic equations. The methods developed here are related to those used in Ricci flow \cite{Bamler2018a,Bamler2018b,Bamler2018c,Bamler2018d,Bamler2018e} and in harmonic map heat flow, where Li and Tian \cite{Li2000}, and Lin and Wang \cite{Lin2002}, established rectifiability results for parabolic defect measures.
\end{itemize}

The proof has to address the following difficulties.
\begin{itemize}
\item[(i)] \emph{Stratum confinement.} Connected components cannot cross strata. The density argument alone does not suffice: the Gaussian density is only upper semi-continuous, and upper semi-continuity permits the density to jump downward along a convergent sequence. The confinement is proved in Theorem \ref{theorem:stratum-confinement} from the fact that every stratum is open and closed in $S$: openness follows because upper semi-continuity of the Gaussian density excludes higher indices and Hypothesis \ref{hypothesis:stratum-purity} excludes lower indices near a point of $\mathcal{S}_k^*$; closedness then follows because the complement of a stratum is a finite union of open strata.
\item[(ii)] \emph{Accumulation across strata.} The strata $\mathcal{S}_k^*$ for $0<k<n-1$ are neither closed nor zero-dimensional a priori, hence infinitely many components could accumulate at a point of a different stratum. Accumulation of higher-stratum components at a lower-stratum point is excluded by the separation of cylindrical tangent flows (Lemma \ref{lemma:separation-shrinkers}) and the dimension obstruction (Lemma \ref{lemma:dimension-obstruction}), the latter being unconditional; accumulation of lower-stratum components at a higher-stratum point is excluded by the stratum purity (Hypothesis \ref{hypothesis:stratum-purity}).
\item[(iii)] \emph{Local-to-global.} Finiteness within one stratum follows from its compactness and the relative openness of its components, the latter assumed as Hypothesis \ref{hypothesis:component-structure}, and global finiteness follows by summing over the finitely many strata (Section \ref{subsection:aggregation}).
\end{itemize}

\subsection{The hypotheses}\label{subsection:hypothesis-stated}

Two topological hypotheses, \ref{hyp:H1} and \ref{hyp:H2}, enter the finite component theorem. The general-dimensional time-slice results additionally assume a componentwise parabolic H\"older path condition, whereas \ref{hyp:H2} consists of component openness. Both topological hypotheses are automatic for the finite singular sets produced by \cite{DanielsHolgateHershkovitsSzekelyhidi2026}, as recorded in Proposition \ref{proposition:nondegenerate-isolation} and Corollary \ref{corollary:generic-unconditional}. The past-cone theorem is based on the terminal graph supplied by the cylindrical threshold.

Let $M_t\subset\mathbb{R}^{n+1}$ be a mean curvature flow for $t\in[0,T)$ with only cylindrical singularities issuing from a closed smooth embedded hypersurface, let $S\subset\mathbb{R}^{n+1}\times\mathbb{R}$ be its space-time singular set, and let $S=\bigsqcup_{k=0}^{n-1}\mathcal{S}_k^*$ be the stratification of \cite{Colding2016}, in which $\mathcal{S}_k^*$ collects the singularities whose tangent flow is the multiplicity-one shrinking cylinder $\mathbb{R}^k\times S^{n-k}$. For $X=(x_0,t_0)$ we write $\PB_r(X)=B_r(x_0)\times(t_0-r^2,t_0+r^2)$ for the open parabolic ball and
\begin{equation}\label{equation:parabolic-distance}
\dist_P\bigl((x,t),(y,s)\bigr)=\max\bigl\{|x-y|,\,|t-s|^{1/2}\bigr\}
\end{equation}
for the parabolic distance, and $\Theta$ denotes the Gaussian density. A path $\gamma:[0,1]\to S$ is \emph{parabolic $\beta$-H\"older} for some $\beta\in(0,1]$ if $\dist_P(\gamma(u),\gamma(v))\le L|u-v|^\beta$ for some $L<\infty$ and all $u,v\in[0,1]$. The case $\beta=1$ is called parabolic Lipschitz. Each hypothesis below concerns one fixed flow, and its constants may depend on that flow. Whenever a constant is uniform in a class of flows, its dependence is stated explicitly.

Unless a section explicitly introduces a different object, the prescribed flow is a fixed unit-regular, cyclic, mod $2$ Brakke flow issuing from a closed smooth embedded hypersurface, with integral time slices whenever the integral-varifold formulation is required. This convention fixes the continuation through singularities and hence the space-time singular set $S$. The mean-convex level set flows and surgery flows below are named explicitly when those formulations are used. In particular, the nondegenerate isolation theorem is applied in the same unit-regular, cyclic, mod $2$ Brakke-flow class used in its statement in \cite{SunWangXue2025}.

\begin{hypH}\label{hyp:H1}\label{hypothesis:stratum-purity}
For every $k\in\{1,\dots,n-1\}$ and every $X\in\mathcal{S}_k^*$ there exists $\rho>0$ such that
\begin{equation}\label{equation:stratum-purity}
S\cap\PB_\rho(X)\cap\mathcal{S}_j^*=\emptyset\qquad\text{for every }j<k.
\end{equation}
\end{hypH}

\begin{hypH}\label{hyp:H2}\label{hypothesis:component-structure}
For every $k\in\{0,\dots,n-1\}$, every connected component of $\mathcal{S}_k^*$ is relatively open in $\mathcal{S}_k^*$.
\end{hypH}

Throughout the graphical and damping arguments we fix the dimensional radius $R_n=8\sqrt n$. For every $0\leq k\leq n-1$, the cross-sectional radius of $\mathcal C_k=\mathbb R^k\times S^{n-k}_{\sqrt{2(n-k)}}$ satisfies $\sqrt{2(n-k)}\leq\sqrt{2n}<2\sqrt n=R_n/4$. In particular, we see that $\mathcal C_k\cap B_{R_n/4}$ is nonempty, and the model annulus $\mathcal C_k\cap\{R_n/4<|x|<R_n\}$ is contained in the graphical region $\mathcal C_k\cap B_{R_n}$. These inclusions ensure that the graphical regions are nonempty for every $0\leq k\leq n-1$. The self-similar normalization is used at a singular point. For $X=(x_0,t_0)\in S$, let $\rho(X)$ be the positive cylindrical threshold supplied by Definition \ref{definition:relative-scale}: every scale $0<r<\rho(X)$ is a $C^2$-$\delta_0$ cylindrical scale at $X$, where $\delta_0=\delta_0(n,\Lambda)\in(0,1/100)$ is fixed in that definition. Write $\rho=\rho(X)$ and put
\begin{equation}\label{equation:self-similar-normalization-intro}
\Sigma_\tau=s(\tau)^{-1}\bigl(M_{t(\tau)}-x_0\bigr),\qquad s(\tau)=\rho e^{-\tau/2},\qquad t(\tau)=t_0-s(\tau)^2.
\end{equation}
This expression is used only when $0<s(\tau)^2<t_0$ and $0<s(\tau)<\rho$, so that the physical slice exists and satisfies the cylindrical graphical condition; a common admissible interval is fixed whenever the normalization is applied. The parameter $\tau$ measures the scale and $\tau\to\infty$ corresponds to $t(\tau)\uparrow t_0$. A normal graph over a relatively open subset $\Omega\subset\mathcal C_k$ has the form $F(p)=p+u(p)\nu_{\mathcal C_k}(p)$ with $p\in\Omega$. When we describe its complete intersection with $B_R$, the base domain is $\{p\in\Omega:F(p)\in B_R\}$; norms of $u$ are taken on a fixed larger ball containing that base domain.

\begin{rem}\label{remark:hypothesis-in-words}
In words, Hypothesis \ref{hyp:H1} says that the index of a singularity cannot drop in a neighbourhood: a point of the $k$-th stratum is surrounded by points of the $k$-th stratum only. Half of it is unconditional, namely the exclusion of the higher strata, which is the upper semi-continuity of the Gaussian density together with the strict monotonicity of the values $\Theta_k$ (Lemma \ref{lemma:stratification-gaussian-equivalence}). What \ref{hyp:H1} adds is the exclusion of the lower strata, for which the density yields nothing: an upper bound on $\Theta$ cannot exclude an adjacent point of lower density (Remark \ref{remark:purity-scope} and Example \ref{example:purity-logical-role}). Hypothesis \ref{hyp:H2} says precisely that each component is open in its stratum. Compactness alone permits a compact set with infinitely many components accumulating on a limit piece (Example \ref{example:comb-space}); component openness excludes this deleted-comb mechanism directly. Local connectedness is a sufficient but strictly stronger input: the topologist's sine curve has only one component, which is open in itself, without being locally connected. The stronger property is assumed additionally only where a uniform local-connectivity modulus is asserted. Only in the general-dimensional time-slice results do we add the requirement that any two points of a component be joined inside it by a parabolic $\beta$-H\"older path for some $1/2<\beta\le1$; the exponent and the constant may depend on the chosen path.
\end{rem}

\begin{rem}\label{remark:hypotheses-nonvacuous}
The hypotheses include both isolated and non-isolated singularities. At a nondegenerate cylindrical singularity, Sun, Wang and Xue \cite[Theorem 1.1(i)]{SunWangXue2025} yield a full space-time parabolic neighborhood containing no other singularity; hence the singleton satisfies \ref{hyp:H1}, and \ref{hyp:H2} is immediate (Proposition \ref{proposition:nondegenerate-isolation}). Consequently, both hypotheses hold for every flow produced by the perturbation theorem of Daniels-Holgate, Hershkovits and Sz\'{e}kelyhidi \cite{DanielsHolgateHershkovitsSzekelyhidi2026} (Corollary \ref{corollary:generic-unconditional}). The marriage ring supplies a complementary example: its smooth embedded cylindrical curve has a single relatively open component, whose pairs of points are joined by Lipschitz paths, and its single cylindrical index yields the required purity along that component. Degenerate neckpinches \cite{AngenentVelazquez1997} belong to the same cylindrical tangent-flow class without satisfying the normal-form nondegeneracy of Sun and Xue \cite{SunXue2022}. Chen \cite{Chen2026} constructs smooth closed connected strictly mean-convex surfaces in $\mathbb R^3$ with prescribed finite sequences of successive degenerate neckpinches and provides further examples to which the finite-singular-set verification applies. At a nondegenerate singularity, the Type-I estimate \cite[Theorem 1.9]{SunXue2022} controls the local curvature scale. The past-cone argument uses the complete terminal graph and its uniform curvature bound, which are available at every cylindrical singularity in the fixed framework.
\end{rem}

In this paper, our approach to the main theorem uses \ref{hyp:H1} and \ref{hyp:H2} in a chain of three steps. First, the upper semi-continuity of the Gaussian density excludes the higher strata near a point of $\mathcal{S}_k^*$, and \ref{hyp:H1} excludes the lower ones, hence each stratum is open and closed in $S$ (Corollary \ref{corollary:strata-clopen}); a connected component of $S$ is therefore confined to a single stratum (Theorem \ref{theorem:stratum-confinement}). Second, each stratum is compact, being closed in the compact set $S$, and its components are relatively open by \ref{hyp:H2}, hence it carries finitely many connected components (Proposition \ref{proposition:stratum-finiteness}). Third, the number of components of $S$ is the finite sum over the finitely many strata (Section \ref{subsection:aggregation}). The componentwise parabolic H\"older path condition enters afterwards, in the passage from components to time slices (Section \ref{section:singular-times}). No analytic estimate enters this chain.

Two further modules are independent of \ref{hyp:H1} and \ref{hyp:H2}. The first is the analytic module: in the self-similar normalization at a singular point $X$ the cylinder is a fixed point of the flow, and the part of a $C^2$-small deviation carried by the high axial modes of index $m\ge 2\varepsilon^{-2}+2$ decays at rate $\varepsilon^{-2}$ (Theorem \ref{theorem:damping}); a deviation that is $C^2$-small of order $\delta$ satisfies $|A|\le|A_{\mathcal C_k}|+C(n)\delta$ on $\mathcal C_k\cap B_{R_n/4}$ (Corollary \ref{corollary:damping-curvature}). This corollary controls curvature at the graphical regular points; it does not by itself exclude a separate singular component in the same spatial ball. The second is the past-cone isolation (Theorem \ref{theorem:stability}), proved by comparing a good-scale curvature lower bound with the uniform upper bound on the terminal complete graph. Neither module enters the counting argument, which is purely topological.

We obtain the following main theorem.

\begin{thm}\label{theorem:main-finiteness}
Assume the stratum purity and component openness of the strata (Hypotheses \ref{hypothesis:stratum-purity} and \ref{hypothesis:component-structure}). For a mean curvature flow $M_t \subset \mathbb{R}^{n+1}$ that originates from a closed smooth embedded hypersurface and admits only cylindrical singularities, the space-time singular set $S$ of the flow $M_t$ has finitely many connected components.
\end{thm}

\begin{rem}\label{remark:contribution-scope}
The finite-component assertion applies to a prescribed flow satisfying \ref{hyp:H1} and \ref{hyp:H2}. Its proof combines stratum-wise compactness, component confinement and the open-component argument. In the generic class covered by \cite{DanielsHolgateHershkovitsSzekelyhidi2026}, the singular set itself is finite. For a fixed flow, the theorem counts connected components, including non-isolated components such as the marriage ring. The rectifiability of \cite{Colding2016} and the measure bounds of \cite{HJ25} address geometric properties distinct from this component count. Bamler and Lai \cite[Theorem 1.11]{BamlerLai2025} proved that a nearby cylindrical singularity has index $k'\leq k$. Upper semicontinuity excludes $k'>k$, while the alternative $k'<k$ remains possible. H1 is therefore an explicit input of the main theorem.
\end{rem}

\begin{rem}\label{remark:role-hypothesis}
Hypotheses \ref{hyp:H1} and \ref{hyp:H2} are the inputs for Theorem \ref{theorem:main-finiteness}: \ref{hyp:H1} yields stratum confinement and compactness, while \ref{hyp:H2} yields the finite component count. The additional componentwise parabolic H\"older path condition is stated directly in the general-dimensional time-slice results. The low-dimensional and two-/three-convex alternatives use the cited Colding--Minicozzi time-slice results. The past-cone theorem uses only the terminal graphical estimate. The arrival-time and perturbation results carry their mean-convexity and two-convexity hypotheses in their own statements.
\end{rem}

The component decomposition has the following uniform refinement, including separation and, under an additional local-connectedness assumption, a local-connectivity modulus.

\begin{thm}\label{theorem:uniform-component-structure}
Assume the stratum purity and component openness of the strata (Hypotheses \ref{hypothesis:stratum-purity} and \ref{hypothesis:component-structure}). For each $k\in\{0,\dots,n-1\}$ there exist a radius $r_k>0$, a function $\delta_k(r)\to0$ as $r\to0^+$, and a constant $d_k>0$ with the following properties.
\begin{itemize}
  \item[(i)] If $C$ is a connected component of $S$ contained in $\mathcal{S}_k^*$, then for every $X\in C$ and every $0<r\le r_k$ there is a $k$-dimensional affine plane $V_X\subset\mathbb{R}^{n+1}\times\{t_X\}$ such that
  \begin{equation}\label{equation:uniform-component-reifenberg}
  C\cap\PB_r(X)\subset\mathcal{P}T_{\delta_k(r)r}(V_X).
  \end{equation}
  \item[(ii)] If $C$ and $C'$ are distinct connected components of $S$ contained in $\mathcal{S}_k^*$, then
  \begin{equation}\label{equation:uniform-component-separation}
  \mathrm{dist}_P(C,C')\ge d_k.
  \end{equation}
  \item[(iii)] If, in addition, every stratum is locally connected, then there exists a function $\omega_k(\rho)>0$ for $\rho>0$ such that, whenever $x,y$ belong to the same connected component $C\subset\mathcal{S}_k^*$ and $\mathrm{dist}_P(x,y)<\omega_k(\rho)$, there is a connected set $E\subset C$ with
  \begin{equation}\label{equation:uniform-local-connectivity}
  x,y\in E,\qquad \operatorname{diam}_P(E)<\rho.
  \end{equation}
\end{itemize}
\end{thm}

\begin{rem}\label{remark:uniform-structure-use}
The plane $V_X$ in \eqref{equation:uniform-component-reifenberg} is independent of the scale $r$: this is the strong Reifenberg property. The modulus $\delta_k(r)$ and the separation constant $d_k$ are uniform over all components of the $k$-th stratum, although they may depend on the flow. The modulus $\omega_k$ in part (iii) uses the additional local-connectedness assumption; component openness alone does not imply it.
\end{rem}

\begin{thm}\label{theorem:finiteness-singular-times}
Assume Hypotheses \ref{hyp:H1} and \ref{hyp:H2}. Assume, in addition, that for every connected component $C$ of $S$, any two points of $C$ can be joined inside $C$ by a parabolic $\beta$-H\"older path for some $\beta\in(1/2,1]$, with the exponent and constant allowed to depend on the path. Let $M_t \subset \mathbb{R}^{n+1}$ be a mean curvature flow with only cylindrical singularities starting from a closed smooth embedded hypersurface. Then the set of singular times is finite, and the flow is smooth except at finitely many times.
\end{thm}

Theorem \ref{theorem:finiteness-singular-times} is proved in Section \ref{section:singular-times}. Under Hypotheses \ref{hyp:H1} and \ref{hyp:H2} together with the additional componentwise path condition explicitly stated in that theorem, it yields in every dimension an analogue of the low-dimensional consequence recorded by Colding--Minicozzi \cite{Colding2016}.

\begin{rem}\label{remark:convex-type-singularities}
For mean-convex MCF, White \cite[Theorem 3]{White2015} identifies the tangent flows with multiplicity-one shrinking spheres or cylinders. The cylindrical class in Conjecture \ref{conjecture:colding-minicozzi-2016} includes spherical singularities as $\mathbb R^0\times S^n$, and therefore includes every mean-convex flow at the level of tangent-flow classification. For such a flow, Theorem \ref{theorem:main-finiteness} applies whenever Hypotheses \ref{hyp:H1} and \ref{hyp:H2} are satisfied. For a general flow, cylindricality describes tangent flows, whereas local convexity requires additional geometric information.
\end{rem}

\begin{rem}\label{remark:complements-rectifiability}
Theorem \ref{theorem:main-finiteness} complements the rectifiability and H\"{o}lder regularity results of Colding and Minicozzi \cite{Colding2016}. It yields a finite component decomposition that can be compared with the fixed-scale packing of the initial neck-surgery regions for $2$-convex flows. With the additional componentwise parabolic H\"older path condition stated in its hypotheses, Theorem \ref{theorem:finiteness-singular-times} also yields finiteness of the singular-time set.

The proof uses Gaussian density monotonicity and the closedness of strata. Liu \cite{Liu2025} treats the static setting of area-minimizing submanifolds with fractal singular sets.
\end{rem}

\begin{rem}\label{remark:use-arrival-time}
For a mean-convex level set flow, the component decomposition combines with the $C^{1,1}$ arrival-time theorem to describe the critical set through its spatial projections.
\end{rem}

\subsection{Logical structure of the results}\label{subsection:status}

The analytic, topological and perturbative parts have the following dependencies.

\begin{itemize}
\item[(a)] \emph{Cylindrical analysis.} Proposition \ref{proposition:cylinder-spectrum}, Theorem \ref{theorem:damping}, and Corollary \ref{corollary:damping-curvature} determine the spectrum of the linearized self-similar flow at $\mathcal C_k$, prove decay at rate $\varepsilon^{-2}$ for the part of a $C^2$-small deviation carried by axial modes of index $m\geq2\varepsilon^{-2}+2$, and convert the graphical estimate into a curvature estimate. These statements apply to every flow whose entropy is at most $\Lambda$ and whose normalization satisfies the stated graphical hypotheses.
\item[(b)] \emph{Stratum and component structure.} Hypothesis \ref{hyp:H1} excludes lower-index strata near each point of $\mathcal S_k^*$. Hypothesis \ref{hyp:H2} makes every component relatively open in its stratum. Together with Gaussian-density upper semi-continuity, they yield the clopen stratum decomposition, confinement of connected components to a single stratum, compactness of every stratum, and finiteness of the component count. The additional componentwise parabolic H\"older path condition, stated only in the relevant results, then yields constancy of the time function on every component and finiteness of the singular-time set. Theorem \ref{theorem:uniform-component-structure} yields uniform separation and Reifenberg moduli under these hypotheses; its local-connectivity modulus additionally assumes local connectedness.
\item[(c)] \emph{Past-cone isolation and perturbations.} Theorem \ref{theorem:stability} and Corollary \ref{corollary:no-accumulation} exclude other singular points in a past-cone neighborhood by using the terminal cylindrical graph. The arrival-time theorem applies to mean-convex level set flows. For two-convex level set flows, we use Guo's arrival-time convergence estimates \cite{Guo2024} to localize critical points.
\end{itemize}

Hypothesis \ref{hyp:H1} is local in space-time and invariant under parabolic rescaling. Hypothesis \ref{hyp:H2} is a topological property of the components of each stratum. For the component count, we use \ref{hyp:H1} to separate a stratum from lower-index strata and \ref{hyp:H2} to make every component open in its compact stratum; a finite subcover then counts the components. The time-slice conclusion additionally uses the componentwise parabolic H\"older path condition. The past-cone theorem compares the cylindrical curvature at a good scale with the uniform upper bound on the complete graph at the corresponding terminal self-similar time. For flows produced by the generic perturbation theorem of \cite{DanielsHolgateHershkovitsSzekelyhidi2026}, finite isolated nondegenerate singularities verify \ref{hyp:H1} and \ref{hyp:H2} directly, yielding Corollary \ref{corollary:generic-unconditional}.

\subsection{Geometric content of the cylindrical scale}\label{subsection:geometric-reading}

The past-cone argument uses a direct geometric comparison. A good scale at a nearby singular point supplies high curvature, whereas the complete normal graph at the corresponding terminal scale of the reference point supplies a fixed curvature bound. The contradiction follows because a good scale at $Y$ can always be chosen sufficiently small relative to the time separation. All curvature bounds come from the two cylindrical graphs.

We next compare the terminal graph estimate with three related geometric results.
\begin{itemize}
\item[(a)] \emph{Mean-convex neighbourhood} (Ilmanen's conjecture). For neck singularities, that is for $k=1$, Choi, Haslhofer and Hershkovits \cite{ChoiHaslhoferHershkovits2022} and Choi, Haslhofer, Hershkovits and White \cite{ChoiHaslhoferHershkovitsWhite2022} established the local mean-convex neighborhood property. Bamler and Lai \cite[Theorem 1.11]{BamlerLai2025} subsequently proved it for every multiplicity-one cylindrical singularity: a local level-set flow has positive mean curvature at its regular points, and nearby singular tangent flows are multiplicity-one round $(n,k')$-cylinders with $k'\leq k$. Their theorem gives a local index bound while allowing other singular points in the neighborhood. Remark \ref{remark:purity-scope} explains the relation between this index bound and H1.
\item[(b)] \emph{Nondegeneracy} in the sense of Sun and Xue \cite{SunXue2022}. For a cylindrical index $1\leq k\leq n-1$, their normal form says that the singularity is nondegenerate when every neck direction is excited and $I=\{1,\dots,k\}$ \cite[Definition 1.6]{SunXue2022}. Their Theorem 1.7 yields past isolation and their Theorem 1.9 yields the Type-I estimate $|A|\le C(T-t)^{-1/2}$ in the past neighborhood. The constants in these local theorems depend on the fixed singularity. The terminal graph argument applies through the cylindrical threshold without imposing normal-form nondegeneracy.
\item[(c)] \emph{Neck decomposition} of Fang and Li \cite{FangLi2025}. Their Theorem 4.7, for a mean-convex $\alpha$-noncollapsed level set flow of entropy at most $\Lambda$ and at every scale $r$ small relative to the time coordinate of $X$, decomposes the parabolic ball of radius $r$ about a point $X$ of the flow into neck regions with centres $\mathcal C_a$, into balls that split off a Euclidean factor of larger dimension, and into a remainder contained in the lower stratum $\mathcal S^{j-1}$, with the content estimate $\sum_a r_a^j+\sum_b r_b^j+\mathcal H^j_P(\cup_a\mathcal C_a)\le Cr^j$ with $C=C(n,\alpha,\Lambda,\delta,\eta)$, where $\mathcal H^j_P$ is the $j$-dimensional parabolic Hausdorff measure; by their Corollary 4.8 the part $\mathcal S^j\setminus\mathcal S^{j-1}$ is contained in the union of the centres $\mathcal C_a$. The decomposition is a covering at the visible scale, and the content estimate is not a lower bound on neck amplitude. The past-cone proof compares curvature at two explicitly matched scales.
\end{itemize}

The graphical input is local in the fixed self-similar normalization and applies to degenerate singularities and all cylindrical indices. The high-mode damping theorem estimates selected Fourier modes, whereas the graphical input supplies a smooth $C^2$-small graph at the terminal time.

\subsection{Comparison with the generic finiteness theorem}\label{subsection:comparison-generic}

Daniels-Holgate, Hershkovits and Sz\'{e}kelyhidi \cite{DanielsHolgateHershkovitsSzekelyhidi2026} prove that a mean curvature flow of a compact hypersurface with only multiplicity-one spherical and cylindrical singularities can be perturbed by an arbitrarily small $C^2$ change of the initial condition to a flow in which only nondegenerate cylindrical and spherical singularities remain; consequently the perturbed flow has only finitely many singular points. For a generic compact surface in $\mathbb{R}^3$ and a generic compact mean-convex hypersurface in higher dimensions this yields finitely many singularities, and it resolves the generic Morse regularity conjectures of Ilmanen and of Colding--Minicozzi--Pedersen in those cases.

The two statements differ in quantifier, in the object counted, and in mechanism. The rows below record the class, conclusion, and principal inputs of each result.
\begin{center}
\begin{tabular}{>{\raggedright\arraybackslash}p{0.22\textwidth}>{\raggedright\arraybackslash}p{0.35\textwidth}>{\raggedright\arraybackslash}p{0.35\textwidth}}
\hline
 & \cite{DanielsHolgateHershkovitsSzekelyhidi2026} & This paper\\
\hline
Class & compact hypersurface flows with multiplicity-one spherical and cylindrical singularities, after perturbation & a prescribed flow with only cylindrical singularities satisfying \ref{hyp:H1} and \ref{hyp:H2}\\
Concludes & finitely many singular \emph{points} of the perturbed flow & finitely many connected \emph{components} of $S$; finitely many singular times under the additional componentwise path condition\\
Inputs & perturbation of the initial data, backwards uniqueness, nondegeneracy of the normal form, multiplicity one & Gaussian-density upper semi-continuity and compactness of the strata; \ref{hyp:H1} and \ref{hyp:H2}; the cylindrical analysis and terminal graph estimate enter the companion results\\
Mechanism & produces nondegenerate isolated singularities by changing the initial flow & proves a clopen stratum decomposition for the fixed flow and counts open components by compactness\\
\hline
\end{tabular}
\end{center}

For a perturbed flow, finitely many singular points imply finitely many connected components, and Appendix \ref{section:appendix-generic-verification} verifies \ref{hyp:H1} and \ref{hyp:H2} directly. Consequently, Theorem \ref{theorem:main-finiteness} applies to every flow produced by \cite{DanielsHolgateHershkovitsSzekelyhidi2026}, as recorded in Corollary \ref{corollary:generic-unconditional}. The two conclusions count different objects: a connected component of $S$ may be an entire curve of singular points, as in the marriage ring, and hence a finite component count need not bound the cardinality of $S$. The generic theorem produces finitely many points after an arbitrarily small $C^2$ perturbation, whereas Theorem \ref{theorem:main-finiteness} keeps the initial flow fixed and derives a finite component decomposition from the stated stratum properties. Its proof uses Gaussian-density upper semi-continuity, compactness and component openness; parabolic H\"older paths enter only in the subsequent time-slice theory. The generic perturbation theorem identifies the automatic class in Corollary \ref{corollary:generic-unconditional}.

\subsection{Organization of the Paper}\label{subsection:paper-organization}
We collect the preliminary material in Section \ref{section:background}, including the Gaussian density, Brakke-flow compactness, Reifenberg approximation and cylindrical stratification. In Section \ref{section:stratum-properties}, we recall the compactness and regularity of the cylindrical strata and prove the elementary topological lemmas on compact spaces with open components. Section \ref{section:quantitative-stratification} develops the parabolic quantitative stratification together with the independent analytic modules on fixed-axis cylindrical graphs, high-mode damping and past-cone isolation. The main component theorem is proved in Section \ref{section:main-proof}. Sections \ref{section:uniform-component-structure} and \ref{section:singular-times} then establish the uniform Reifenberg structure and, after adding the componentwise parabolic H\"older path condition, the finite singular-time conclusion. As applications, Section \ref{section:corollaries} derives consequences in low dimensions and for $2$- and $3$-convex flows; it also studies the spatial projections of singular components through the arrival time. In Section \ref{section:surgery}, we treat time-slice confinement for surgery flows, fixed-scale packing of the initial neck-surgery regions and critical-point localization under perturbations. Section \ref{section:examples} collects examples illustrating the hypotheses and the quantitative stratification. Finally, Appendix \ref{section:appendix-generic-verification} verifies \ref{hyp:H1} and \ref{hyp:H2} for the generic finite-singularity class, while Appendix \ref{section:appendix-alternative-proofs} records alternative proofs of stratum confinement and stratum-wise component finiteness.

\section{Preliminaries}\label{section:background}
We first fix the definitions and preliminary machinery used throughout the paper.

\subsection{Basic Definitions}\label{subsection:basic-definitions}

The flow itself is defined first; the geometric and measure-theoretic tools are recalled immediately afterwards.

\begin{defn}\label{definition:mean-curvature-flow}
A one-parameter family of closed embedded hypersurfaces $M_t \subset \mathbb{R}^{n+1}$ ($t \in [0, T)$) evolves by \textit{mean curvature flow} if it satisfies

\begin{equation*}
\frac{\partial X}{\partial t} = -H \nu,
\end{equation*}

where $X: M \times [0, T) \to \mathbb{R}^{n+1}$ is a smooth embedding of a closed $n$-dimensional manifold $M$ and $H = \sum_{i=1}^n \kappa_i$ is the mean curvature, with $\kappa_i$ ($i=1, \dots, n$) the principal curvatures of $M_t$, and $\nu$ is the outward unit normal vector to $M_t$.
\end{defn}

\begin{defn}\label{definition:parabolic-dilation-tangent-flow}
For a singularity $(x_0, t_0) \in S$ and $\delta > 0$, the \textit{parabolic dilation} centered at $(x_0, t_0)$ with scale $\delta$ is
\begin{equation*}
\Phi_{\delta, x_0, t_0}(x, t) = \left( \frac{x - x_0}{\delta}, \frac{t - t_0}{\delta^2} \right).
\end{equation*}
The \textit{rescaled flow} is $M_t^\delta = \frac{1}{\delta} \left( M_{t_0 + \delta^2 t} - x_0 \right)$. A \textit{tangent flow} to $M_t$ at $(x_0, t_0)$ is a MCF $\mathcal{T}_t$ such that $M_t^{\delta_i} \to \mathcal{T}_t$ (Brakke flow convergence) for some $\delta_i \to 0^+$.
\end{defn}

\begin{rem}\label{remark:parabolic-dilation-scaling}
The parabolic dilation $\Phi_{\delta, x_0, t_0}$ scales space by $\delta^{-1}$ and time by $\delta^{-2}$. A tangent flow records the small-scale asymptotics at $(x_0,t_0)$, with Brakke-flow convergence providing the weak topology for the limit. In the cylindrical case, the limit has the explicit form $\mathbb R^k\times S^{n-k}_{\sqrt{2(n-k)(-t)}}$, and the Euclidean splitting index $k$ determines the stratum.
\end{rem}

\begin{defn}\label{definition:cylindrical-singularity}
A singularity $(x_0, t_0) \in S$ is \textit{cylindrical} if there exists a convergent subsequence of $\{M_t^\delta\}_{\delta \to 0^+}$ whose limit is a multiplicity-one shrinking cylinder
\begin{equation*}
\mathcal{T}_t = \mathbb{R}^k \times S^{n-k}_{\sqrt{2(n-k)(-t)}} \subset \mathbb{R}^{n+1},
\end{equation*}
for some $k \in \{0, 1, \dots, n-1\}$.
\end{defn}

\begin{rem}\label{remark:tangent-flow-uniqueness}
By \cite{Colding2015b}, if one tangent flow of a singularity is cylindrical, all tangent flows are cylindrical, and the cylinder axis is unique. This uniqueness fixes the axis used in the stratified structure analysis.
\end{rem}

Under the convention $\mathcal{S}_{-1} = \emptyset$, we define the stratified singular set.

\begin{defn}\label{definition:stratified-singular-set}
For $k \in \{0, 1, \dots, n-1\}$, define:
\begin{itemize}
\item $\mathcal{S}_k$: the set of singularities where the tangent flow splits off a Euclidean factor of dimension $\leq k$;
\item $\mathcal{S}_k^* = \mathcal{S}_k \setminus \mathcal{S}_{k-1}$: the \textit{$k$-th stratum}, consisting of singularities with tangent flow exactly $\mathbb{R}^k \times S^{n-k}$.
\end{itemize}
\end{defn}

\begin{rem}\label{remark:strata-decomposition}
The strata $\mathcal{S}_k^*$ are pairwise disjoint, and thus the full space-time singular set decomposes as a disjoint union $S = \bigsqcup_{k=0}^{n-1} \mathcal{S}_k^*$. This stratification encodes the dimensional type of singularities via their tangent flows.
Earlier, Soner and Souganidis \cite{Soner1993} obtained cylindrical blow-up limits for a class of cylindrically symmetric neckpinches and studied uniqueness of the viscosity continuation after singularities. These results provide concrete rotationally symmetric examples, but they do not give a general classification of arbitrary tangent flows. The stratified decomposition used here is the framework of Colding and Minicozzi \cite{Colding2016}.
\end{rem}

\begin{defn}\label{definition:convex-type-singularity}
For a mean-convex flow, a singularity $(x_0,t_0)\in S$ is of \textit{convex type} if both of the following conditions hold:
\begin{itemize}
\item[(i)] every tangent flow at $(x_0,t_0)$ is a multiplicity-one shrinking sphere or cylinder;
\item[(ii)] for every sequence of regular points $(y_i,s_i)$ converging to $(x_0,t_0)$ at which $H(y_i,s_i)>0$, the principal curvatures satisfy
\begin{equation}\label{equation:convex-type-liminf}
\liminf_{i\to\infty}\frac{\kappa_1(y_i,s_i)}{H(y_i,s_i)}\geq0,
\end{equation}
where $\kappa_1$ denotes the minimal principal curvature and $H=\sum_{i=1}^n\kappa_i$ is the scalar mean curvature.
\end{itemize}
\end{defn}

\begin{rem}\label{remark:convex-type-equivalence}
This is White's definition in \cite[Section 1 and Theorem 3(2)--(3)]{White2015}; the ratio $\kappa_1/H$ is evaluated only where $H>0$. White's convexity and blow-up analysis \cite[Theorem 1]{White2003}, together with the subsequent-singularity theorem \cite[Theorem 3(2)--(3)]{White2015}, shows that every singularity of a mean-convex flow is of convex type. For a general flow without mean convexity, cylindricality is only a tangent-flow property and does not by itself imply \eqref{equation:convex-type-liminf}.
\end{rem}

\subsection{Gaussian Density and Monotonicity}\label{subsection:gaussian-density}
The Gaussian surface area functional was introduced by Huisken \cite{Huisken1990}. Its monotonicity implies the well-definedness of the Gaussian density, which serves as a stratification marker.

\begin{defn}\label{definition:gaussian-density}
For a hypersurface $\Sigma \subset \mathbb{R}^{n+1}$, center $x \in \mathbb{R}^{n+1}$, and scale $\tau > 0$, the \textit{Gaussian hypersurface volume} is
\begin{equation*}
F_{x, \tau}(\Sigma) = (4\pi\tau)^{-n/2} \int_\Sigma e^{-\frac{|y - x|^2}{4\tau}} d\mathcal{H}^n(y),
\end{equation*}
where $\mathcal{H}^n$ is the $n$-dimensional Hausdorff measure. For a singularity $(x_0, t_0) \in S$, the \textit{Gaussian density} is

\begin{equation*}
\Theta_{x_0, t_0} = \lim_{\tau \to 0^+} F_{x_0, \tau}(M_{t_0 - \tau}),
\end{equation*}

where $\tau = t_0 - t$.
\end{defn}

\begin{rem}\label{remark:gaussian-density-consistency}
This definition agrees with Huisken's original formulation \cite{Huisken1990}. With $\tau=r^2$, it also agrees with the Gaussian density ratio $\Theta(\mathcal M,X,r)$ in White's local regularity theory \cite{White2005}.
\end{rem}

\begin{rem}\label{remark:theta-upper-semicontinuity}
The Gaussian density $\Theta$ is upper semi-continuous on $S$: for any $x \in S$ and any sequence $\{x_m\}_{m \in \mathbb{N}} \subset S$ converging to $x$, the inequality
\begin{equation}\label{equation:theta-usc}
\limsup_{m \to \infty} \Theta(x_m)\leq \Theta(x)
\end{equation}
holds. Consequently, for every $c \in \mathbb{R}$ the superlevel set $\{x \in S \mid \Theta(x) \geq c\}$ is closed in $S$, and the strict sublevel set $\{x \in S \mid \Theta(x) < c\}$ is open in $S$. Upper semi-continuity forbids an upward jump but permits a downward jump of the density along a convergent sequence; Hypothesis \ref{hypothesis:stratum-purity} excludes lower-index points near a singular point. Combining this with upper semicontinuity excludes every change of stratum sufficiently close to that point.
\end{rem}
Huisken \cite{Huisken1990} proved the following monotonicity formula.

\begin{thm}\label{theorem:huisken-monotonicity}
Let $M_t$ be a MCF in $\mathbb{R}^{n+1}$ satisfying \eqref{equation:mcf-definition}, and let $F_{x,\tau}$ be the Gaussian hypersurface volume of Definition \ref{definition:gaussian-density}. Write $\rho(y, s) = (4\pi(t-s))^{-n/2} e^{-|y-x|^2/(4(t-s))}$ for the backward heat kernel centered at $(x,t)$. Then, for every fixed $x \in \mathbb{R}^{n+1}$ and every $t \in (0, T)$, the following identity holds for $0\le s<t$ along the smooth flow:
\begin{equation}\label{equation:monotonicity-derivative}
\frac{d}{ds} \int_{M_s} \rho \, d\mathcal{H}^n = -\int_{M_s} \left| \mathcal{H} - \frac{\nabla^\perp \rho}{\rho} \right|^2 \rho \, d\mathcal{H}^n \leq 0,
\end{equation}

where $\mathcal{H} = -H\nu$ is the mean curvature vector. Equivalently, the function $\tau \mapsto F_{x, \tau}(M_{t - \tau})$ is non-decreasing in $\tau > 0$, and equality $F_{x,\tau_1}(M_{t-\tau_1}) = F_{x,\tau_2}(M_{t-\tau_2})$ for some $0 < \tau_1 < \tau_2$ holds if and only if $M_t$ is, on the corresponding time interval, a self-similarly shrinking solution centered at $(x,t)$.
\end{thm}

\begin{lem}\label{lemma:monotonicity-rigidity}
If $F_{X,r_1}(\mathcal{M}) = F_{X,r_2}(\mathcal{M})$ for some $0 < r_1 < r_2$, where $F_{X,r}(\mathcal{M}) = F_{x,r^2}(M_{t-r^2})$ for $X=(x,t)$, then the parabolic rescaling of the flow about $X$ by any factor $r \in [r_1, r_2]$ is a self-shrinker centered at $X$. In particular, if $\Theta_X = F_{X,r}(\mathcal{M})$ for some $r > 0$, then the tangent flow at $X$ is a self-shrinker and the flow is self-similar on all scales up to $r$.
\end{lem}
\begin{proof}
Write $F(s)=F_{X,s}(\mathcal M)$ for brevity. Theorem \ref{theorem:huisken-monotonicity} states that $F$ is nondecreasing. For arbitrary $s_1,s_2$ satisfying $r_1\leq s_1<s_2\leq r_2$, monotonicity yields the chain
\begin{equation*}
F(r_1)\leq F(s_1)\leq F(s_2)\leq F(r_2).
\end{equation*}
The two endpoints are equal by assumption; hence all four quantities coincide. Hence $F$ is constant on $[r_1,r_2]$, rather than merely having the same value at two isolated points. We now apply the equality case of Theorem \ref{theorem:huisken-monotonicity} with $\tau_i=r_i^2$. On the corresponding time interval, the integrand in Huisken's monotonicity identity vanishes identically, and the theorem identifies this equality case with a self-similarly shrinking flow centered at $X$. Parabolic rescaling preserves this equality case. Therefore the rescaling by every $r\in[r_1,r_2]$, not just by $r_1$ or $r_2$, is a self-shrinker centered at $X$.

For the second assertion, fix $0<s\leq r$. Monotonicity and the definition of the density as the small-scale limit yield
\begin{equation*}
\Theta_X=\lim_{\sigma\downarrow0}F(\sigma)\leq F(s)\leq F(r)=\Theta_X.
\end{equation*}
Thus $F(s)=\Theta_X$ for every $0<s\leq r$. Given any $0<s_1<s_2\leq r$, we have $F(s_1)=F(s_2)$, and the first part applies on $[s_1,s_2]$. Since $s_1$ can be arbitrarily small and $s_2$ arbitrarily close to $r$, this proves self-similarity at every scale up to $r$.

Finally, let $\mathcal M_j$ be any sequence of parabolic rescalings about $X$ whose scales tend to zero and which converges to a tangent flow $\mathcal N$. Every $\mathcal M_j$ is self-similar by the preceding paragraph. Consequently, for each fixed dilation factor $\lambda>0$, the approximants with sufficiently large $j$ are invariant under parabolic dilation by $\lambda$ about $X$. Parabolic dilation commutes with local Brakke-flow convergence; passing to the limit therefore yields $D_{\lambda,X}\mathcal N=\mathcal N$ for every $\lambda>0$. Hence $\mathcal N$ is a self-shrinker. This argument uses only dilation covariance and standard Brakke-flow compactness \cite{Ilmanen1994}, together with the invariance of the approximating flows.
\end{proof}

The strict ordering of the cylindrical Gaussian densities \cite{Colding2016} is illustrated in the following diagram.

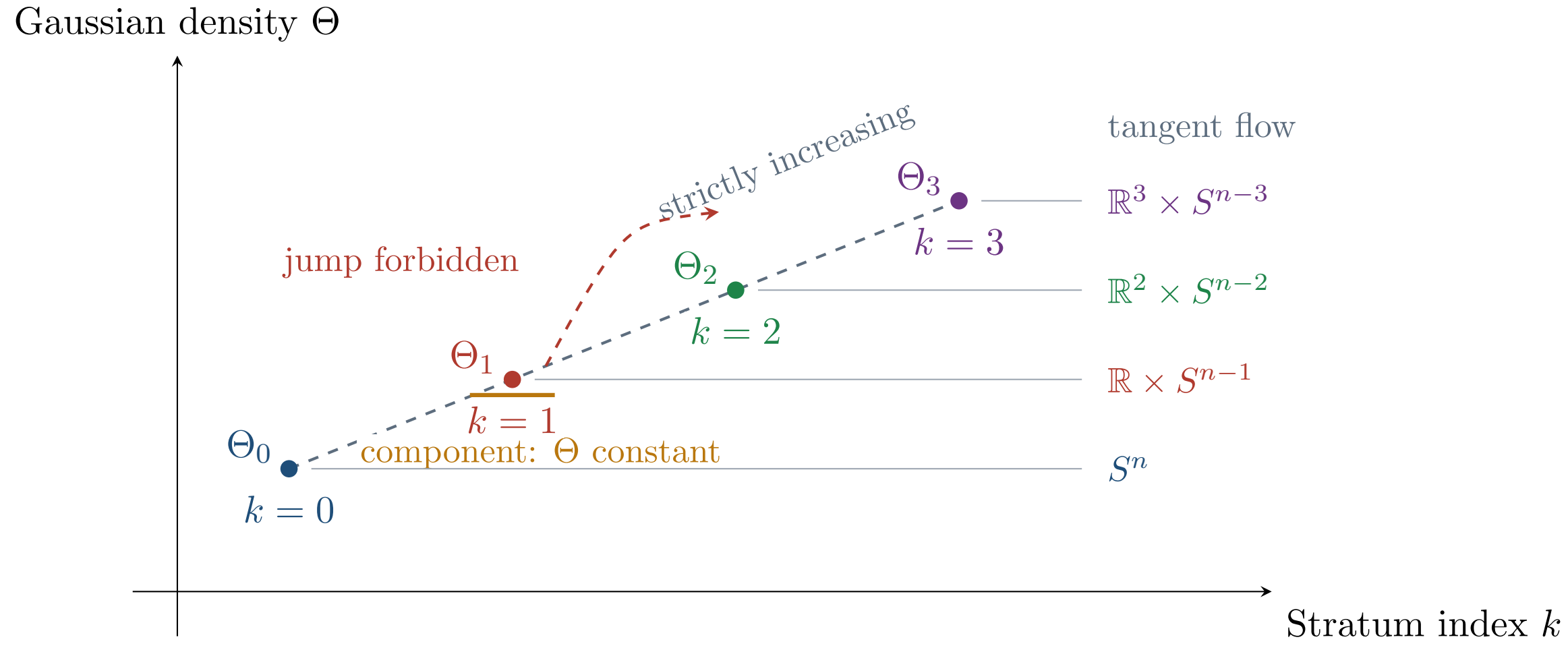
\begin{center}
\resizebox{\textwidth}{!}{%
\begin{tikzpicture}[scale=1.12, >=stealth]
  \draw[->, thin] (-0.4,0) -- (9.8,0) node[below right=1pt and 0pt, font=\small] {Stratum index $k$};
  \draw[->, thin] (0,-0.4) -- (0,4.8) node[above, font=\small] {Gaussian density $\Theta$};
  \draw[mygray, thick, dashed] (1,1.1) -- (3,1.9) -- (5,2.7) -- (7,3.5);
  \node[mygray, font=\footnotesize, rotate=22, fill=white, inner sep=1pt] at (5.45,3.85) {strictly increasing};
  \draw[myamber, very thick] (2.62,1.76) -- (3.38,1.76);
  \node[myamber, font=\footnotesize, anchor=south west, fill=white, inner sep=1pt] at (1.6,1.06) {component: $\Theta$ constant};
  \draw[myred, thick, dashed, ->] (3.3,2.02) .. controls (4.0,3.3) .. (4.85,3.4);
  \node[myred, font=\footnotesize, anchor=east, fill=white, inner sep=1pt] at (3.1,2.95) {jump forbidden};
  \draw[mygray!60, thin] (1.2,1.1) -- (8.1,1.1);
  \draw[mygray!60, thin] (3.2,1.9) -- (8.1,1.9);
  \draw[mygray!60, thin] (5.2,2.7) -- (8.1,2.7);
  \draw[mygray!60, thin] (7.2,3.5) -- (8.1,3.5);
  \node[anchor=west, font=\footnotesize, text=mygray] at (8.2,4.15) {tangent flow};
  \node[anchor=west, font=\footnotesize, text=myblue] at (8.2,1.1) {$S^n$};
  \node[anchor=west, font=\footnotesize, text=myred] at (8.2,1.9) {$\mathbb{R}\times S^{n-1}$};
  \node[anchor=west, font=\footnotesize, text=mygreen] at (8.2,2.7) {$\mathbb{R}^2\times S^{n-2}$};
  \node[anchor=west, font=\footnotesize, text=mypurple] at (8.2,3.5) {$\mathbb{R}^3\times S^{n-3}$};
  \fill[myblue] (1,1.1) circle (2.2pt) node[below=6pt, font=\small, text=myblue, fill=white, inner sep=1.5pt] {$k=0$} node[above left=0pt and 3pt, font=\small, text=myblue, fill=white, inner sep=1.5pt] {$\Theta_0$};
  \fill[myred] (3,1.9) circle (2.2pt) node[below=6pt, font=\small, text=myred, fill=white, inner sep=1.5pt] {$k=1$} node[above left=0pt and 3pt, font=\small, text=myred, fill=white, inner sep=1.5pt] {$\Theta_1$};
  \fill[mygreen] (5,2.7) circle (2.2pt) node[below=6pt, font=\small, text=mygreen, fill=white, inner sep=1.5pt] {$k=2$} node[above left=0pt and 3pt, font=\small, text=mygreen, fill=white, inner sep=1.5pt] {$\Theta_2$};
  \fill[mypurple] (7,3.5) circle (2.2pt) node[below=6pt, font=\small, text=mypurple, fill=white, inner sep=1.5pt] {$k=3$} node[above left=0pt and 3pt, font=\small, text=mypurple, fill=white, inner sep=1.5pt] {$\Theta_3$};
\end{tikzpicture}
}
\end{center}

\vspace{10pt}

\begin{rem}\label{remark:density-figure}
The horizontal coordinate records the stratum index and the vertical coordinate records the Gaussian density scale.
\end{rem}

\subsection{Brakke Flows and Compactness}\label{subsection:brakke-flows}

For the compactness arguments we work in the class of Brakke flows; the mean curvature flows considered in this paper belong to this class \cite{Brakke1978,Ilmanen1994}.

\begin{defn}\label{definition:brakke-flow}
A \textit{Brakke flow} $\mathcal{M}=\{\mu_t\}_{t\in I}$ in $\mathbb R^{n+1}$ is a family of Radon measures such that, for almost every $t$, the measure $\mu_t$ is associated with an $n$-dimensional integer-multiplicity rectifiable varifold. For every nonnegative $\phi\in C_c^2(\mathbb R^{n+1}\times I)$, the Brakke inequality is
\begin{equation}\label{equation:brakke-inequality}
\overline D_t\int\phi\,d\mu_t
\leq\int\left(\partial_t\phi-\phi|\mathcal H|^2+\langle\nabla\phi,\mathcal H\rangle\right)d\mu_t,
\end{equation}
where $\overline D_t$ denotes the limsup of difference quotients. The symbol $\nabla$ denotes the spatial gradient, while $\mathcal H$ is the mean curvature vector, interpreted through the first variation wherever it exists. The integral on the right is assigned the value $-\infty$ whenever it does not exist.
\end{defn}

\begin{rem}\label{remark:brakke-flow-conventions}
Following White, an integral Brakke flow is \textit{unit-regular} if every point of its space-time support with Gaussian density one is a regular point; equivalently, the flow is smooth in a two-sided parabolic neighborhood of every such point. This is the convention used in \cite[Section 2.2]{SunWangXue2025}. The prescribed flow in the main component theorem starts from a closed smooth embedded hypersurface, while the general compactness and quantitative-stratification theorems retain the generality of their cited versions.
\end{rem}

\begin{defn}\label{definition:entropy}
The \textit{entropy} of a Brakke flow $\mathcal{M}=\{\mu_t\}_{t\in I}$ is defined by first taking all spatial centers and all positive scales on each time slice, and then taking the supremum over time:
\begin{equation}\label{equation:entropy-definition}
\lambda(M_t):=\sup_{x\in\mathbb R^{n+1},\,\tau>0}F_{x,\tau}(M_t),
\qquad
\lambda(\mathcal{M}):=\sup_{t\in I}\lambda(M_t).
\end{equation}
This is the standard convention $\operatorname{Ent}[\mathcal M]=\sup_{t\in I}\operatorname{Ent}[\mu_t]$; see \cite[Section 1.3, (11)--(12)]{ChoiHaslhoferHershkovitsWhite2022}. Every Gaussian ratio $F_{X,r}(\mathcal M)=F_{x,r^2}(M_{t-r^2})$ used below is evaluated only when $t-r^2\in I$ and is bounded by $\lambda(\mathcal M)$. For a flow starting from a closed smooth hypersurface at $t=0$, monotonicity gives $\lambda(M_t)\leq\lambda(M_0)$ for every $t\geq0$; since the initial time is included, it follows that $\lambda(\mathcal{M})=\lambda(M_0)<\infty$.
\end{defn}

\begin{thm}\label{theorem:brakke-compactness}
Let $I\subset\mathbb R$ be a common open time interval, and let $\mathcal{M}^{(i)}$ be Brakke flows in $\mathbb R^{n+1}\times I$ with uniformly bounded entropy $\lambda(\mathcal M^{(i)})\leq\Lambda<\infty$. Then a subsequence converges as Brakke flows to a Brakke flow $\mathcal M^{(\infty)}$ on $\mathbb R^{n+1}\times I$, with convergence on every bounded spatial region and every compact time subinterval of $I$. After passing to a further subsequence, the time slices converge as varifolds for almost every $t\in I$. Moreover, for every fixed center $X=(x,t)$ and almost every $r>0$ satisfying $t-r^2\in I$, the Gaussian areas satisfy
\begin{equation}\label{equation:gaussian-lsc}
F_{X,r}(\mathcal{M}^{(\infty)}) \leq \liminf_{i \to \infty} F_{X,r}(\mathcal{M}^{(i)}).
\end{equation}
\end{thm}
\begin{rem}\label{remark:brakke-compactness-classical}
The compactness theorem is due to Brakke \cite{Brakke1978} and Ilmanen \cite{Ilmanen1994}, and rests on Allard's compactness theorem for integral varifolds \cite{Allard1972} together with lower semi-continuity of the $L^2$-norm of the mean curvature. The localized monotonicity formula supplies the mass bounds required for its application; see \cite[Section 2.3]{CheegerHaslhoferNaber2013}. For the last assertion, let $E\subset I$ be the exceptional time set outside which the selected time slices converge. Uniform entropy gives tightness for each fixed Gaussian weight. Indeed, for every $R>0$ and $\tau>0$,
\begin{equation*}
(4\pi\tau)^{-n/2}\int_{M_{t-\tau}\setminus B_R(x)}e^{-|y-x|^2/(4\tau)}\,d\mathcal H^n
\leq2^{n/2}e^{-R^2/(8\tau)}F_{x,2\tau}(M_{t-\tau})
\leq2^{n/2}e^{-R^2/(8\tau)}\Lambda .
\end{equation*}
Thus varifold convergence and integration over the tail yield \eqref{equation:gaussian-lsc} whenever $t-r^2\in I\setminus E$. Since $r\mapsto t-r^2$ maps $E$ to a set of Lebesgue measure zero on every bounded scale interval, this condition holds for almost every admissible $r$.
\end{rem}

\begin{rem}\label{remark:density-usc-from-lsc}
The localized monotonicity formula and Brakke compactness yield upper semi-continuity of the limiting Gaussian density on the support of the flow; see \cite[Section 3.1, (3.3)--(3.4)]{Colding2016}. Consequently, its superlevel sets are closed and its strict sublevel sets are open in $S$.
\end{rem}

\subsection{Parabolic Reifenberg Property}\label{subsection:reifenberg-property}
Reifenberg approximation compares a set at decreasing scales with affine planes. Toro, David, Kenig and Toro developed the bi-Lipschitz and vanishing-constant theories \cite{Toro1995,David2001}, while Colding and Minicozzi formulated the parabolic version for cylindrical singular sets \cite{Colding2016}. We distinguish the following one-sided and two-sided notions.

\begin{defn}\label{definition:reifenberg-vanishing}
For subsets $A, B \subset \mathbb{R}^{n+1} \times \mathbb{R}$, the \textit{parabolic Hausdorff distance} between them is
\begin{equation}\label{equation:parabolic-hausdorff-distance}
\mathrm{dist}_H(A, B) = \max\left\{ \sup_{a \in A} \inf_{b \in B} \mathrm{dist}_P(a, b), \; \sup_{b \in B} \inf_{a \in A} \mathrm{dist}_P(a, b) \right\},
\end{equation}
where $\mathrm{dist}_P$ is the parabolic distance in \eqref{equation:parabolic-distance}.
A subset $S \subset \mathbb{R}^{n+1} \times \mathbb{R}$ has the \textit{one-sided strong parabolic $k$-dimensional Reifenberg vanishing property} if there exists $\delta(r) \to 0$ as $r \to 0^+$ such that for all $(x, t) \in S$ and $0 < r \leq r_0$, there exists a $k$-plane $V_{x,t} \subset \mathbb{R}^{n+1} \times \{t\}$ with
\begin{equation}\label{equation:reifenberg-one-sided}
\PB_r(x, t) \cap S \subset \mathcal{P}T_{\delta(r) r}(V_{x,t}).
\end{equation}
It has the \textit{two-sided strong parabolic $k$-dimensional Reifenberg vanishing property} if instead the Hausdorff distance is small:
\begin{equation}\label{equation:reifenberg-two-sided}
\mathrm{dist}_H\big(\PB_r(x, t) \cap S, \; V_{x,t} \cap \PB_r(x, t)\big) \leq \delta(r) r.
\end{equation}
Here
\begin{equation}\label{equation:parabolic-tube}
\mathcal{P}T_\epsilon(T) = \left\{ (y, s) \in \mathbb{R}^{n+1} \times \mathbb{R} \mid \mathrm{dist}_P((y, s), T) < \epsilon \right\}
\end{equation}
denotes the \textit{$\epsilon$-parabolic tubular neighborhood} of $T$; it is an open set by the definition of the parabolic distance.
\end{defn}

\begin{rem}\label{remark:reifenberg-vanishing-scope}
The two-sided inclusion also requires points of the approximating plane to approach the set. At an isolated neckpinch whose approximating plane lies in the singular time-slice, this two-sided inclusion fails. The cylindrical theory uses the one-sided inclusion together with the regular distribution of approximating planes.
\end{rem}

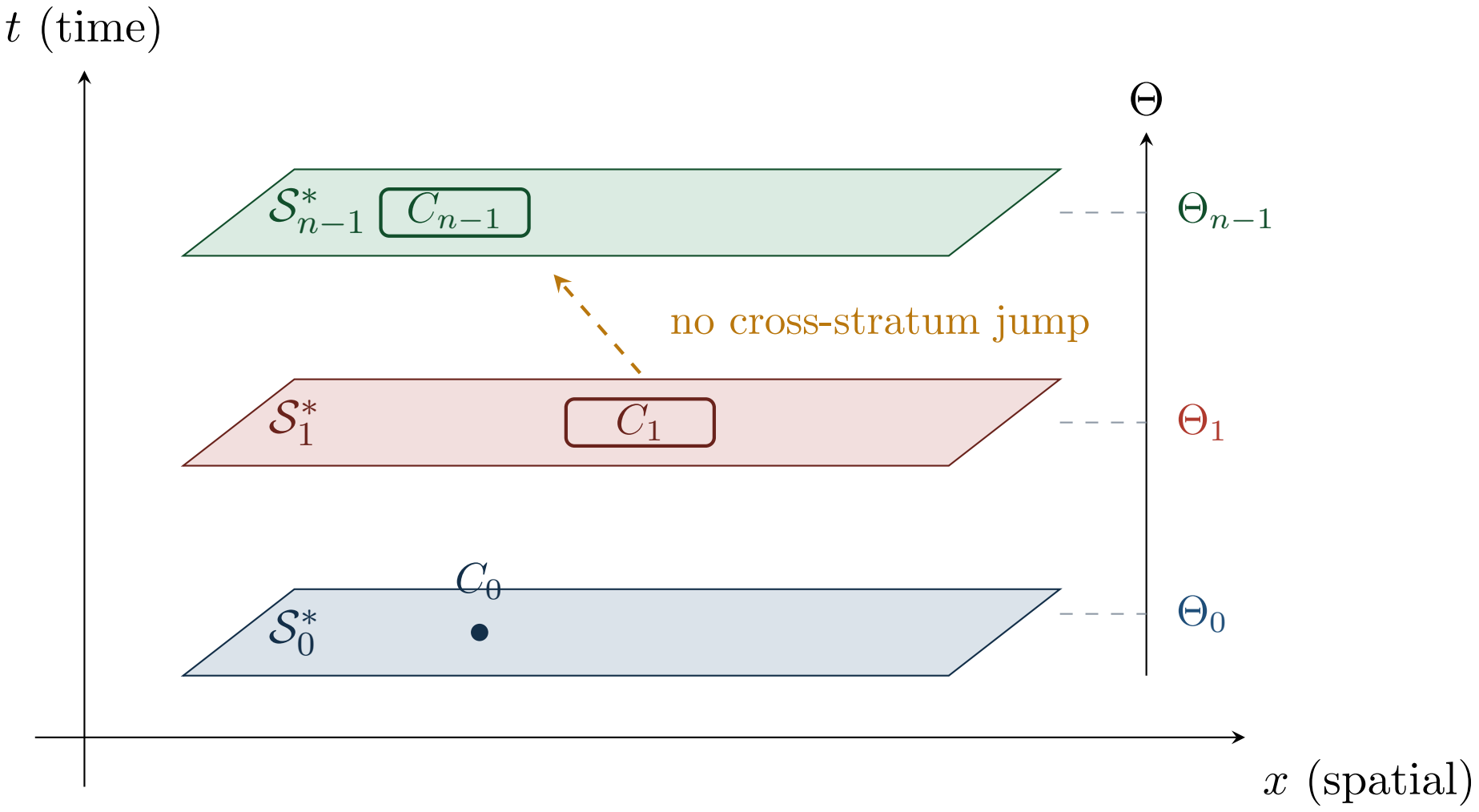
\begin{figure}[htbp]
\centering
\begin{tikzpicture}[scale=1.02, >=stealth]
  \draw[->, thin] (-0.4,0) -- (9.4,0) node[below right=1pt and 0pt, font=\small] {$x$ (spatial)};
  \draw[->, thin] (0,-0.4) -- (0,5.4) node[above, font=\small] {$t$ (time)};
  \fill[mygreen!16, draw=mygreen!60!black, thin] (0.8,3.9) -- (7.0,3.9) -- (7.9,4.6) -- (1.7,4.6) -- cycle;
  \node[mygreen!60!black, font=\small, anchor=west] at (1.35,4.25) {$\mathcal{S}_{n-1}^*$};
  \draw[mygreen!60!black, thick, rounded corners=2pt] (2.4,4.06) rectangle (3.6,4.44);
  \node[mygreen!60!black, font=\footnotesize] at (3.0,4.25) {$C_{n-1}$};
  \fill[myred!16, draw=myred!60!black, thin] (0.8,2.2) -- (7.0,2.2) -- (7.9,2.9) -- (1.7,2.9) -- cycle;
  \node[myred!60!black, font=\small, anchor=west] at (1.35,2.55) {$\mathcal{S}_1^*$};
  \draw[myred!60!black, thick, rounded corners=2pt] (3.9,2.36) rectangle (5.1,2.74);
  \node[myred!60!black, font=\footnotesize] at (4.5,2.55) {$C_1$};
  \fill[myblue!16, draw=myblue!60!black, thin] (0.8,0.5) -- (7.0,0.5) -- (7.9,1.2) -- (1.7,1.2) -- cycle;
  \node[myblue!60!black, font=\small, anchor=west] at (1.35,0.85) {$\mathcal{S}_0^*$};
  \fill[myblue!60!black] (3.2,0.85) circle (2pt);
  \node[myblue!60!black, font=\footnotesize, anchor=south] at (3.2,0.98) {$C_0$};
  \draw[->, thin] (8.6,0.5) -- (8.6,4.9) node[above, font=\small] {$\Theta$};
  \draw[mygray!70, dashed] (7.9,1.0) -- (8.6,1.0);
  \draw[mygray!70, dashed] (7.9,2.55) -- (8.6,2.55);
  \draw[mygray!70, dashed] (7.9,4.25) -- (8.6,4.25);
  \node[font=\footnotesize, text=myblue, anchor=west] at (8.7,1.0) {$\Theta_0$};
  \node[font=\footnotesize, text=myred, anchor=west] at (8.7,2.55) {$\Theta_1$};
  \node[font=\footnotesize, text=mygreen!60!black, anchor=west] at (8.7,4.25) {$\Theta_{n-1}$};
  \draw[myamber, thick, dashed, ->] (4.5,2.95) -- (3.8,3.75);
  \node[myamber, font=\footnotesize, anchor=west] at (4.6,3.35) {no cross-stratum jump};
\end{tikzpicture}
\caption{The stratified singular set: each connected component is confined to a single stratum, and the Gaussian density is strictly increasing across the strata.}
\label{fig:stratified-singular-set-3d}
\end{figure}

\begin{rem}\label{remark:reifenberg-flat-sets}
The vanishing property means that $S$ is approximated by a $k$-plane at arbitrarily small parabolic scales, with the error $\delta(r) \to 0$ improving as the scale shrinks; the interplay between Reifenberg flatness and doubling measures is surveyed in \cite{Toro1997}.
\end{rem}

\begin{rem}\label{remark:parabolic-dimension}
The parabolic norm of a spacetime point $X=(x,t)$ is $\|X\| = \max\{|x|, |t|^{1/2}\}$ \cite{White2005}. By \cite[Theorem 3(1)]{White2015}, where the ambient dimension is denoted $n$ whereas ours is $\mathbb{R}^{n+1}$, the spacetime singular set $S$ of mean-convex MCF has parabolic Hausdorff dimension at most $n-1$.
\end{rem}

\begin{rem}\label{remark:hong-wang}
Hong and Wang \cite{Hong2007} gave a direct geometric proof that a set satisfying the two-sided Reifenberg condition with a sufficiently small constant is locally a $C^\alpha$-topological disk, and extended the result to the parabolic space. This is the classical disk theorem. The cylindrical argument uses one-sided approximation because the two-sided condition fails at non-degenerate neckpinches (Remark \ref{remark:reifenberg-vanishing-scope}).
\end{rem}

\begin{thm}\label{theorem:parabolic-reifenberg}
Let $A$ be one of the compact sets in the Colding--Minicozzi decomposition of a cylindrical singular stratum. Then $A$ satisfies the strong vanishing parabolic Reifenberg property with an $f$-regular distribution of approximating planes, where $f$ satisfies Dini's condition. The projection of $A$ to the approximating plane is locally bi-Lipschitz onto its image, and $A$ is locally a Lipschitz graph with a quadratic time-coordinate estimate. The top cylindrical stratum has finite $\mathcal H^k_P$-measure and is a finite union of such sets; every lower cylindrical stratum is a countable union of such sets.
\end{thm}
\begin{rem}\label{remark:reifenberg-plane-regularity}
Theorem \ref{theorem:parabolic-reifenberg} combines \cite[Proposition 4.3 and Theorem 2.5]{Colding2016} with the finite and countable decompositions of \cite[Theorem 4.6]{Colding2016}. The graphical conclusion applies separately to each member of the decomposition. For a general abstract set, the one-sided tubular inclusion alone does not imply rectifiability: a non-rectifiable compact subset of a fixed $\ell$-plane satisfies that inclusion with zero error. The $f$-regular distribution of planes is therefore an essential geometric input.
\end{rem}

\subsection{H\"{o}lder Continuity for Parabolic Metrics}
Throughout this paper, H\"{o}lder continuity on singular sets is measured with respect to the parabolic metric, the natural scale for the path regularity analysis below. Two different estimates appear: parabolic $1/2$-H\"{o}lder bounds after Euclidean arclength reparametrization, and a quadratic estimate for the time coordinate on a Reifenberg-flat set. Their distinct roles are clarified in the remark following the general definition.

\begin{defn}\label{definition:holder-continuity}
Let $X\subset \mathbb{R}^{n+1}\times\mathbb{R}$ be a subset equipped with the parabolic distance $\mathrm{dist}_P$ (the parabolic distance \eqref{equation:parabolic-distance}), and let $(Y,d_Y)$ be an arbitrary metric space. A mapping $F:X\to Y$ is called \textbf{$\alpha$-parabolic H\"{o}lder continuous} for some $\alpha\in(0,1]$ if there exists a constant $C>0$ such that
\begin{equation*}
d_Y(F(p_1),F(p_2))\le C\cdot \mathrm{dist}_P(p_1,p_2)^\alpha,\quad \forall\,p_1,p_2\in X.
\end{equation*}
\end{defn}

\begin{rem}\label{remark:parabolic-exponents}
\begin{itemize}
\item[(1)] For continuous paths on singular components $C\subset \mathcal{S}_k^*$, Euclidean arclength parametrization can produce a parabolic $1/2$-H\"{o}lder estimate. The separate path condition used in the general-dimensional time-slice results allows a parabolic $\beta$-H\"older path for any $\beta\in(1/2,1]$ along the parameter interval; the Lipschitz case is $\beta=1$.
\item[(2)] On each local Reifenberg-flat neighborhood used below, the time projection map $t':\mathcal{S}_k^*\to\mathbb{R}$ sending a spacetime point $(y,s)\mapsto s$ satisfies $|t'(p_1)-t'(p_2)|\le C|x_1-x_2|^2$ in the spatial variables $x_i$ of $p_i=(x_i,s_i)$. Accordingly, we call this a quadratic time estimate rather than a standard H\"{o}lder exponent.
\end{itemize}
\end{rem}

\subsection{Equivalence of Stratification and Gaussian Density}
\label{subsection:stratification-gaussian-equivalence}

The stratified decomposition of $S$ (Definition \ref{definition:stratified-singular-set}) and the Gaussian density (Definition \ref{definition:gaussian-density}) are two tools for analyzing mean curvature flow singularities. The following lemma establishes an equivalence between them. Part (i) is related to results in \cite{Colding2016,Huisken1990,White1997}; we present a direct proof.

\begin{lem}\label{lemma:stratification-gaussian-equivalence}
Let $S = \bigsqcup_{k=0}^{n-1} \mathcal{S}_k^*$ be the stratified singular set of MCF with cylindrical singularities as defined in Definition \ref{definition:stratified-singular-set}, and let $\Theta_{x,t}$ denote the Gaussian density at singularity $(x,t) \in S$ as specified in Definition \ref{definition:gaussian-density}. Then:

\begin{itemize}
  \item[(i)] The Gaussian density $\Theta_{x,t}$ takes values only in the discrete set $\{ \Theta_0, \Theta_1, \dots, \Theta_{n-1} \}$ with strict monotonicity $\Theta_0 < \Theta_1 < \dots < \Theta_{n-1}$;
  \item[(ii)] For each $k \in \{0,1,\dots,n-1\}$, set $\mathcal{S}_k = \{ (x,t) \in S \mid \Theta_{x,t} \leq \Theta_k \}$, where $\Theta_k$ denotes the unique Gaussian density of singularities in $\mathcal{S}_k^*$;
  \item[(iii)] For each $k \in \{0,1,\dots,n-1\}$, set $\mathcal{S}_k^* = \{ (x,t) \in S \mid \Theta_{x,t} = \Theta_k \}$.
\end{itemize}
\end{lem}

 \begin{proof}
\textit{(i) Discreteness and strict monotonicity of the Gaussian density}

For $X\in\mathcal S_k^*$, every tangent flow is the multiplicity-one cylinder $\mathbb R^k\times S^{n-k}$ by Definition \ref{definition:cylindrical-singularity} and the uniqueness theorem of Colding--Minicozzi. Brakke-flow convergence and continuity of the Gaussian weight, together with the tightness supplied by the uniform entropy bound, identify $\Theta(X)$ with the Gaussian density of that tangent flow. Hence $\Theta(X)$ belongs to the finite set $\{\Theta_0,\dots,\Theta_{n-1}\}$; this density identity does not depend on uniqueness for its numerical value, while uniqueness identifies a single stratum index at $X$.

We next derive a closed form for $\Theta_k$, which will be used to verify strict monotonicity. After translating the cylindrical tangent flow by one time unit, its collapsing time is $1$ and its slices are
\begin{equation}\label{equation:tangent-flow-standard}
\mathcal{T}_s = \mathbb{R}^k \times S^{n-k}_{\sqrt{2(n-k)(1-s)}},
\end{equation}
whose spherical factor collapses at $s=1$. Since time translation preserves the Gaussian density and the Huisken Gaussian functional is constant along a self-similar tangent flow, we evaluate the density at the translated center $(x_0,1)$ through the parabolic limit
\begin{equation}\label{equation:theta-k-def}
\Theta_k = \lim_{\tau \to 0^+} (4\pi\tau)^{-n/2} \int_{\mathcal{T}_{1-\tau}} e^{-\frac{|y - x_0|^2}{4\tau}} \, d\mathcal{H}^n(y).
\end{equation}
Substituting $s=1-\tau$ into \eqref{equation:tangent-flow-standard} yields the spherical radius at scale $\tau$
\begin{equation}\label{equation:tangent-flow-substituted}
\mathcal{T}_{1-\tau} = \mathbb{R}^k \times S^{n-k}_{\sqrt{2(n-k)\tau}}.
\end{equation}
To evaluate the Gaussian integral, we decompose the spatial coordinate as $y=(z,w)$ with $z\in\mathbb{R}^k$ and $w\in S^{n-k}_{\sqrt{2(n-k)\tau}}$, and, placing the singular center $x_0$ on the axis of the cylinder, we obtain the squared-distance identity
\begin{equation}\label{equation:distance-decomp}
|y - x_0|^2 = |z|^2 + 2(n-k)\tau.
\end{equation}
The product structure of the underlying manifold, together with \eqref{equation:distance-decomp}, splits the $n$-dimensional Hausdorff integral into two lower-dimensional factors
\begin{equation}\label{equation:theta-k-split}
\int_{\mathcal{T}_{1-\tau}} e^{-\frac{|y-x_0|^2}{4\tau}} \, d\mathcal{H}^n(y)
= \left(\int_{\mathbb{R}^k} e^{-\frac{|z|^2}{4\tau}} \, dz\right)
\left(\int_{S^{n-k}_{\sqrt{2(n-k)\tau}}} e^{-\frac{n-k}{2}} \, d\mathcal{H}^{n-k}(w)\right).
\end{equation}
The Euclidean factor evaluates through the standard Gaussian formula
\begin{equation}\label{equation:gaussian-integral-standard}
\int_{\mathbb{R}^k} e^{-\frac{|z|^2}{4\tau}} \, dz = (4\pi\tau)^{k/2}.
\end{equation}
Let $\mathcal{H}^{n-k}_1$ denote the Hausdorff measure of the unit $(n-k)$-sphere. Since every point of $S^{n-k}_{\sqrt{2(n-k)\tau}}$ satisfies $|w|^2=2(n-k)\tau$, the exponential weight stays constant at $e^{-(n-k)/2}$, and the spherical area scaling law $\mathcal{H}^{n-k}(S_r^{n-k})=r^{n-k}\mathcal{H}^{n-k}_1$ furnishes
\begin{equation}\label{equation:sphere-integral}
\int_{S^{n-k}_{\sqrt{2(n-k)\tau}}} e^{-\frac{n-k}{2}} \, d\mathcal{H}^{n-k}(w)
= e^{-\frac{n-k}{2}} \big(2(n-k)\tau\big)^{\frac{n-k}{2}} \mathcal{H}^{n-k}_1.
\end{equation}
Substituting \eqref{equation:gaussian-integral-standard} and \eqref{equation:sphere-integral} into \eqref{equation:theta-k-split}, and observing both that the prefactor $(4\pi\tau)^{-n/2}$ combines with $(4\pi\tau)^{k/2}$ and $\tau^{(n-k)/2}$ and that every power of $\tau$ cancels, we arrive at the $\tau$-independent expression
\begin{equation}\label{equation:theta-k-explicit}
\Theta_k = (4\pi)^{\frac{k-n}{2}} e^{-\frac{n-k}{2}} \big(2(n-k)\big)^{\frac{n-k}{2}} \mathcal{H}^{n-k}_1.
\end{equation}
The surface area of the unit $(n-k)$-sphere reads
\begin{equation}\label{equation:unit-sphere-measure}
\mathcal{H}^{n-k}_1 = \frac{2\pi^{\frac{n-k+1}{2}}}{\Gamma\left(\frac{n-k+1}{2}\right)}.
\end{equation}
Furthermore, we merge the powers of $\pi$ through the algebraic identity
\begin{equation}\label{equation:pi-power-merge}
(4\pi)^{\frac{k-n}{2}}\pi^{\frac{n-k+1}{2}}
= 2^{k-n}\pi^{\frac{k-n}{2}}\pi^{\frac{n-k+1}{2}}
= 2^{k-n}\pi^{\frac{1}{2}}.
\end{equation}
Inserting \eqref{equation:unit-sphere-measure} and \eqref{equation:pi-power-merge} into \eqref{equation:theta-k-explicit}, and combining the residual factor $2$ of \eqref{equation:unit-sphere-measure} with $2^{k-n}$, we obtain the fully simplified closed form
\begin{equation}\label{equation:theta-k-simplified}
\Theta_k = 2^{\,k-n+1}\sqrt{\pi}\cdot \frac{\big(2(n-k)\big)^{\frac{n-k}{2}} e^{-\frac{n-k}{2}}}{\Gamma\left(\frac{n-k+1}{2}\right)}.
\end{equation}

To analyze monotonicity, we consider the consecutive density ratio
\begin{equation}\label{equation:density-ratio-def}
R_k \triangleq \frac{\Theta_{k+1}}{\Theta_k}.
\end{equation}
Since the ratio $R_k$ is meaningful precisely for $k\in\{0,1,\dots,n-2\}$, the integer $m:=n-k$ ranges over the finite set $\{2,3,\dots,n\}$ throughout the argument. Substituting \eqref{equation:theta-k-simplified} into \eqref{equation:density-ratio-def} separates $R_k$ into four multiplicative factors
\begin{equation}\label{equation:ratio-decompose}
R_k = \underbrace{\frac{2^{\,k+2-n}}{2^{\,k+1-n}}}_A
\cdot \underbrace{\frac{\big(2(n-k-1)\big)^{\frac{n-k-1}{2}}}{\big(2(n-k)\big)^{\frac{n-k}{2}}}}_B
\cdot \underbrace{\frac{e^{-\frac{n-k-1}{2}}}{e^{-\frac{n-k}{2}}}}_C
\cdot \underbrace{\frac{\Gamma\left(\frac{n-k+1}{2}\right)}{\Gamma\left(\frac{n-k}{2}\right)}}_E.
\end{equation}
Direct simplification produces $A=2$ and $C=\sqrt{e}$, whereas an exponent rearrangement of factor $B$ under the substitution $m=n-k$ furnishes
\begin{equation}\label{equation:factor-B-simplify}
B = \frac{2^{\frac{m-1}{2}}(m-1)^{\frac{m-1}{2}}}{2^{\frac{m}{2}}\, m^{\frac{m}{2}}}
= \frac{1}{\sqrt{2}}\left(\frac{m-1}{m}\right)^{\frac{m-1}{2}}\frac{1}{\sqrt{m}}.
\end{equation}
Multiplying the factor $A=2$ by the coefficient $1/\sqrt{2}$ of \eqref{equation:factor-B-simplify} leaves $\sqrt{2}$, which absorbs with $C=\sqrt{e}$ into $\sqrt{2e}$, and consequently we obtain
\begin{equation}\label{equation:ratio-simplified}
R_k = \sqrt{2e}\cdot \frac{1}{\sqrt{m}}\left(\frac{m-1}{m}\right)^{\frac{m-1}{2}} \cdot \frac{\Gamma\left(\frac{m+1}{2}\right)}{\Gamma\left(\frac{m}{2}\right)},
\qquad m\in\{2,\dots,n\}.
\end{equation}

To bound \eqref{equation:ratio-simplified} from below, we employ the classical Gamma-function inequality of Kershaw \cite{Kershaw1983}. After his parameter $x$ is replaced by $x-\frac12$, his first double inequality with $s=\frac12$ yields $\frac{\Gamma(x+\frac12)}{\Gamma(x)}>\sqrt{x-\frac14}$ for $x>\frac12$. With $x=\frac m2$ and $m\ge2$, we therefore obtain
\begin{equation}\label{equation:gamma-ratio-lower}
\frac{\Gamma\left(\frac{m+1}{2}\right)}{\Gamma\left(\frac{m}{2}\right)} > \sqrt{\frac{m}{2}-\frac14} = \frac{\sqrt{2m-1}}{2}.
\end{equation}
Inserting \eqref{equation:gamma-ratio-lower} into \eqref{equation:ratio-simplified}, we acquire the strict lower estimate
\begin{equation}\label{equation:Rk-lower-bound}
R_k > \frac{\sqrt{2e}}{2}\cdot\frac{\sqrt{2m-1}}{\sqrt{m}}\left(\frac{m-1}{m}\right)^{\frac{m-1}{2}} =: h(m),
\end{equation}
whose square admits the compact form
\begin{equation}\label{equation:h-squared}
h(m)^2 = \frac{e}{2}\left(2-\frac{1}{m}\right)\left(1-\frac{1}{m}\right)^{m-1}.
\end{equation}
Taking logarithms of \eqref{equation:h-squared}, we introduce the auxiliary function
\begin{equation}\label{equation:phi-def}
\phi(m) = \ln h(m)^2 = 1 - \ln 2 + \ln\!\left(2-\frac{1}{m}\right) + (m-1)\ln\!\left(1-\frac{1}{m}\right),\qquad m\ge 2.
\end{equation}
Differentiating \eqref{equation:phi-def} and expanding both $\frac{1}{2m^2-m}=\sum_{j\ge2}2^{-(j-1)}m^{-j}$ and $\ln(1-\frac1m)+\frac1m=-\sum_{j\ge2}j^{-1}m^{-j}$ into convergent series for $m>1$, we combine the two expansions termwise to obtain
\begin{equation}\label{equation:phi-derivative}
\phi'(m) = \sum_{j=2}^{\infty}\left(\frac{1}{2^{\,j-1}}-\frac{1}{j}\right)\frac{1}{m^{j}}.
\end{equation}
The term at $j=2$ vanishes identically, whereas every term with $j\ge3$ is negative because $2^{\,j-1}>j$, and hence \eqref{equation:phi-derivative} enforces $\phi'(m)<0$ for all $m\ge2$. Moreover, since $\ln(2-\frac1m)\to\ln2$ and $(m-1)\ln(1-\frac1m)\to-1$ as $m\to\infty$, the function attains the boundary value
\begin{equation}\label{equation:phi-limit}
\lim_{m\to\infty}\phi(m) = 1 - \ln 2 + \ln 2 - 1 = 0.
\end{equation}
Consequently, the strict decrease of $\phi$ together with the vanishing boundary value \eqref{equation:phi-limit} forces
\begin{equation}\label{equation:phi-positive}
\phi(m) > \lim_{m'\to\infty}\phi(m') = 0,\qquad \forall\, m\in\{2,\dots,n\},
\end{equation}
whence exponentiation of \eqref{equation:phi-positive} produces $h(m)^2=e^{\phi(m)}>1$ and therefore $h(m)>1$. Combining this strict lower bound with \eqref{equation:Rk-lower-bound}, we conclude
\begin{equation}\label{equation:Rk-greater-one}
R_k = \frac{\Theta_{k+1}}{\Theta_k} > h(m) > 1,\qquad \forall\, k\in\{0,1,\dots,n-2\},
\end{equation}
which is equivalent to the strict monotonicity chain
\begin{equation}\label{equation:monotone-chain}
\Theta_0 < \Theta_1 < \dots < \Theta_{n-1}.
\end{equation}

\textit{(ii) Proof of $\mathcal{S}_k = \{ (x,t) \mid \Theta_{x,t} \leq \Theta_k \}$}

By Definition \ref{definition:stratified-singular-set}, the set $\mathcal{S}_k$ collects every spacetime singular point whose unique tangent flow $\mathbb{R}^l\times S^{n-l}$ carries a Euclidean spine of dimension $l\le k$. For such a point, the closed form \eqref{equation:theta-k-simplified} assigns the Gaussian density $\Theta_{x,t}=\Theta_l$, and the monotonicity chain \eqref{equation:monotone-chain} enforces $\Theta_l\le\Theta_k$ whenever $l\le k$, hence the forward inclusion
\begin{equation}\label{equation:sk-forward-inclusion}
\mathcal{S}_k \subseteq \{ (x,t)\in S \mid \Theta_{x,t}\le\Theta_k \}.
\end{equation}
Conversely, we fix an arbitrary point $(x,t)\in S$ with $\Theta_{x,t}\le\Theta_k$. The discreteness established in part (i) forces $\Theta_{x,t}=\Theta_l$ for a unique index $l$, whereas \eqref{equation:monotone-chain} combined with $\Theta_l\le\Theta_k$ excludes every $l>k$ and thus imposes $l\le k$. Therefore the spine dimension of its tangent flow does not exceed $k$, and therefore $(x,t)\in\mathcal{S}_k$, which delivers the reverse inclusion
\begin{equation}\label{equation:sk-reverse-inclusion}
\{ (x,t)\in S \mid \Theta_{x,t}\le\Theta_k \} \subseteq \mathcal{S}_k.
\end{equation}
The two inclusions \eqref{equation:sk-forward-inclusion} and \eqref{equation:sk-reverse-inclusion} jointly complete the set identity.

\textit{(iii) Proof of $\mathcal{S}_k^* = \{ (x,t) \mid \Theta_{x,t} = \Theta_k \}$}

The stratification identity $\mathcal{S}_k^* = \mathcal{S}_k \setminus \mathcal{S}_{k-1}$ originates directly from Definition \ref{definition:stratified-singular-set}, and we adopt the conventional stipulation $\mathcal{S}_{-1}=\emptyset$ to unify the index range for every $k$. From the result of part (ii), the two adjacent strata read
\begin{equation}\label{eq:sk-skminus1}
\mathcal{S}_k=\{ (x,t)\in S \mid \Theta_{x,t}\leq\Theta_k \},\quad \mathcal{S}_{k-1} = \{ (x,t)\in S \mid \Theta_{x,t}\leq\Theta_{k-1} \}.
\end{equation}
Since the strict monotonicity $\Theta_{k-1}<\Theta_k$ recorded in \eqref{equation:monotone-chain} leaves no admissible density value inside the half-open gap $(\Theta_{k-1},\Theta_k)$ other than $\Theta_k$ itself, the set difference collapses to
\begin{equation}\label{equation:set-difference-identity}
\{ \Theta_{x,t} \leq \Theta_k \} \setminus \{ \Theta_{x,t} \leq \Theta_{k-1} \} = \{ \Theta_{x,t} = \Theta_k \}.
\end{equation}
Substituting \eqref{eq:sk-skminus1} into $\mathcal{S}_k^*=\mathcal{S}_k\setminus\mathcal{S}_{k-1}$ and using \eqref{equation:set-difference-identity}, we obtain the characterization $\mathcal{S}_k^* = \{ (x,t) \in S \mid \Theta_{x,t} = \Theta_k \}$, which finishes the proof.
\end{proof}

\begin{rem}\label{remark:kershaw}
Kershaw's first double inequality \cite{Kershaw1983} states that $\Gamma(X+1)/\Gamma(X+s)>(X+s/2)^{1-s}$ for $X>0$ and $0<s<1$. Taking $s=\frac12$ and writing $X=x-\frac12$, we obtain $\frac{\Gamma(x+\frac12)}{\Gamma(x)} > \sqrt{x-\frac14}$ for $x > \frac12$. For our application we only need $x = m/2$ with $m \geq 2$, which lies strictly inside this parameter range.
\end{rem}

\begin{rem}\label{remark:theta-explicit-values}
The explicit formula \eqref{equation:theta-k-simplified} computes the Gaussian density of each stratum:
\begin{equation}\label{equation:theta-01-values}
\Theta_0 = \frac{2^{\,1-n}\sqrt{\pi}\,(2n)^{\frac{n}{2}} e^{-\frac{n}{2}}}{\Gamma\left(\frac{n+1}{2}\right)}, \qquad
\Theta_1 = \frac{2^{\,2-n}\sqrt{\pi}\,(2(n-1))^{\frac{n-1}{2}} e^{-\frac{n-1}{2}}}{\Gamma\left(\frac{n}{2}\right)}.
\end{equation}
For $n = 2$ these read $\Theta_0 = 4/e \approx 1.4715$ (the shrinking sphere $S^2$) and $\Theta_1 = \sqrt{2\pi/e} \approx 1.5203$ (the shrinking cylinder $\mathbb{R} \times S^1$). Each $\Theta_k > 1$: the value $\Theta_k$ is the entropy of the cylindrical shrinker $\mathbb{R}^k \times S^{n-k}$, and entropy rigidity identifies entropy one with a multiplicity-one hyperplane \cite{Colding2012}.

The structure theory of Colding and Minicozzi uses the finiteness and strict ordering of the cylindrical density values. Our calculation evaluates the full Gaussian integral, records the resulting closed form, and obtains the quantitative lower bound \eqref{equation:Rk-lower-bound} for every successive ratio. It therefore supplies explicit constants for the density argument.
\end{rem}

\begin{rem}\label{remark:density-discreteness-source}
Convergence of Gaussian ratios identifies the density at $X$ with the density of every tangent flow at $X$. Since all cylindrical tangent flows belong to $\{\mathbb R^j\times S^{n-j}:0\leq j\leq n-1\}$, the density lies in the corresponding finite set even before selecting a tangent-flow limit. The uniqueness theorem of Colding and Minicozzi \cite{Colding2015b} additionally assigns one cylinder and one axis to $X$, and hence identifies a unique stratum index.
\end{rem}

\begin{prop}\label{proposition:h1-equivalent-forms}
Assume that $S$ is compact, and define the index function $\iota:S\to\{0,\dots,n-1\}$ by $\iota(X)=k$ precisely when $X\in\mathcal S_k^*$. Under the density characterization of Lemma \ref{lemma:stratification-gaussian-equivalence}, the following statements are equivalent:
\begin{itemize}
\item[(i)] Hypothesis \ref{hyp:H1} holds;
\item[(ii)] the index function $\iota$ is locally constant on $S$;
\item[(iii)] the Gaussian density $\Theta:S\to\mathbb R$ is continuous;
\item[(iv)] every exact stratum $\mathcal S_k^*$ is both open and closed in $S$;
\item[(v)] every exact stratum $\mathcal S_k^*$ is compact.
\end{itemize}
\end{prop}

\begin{proof}
Fix $X\in\mathcal S_k^*$. Upper semicontinuity and the strict ordering of the finitely many density values give a neighborhood $U_X$ of $X$ in $S$ such that $\iota(Y)\le k$ for every $Y\in U_X$. If H1 holds, after shrinking $U_X$ there are also no points with $\iota(Y)<k$, and hence $\iota$ is constant on $U_X$. Conversely, local constancy of $\iota$ immediately excludes every lower-index point near $X$, which is H1. Thus (i) and (ii) are equivalent.

The finitely many values $\Theta_0,\dots,\Theta_{n-1}$ are strictly separated. Under this separation, the function $\Theta$ is continuous if and only if it is locally constant. Since $\Theta(X)=\Theta_{\iota(X)}$, this is precisely (ii), proving equivalence of (ii) and (iii).

If (ii) holds, every exact stratum is open in $S$. For each fixed $k$, the complement
\begin{equation*}
S\setminus\mathcal S_k^*=\bigcup_{m\ne k}\mathcal S_m^*
\end{equation*}
is a finite union of open sets, and hence $\mathcal S_k^*$ is also closed. Conversely, if every exact stratum is clopen, then the stratum containing a point is itself an open neighborhood on which $\iota$ is constant. Thus (ii) and (iv) are equivalent.

Finally, a clopen subset of the compact space $S$ is compact because it is closed. Conversely, a compact subset of the Hausdorff space $S$ is closed; if every exact stratum is closed, then every exact stratum is also open because its complement is a finite union of closed strata. Therefore (iv) and (v) are equivalent, completing the proof.
\end{proof}

\begin{rem}\label{remark:h1-equivalence-scope}
The compactness in part (v) concerns each exact stratum, not a truncated quantitative stratum or a cumulative stratum $\mathcal S_k$. The proposition also shows that replacing H1 by continuity of $\Theta$ or by compactness of all exact strata gives an equivalent formulation, not a weaker assumption.
\end{rem}

\subsection{Compactness of the Singular Set}\label{section:singular-set-compactness-appendix}

Colding and Minicozzi's compactness theorem is used in the following form.

\begin{prop}\label{proposition:singular-set-compactness}
Let \( M_t \subset \mathbb{R}^{n+1} \) be a mean curvature flow evolving from a closed smooth embedded hypersurface with only cylindrical singularities. Define the space-time singular set by
\begin{equation}\label{equation:singular-set-definition}
S = \left\{ (x, t) \in \mathbb{R}^{n+1} \times \mathbb{R} \,\big|\, (x,t) \text{ is a singularity of } M_t \right\}.
\end{equation}
Then \( S \) is a compact subset of \( \mathbb{R}^{n+1} \times \mathbb{R} \).
\end{prop}
\begin{rem}\label{remark:singular-set-compactness-source}
This is the compactness statement of \cite[Section 4]{Colding2016}: boundedness follows from the compact initial hypersurface and finite extinction time, while closedness follows from the local regularity theorem.
\end{rem}

\begin{rem}\label{remark:compactness-prerequisite}
The compactness of the space-time singular set $S$ is a prerequisite for the finiteness of connected components established in Theorem \ref{theorem:main-finiteness}. A compact metric space can have infinitely many connected components (for example, the Cantor set has uncountably many components, each a singleton), hence compactness alone does not imply finiteness. The additional structure provided by the stratification and the Gaussian density is essential: each stratum is compact and has relatively open components under Hypotheses \ref{hyp:H1} and \ref{hyp:H2}. The open-component argument then yields finiteness of the components of each stratum.
\end{rem}

\begin{rem}\label{remark:closedness-argument-input}
The closedness of the space-time singular set follows from upper semi-continuity of the Gaussian density together with a uniform density gap at singular points. If $X_i\in S$ converge to $X$, then upper semi-continuity and the inequality $\Theta(X_i)\geq\Theta_0>1$ yield $\Theta(X)\geq\Theta_0>1$. A uniform density gap above $1$ in fact holds without any cylindrical assumption: by White's local regularity theorem \cite{White2005}, there is a universal constant $\varepsilon_0 > 0$ such that every singular point of a mean curvature flow starting from a closed embedded hypersurface has Gaussian density at least $1 + \varepsilon_0$. The same theorem excludes a regular limit point with density greater than $1$, and hence proves closedness for such general flows as well. The cylindrical framework enters the present argument through the explicit threshold $\Theta_0$ used in the quantitative stratification.
\end{rem}

\begin{rem}\label{remark:boundedness-argument-input}
If $M_0\subset B_{R_0}(0)$, comparison with the shrinking sphere of initial radius $R_0$ yields $M_t\subset\overline B_{R(t)}(0)$ for $R(t)=\sqrt{R_0^2-2nt}$ and $0\le t<R_0^2/(2n)$; see \cite{Huisken1990}. Thus the flow remains in a fixed compact spatial region and has finite extinction time.
\end{rem}

\section{Quantitative Properties of the Cylindrical Strata}\label{section:stratum-properties}
We recall the stratum properties established by Colding and Minicozzi \cite{Colding2016} and record the statements used in the main argument.

\subsection{Stratum Compactness and Regularity}

This subsection records the compactness and regularity statements. The following lemma is \cite[Lemma 4.1]{Colding2016}.

 \begin{lem}\label{lemma:stratum-compactness}
The following conclusions hold:
\begin{itemize}
  \item[(1)] The top stratum $\mathcal{S}_{n-1}^*$ is compact;
  \item[(2)] For any $k \in \{0, 1, \dots, n-2\}$ and $\epsilon > 0$, the truncated stratum $K_{k, \epsilon} := \mathcal{S}_k^* \setminus \mathcal{P}T_\epsilon(S \setminus \mathcal{S}_k)$ is compact.
\end{itemize}
\end{lem}

\begin{exa}\label{example:low-dim-compactness}
For $n=2$ (ambient $\mathbb{R}^3$), the top stratum $\mathcal{S}_1^*$ consists of points with tangent flow $\mathbb{R} \times S^1$, and part (1) applies directly: $\mathcal{S}_1^* = \{\Theta \geq \Theta_1\}$ is closed, hence compact. For $n=3$ (ambient $\mathbb{R}^4$), the top stratum $\mathcal{S}_2^*$ with tangent flows $\mathbb{R}^2 \times S^1$ is compact by the same argument, while the truncated sets $K_{k,\epsilon}$ for $k = 0, 1$ are compact by part (2).
\end{exa}

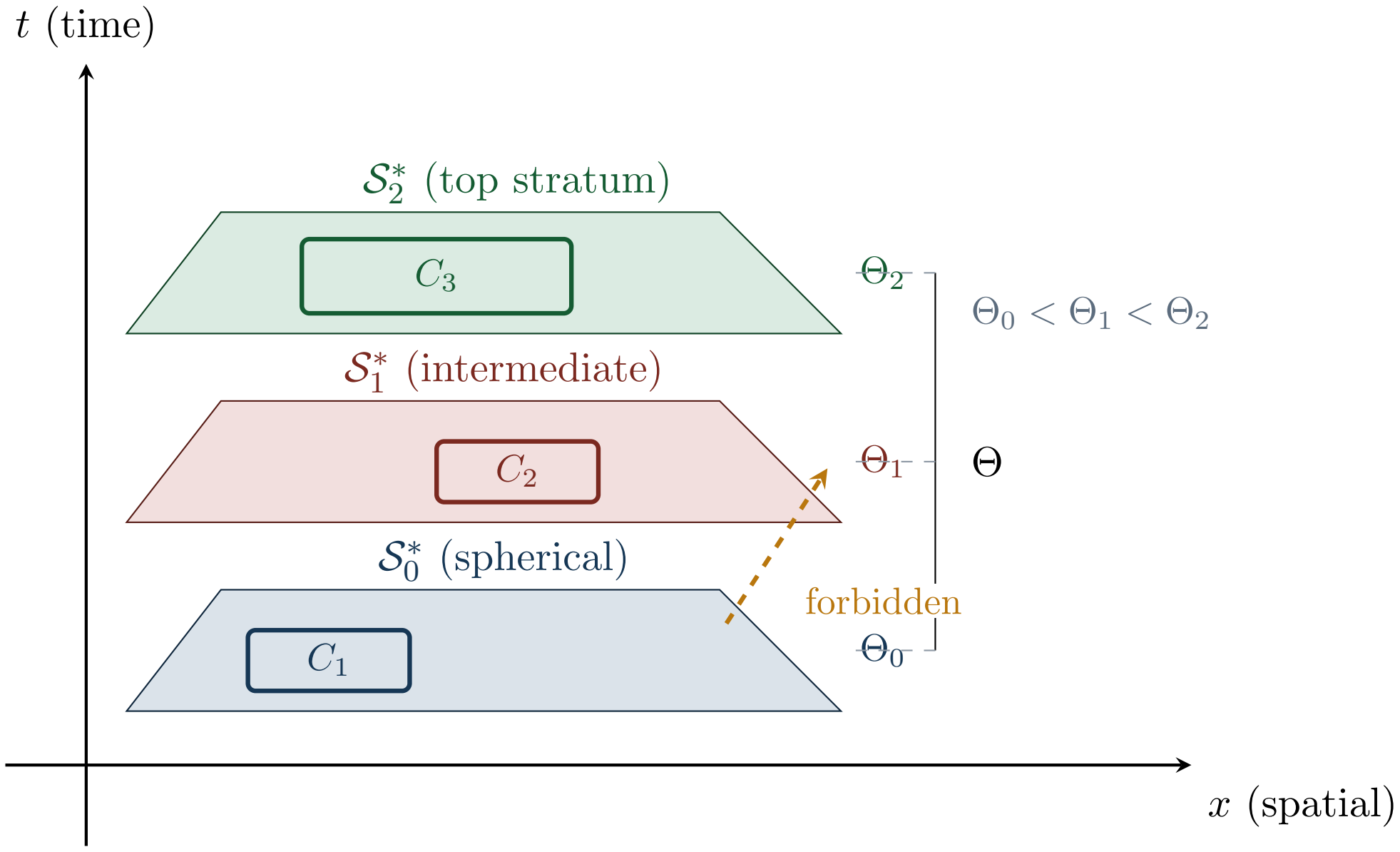
\begin{center}
\begin{tikzpicture}[scale=1.25, >=stealth]
  \draw[thick,->] (-0.6,0) -- (8.2,0) node[below right=1pt and 0pt, font=\small] {$x$ (spatial)};
  \draw[thick,->] (0,-0.6) -- (0,5.2) node[above, font=\small] {$t$ (time)};

  \fill[myblue!16, draw=myblue!50!black, thin] (0.3,0.4) -- (5.6,0.4) -- (4.7,1.3) -- (1.0,1.3) -- cycle;
  \node[myblue!70!black, font=\small, anchor=south, fill=white, inner sep=1pt] at (3.1,1.33) {$\mathcal{S}_0^*$ (spherical)};
  \draw[myblue!70!black, very thick, rounded corners=2pt] (1.2,0.55) rectangle (2.4,1.0);
  \node[myblue!70!black, font=\footnotesize] at (1.8,0.78) {$C_1$};

  \fill[myred!16, draw=myred!50!black, thin] (0.3,1.8) -- (5.6,1.8) -- (4.7,2.7) -- (1.0,2.7) -- cycle;
  \node[myred!70!black, font=\small, anchor=south, fill=white, inner sep=1pt] at (3.1,2.73) {$\mathcal{S}_1^*$ (intermediate)};
  \draw[myred!70!black, very thick, rounded corners=2pt] (2.6,1.95) rectangle (3.8,2.4);
  \node[myred!70!black, font=\footnotesize] at (3.2,2.18) {$C_2$};

  \fill[mygreen!16, draw=mygreen!50!black, thin] (0.3,3.2) -- (5.6,3.2) -- (4.7,4.1) -- (1.0,4.1) -- cycle;
  \node[mygreen!70!black, font=\small, anchor=south, fill=white, inner sep=1pt] at (3.2,4.13) {$\mathcal{S}_2^*$ (top stratum)};
  \draw[mygreen!70!black, very thick, rounded corners=2pt] (1.6,3.35) rectangle (3.6,3.9);
  \node[mygreen!70!black, font=\footnotesize] at (2.6,3.63) {$C_3$};

  \draw[thin] (6.3,0.85) -- (6.3,3.65);
  \node[font=\small, anchor=west] at (6.45,2.25) {$\Theta$};
  \node[font=\footnotesize, text=myblue!70!black, anchor=east] at (6.2,0.85) {$\Theta_0$};
  \node[font=\footnotesize, text=myred!70!black, anchor=east] at (6.2,2.25) {$\Theta_1$};
  \node[font=\footnotesize, text=mygreen!70!black, anchor=east] at (6.2,3.65) {$\Theta_2$};
  \draw[mygray!70, dashed] (6.3,0.85) -- (5.7,0.85);
  \draw[mygray!70, dashed] (6.3,2.25) -- (5.7,2.25);
  \draw[mygray!70, dashed] (6.3,3.65) -- (5.7,3.65);
  \node[mygray, font=\footnotesize, anchor=west] at (6.45,3.35) {$\Theta_0<\Theta_1<\Theta_2$};

  \draw[myamber, very thick, dashed, ->] (4.75,1.05) -- (5.5,2.2);
  \node[myamber, font=\footnotesize, anchor=north west, fill=white, inner sep=1pt] at (5.3,1.35) {forbidden};
\end{tikzpicture}
\end{center}

\vspace{10pt}

\begin{lem}\label{lemma:spherical-singularity-isolation}
The lowest stratum $\mathcal{S}_0^*$ (tangent flow $S^n$) consists of isolated points: for each $y = (x_0, t_0) \in \mathcal{S}_0^*$, there exists $r_y > 0$ such that $\PB_{r_y}(y) \cap S = \{y\}$.
\end{lem}

\begin{rem}\label{remark:isolation-source}
Lemma \ref{lemma:spherical-singularity-isolation} is \cite[Lemma 4.2]{Colding2016}.
\end{rem}

The following lemma corresponds to the structure theorem of Colding and Minicozzi \cite{Colding2016}.
\begin{lem}\label{lemma:stratum-regularity}
For each $k\in\{0,\dots,n-1\}$, the stratum $\mathcal S_k^*$ admits the countable decomposition into sets with strong vanishing Reifenberg approximation, finite Lipschitz coverings and local $2$-H\"older graph structure stated in \cite[Theorem 4.6]{Colding2016}. For the top stratum the Lipschitz covering is finite without a countable truncation.
\end{lem}

\begin{rem}\label{remark:connection-naber2017}
The Rectifiable-Reifenberg theorem of Naber and Valtorta \cite{Naber2017} is a stationary harmonic-map theorem and supplies background for the Reifenberg approach. The cylindrical structure theorem used in Lemma \ref{lemma:stratum-regularity} is the parabolic theorem of Colding and Minicozzi \cite[Theorem 4.6]{Colding2016}.
\end{rem}

\subsection{Component Openness of Strata}
Hypothesis \ref{hypothesis:component-structure} supplies relatively open components in each entire stratum $\mathcal S_k^*$. The isolated lowest stratum and the smooth-curve examples verify this property directly. For a general stratum, the countable Lipschitz pieces in Lemma \ref{lemma:stratum-regularity} provide geometric charts on the truncated pieces, while the global component argument below uses component openness on $\mathcal S_k^*$ itself.

\begin{rem}\label{remark:truncation-local-connectivity}
The truncated sets $\mathcal S_{k,i}$ in Lemma \ref{lemma:stratum-regularity} consist of points at parabolic distance at least $1/i$ from the higher strata and satisfy $\mathcal S_k^*=\bigcup_i\mathcal S_{k,i}$. Their finite Lipschitz coverings control the geometry of each truncation. Hypothesis \ref{hyp:H2} complements this exhaustion by making every component open in the union. We therefore apply the component-counting argument to the compact space $\mathcal S_k^*$ with relatively open components.
\end{rem}

\begin{rem}\label{remark:local-connectivity-components}
Local connectedness implies that connected components are open, but openness of components is strictly weaker. Combined with compactness, this weaker property already yields finiteness of the connected components of $\mathcal{S}_k^*$.
\end{rem}
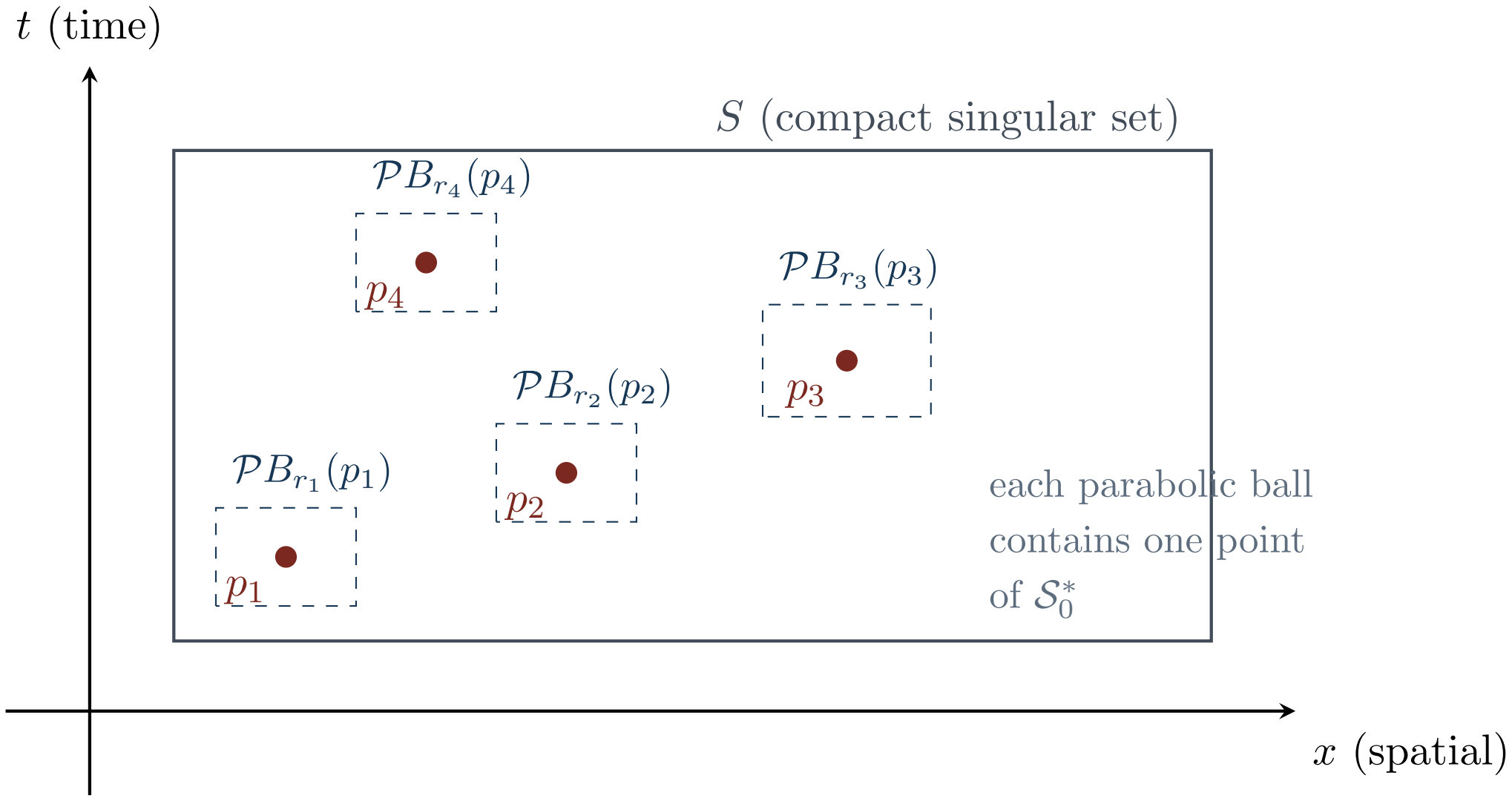
\begin{tikzpicture}[scale=1.25, >=stealth]
  \draw[thick,->] (-0.6,0) -- (8.6,0) node[below right=1pt and 0pt, font=\small] {$x$ (spatial)};
  \draw[thick,->] (0,-0.6) -- (0,4.6) node[above, font=\small] {$t$ (time)};

  \draw[mygray!70!black, thick] (0.6,0.5) rectangle (8.0,4.0);
  \node[mygray!70!black, font=\small, anchor=south east] at (7.9,3.95) {$S$ (compact singular set)};

  \fill[myred!70!black] (1.4,1.1) circle (2.2pt) node[below left=1pt and 1pt, font=\small, text=myred!70!black] {$p_1$};
  \fill[myred!70!black] (3.4,1.7) circle (2.2pt) node[below left=1pt and 1pt, font=\small, text=myred!70!black] {$p_2$};
  \fill[myred!70!black] (5.4,2.5) circle (2.2pt) node[below left=1pt and 1pt, font=\small, text=myred!70!black] {$p_3$};
  \fill[myred!70!black] (2.4,3.2) circle (2.2pt) node[below left=1pt and 1pt, font=\small, text=myred!70!black] {$p_4$};

  \draw[myblue!70!black, dashed] (0.9,0.75) rectangle (1.9,1.45);
  \node[myblue!70!black, font=\footnotesize, anchor=south west] at (0.9,1.45) {$\PB_{r_1}(p_1)$};
  \draw[myblue!70!black, dashed] (2.9,1.35) rectangle (3.9,2.05);
  \node[myblue!70!black, font=\footnotesize, anchor=south west] at (2.9,2.05) {$\PB_{r_2}(p_2)$};
  \draw[myblue!70!black, dashed] (4.8,2.1) rectangle (6.0,2.9);
  \node[myblue!70!black, font=\footnotesize, anchor=south west] at (4.8,2.9) {$\PB_{r_3}(p_3)$};
  \draw[myblue!70!black, dashed] (1.9,2.85) rectangle (2.9,3.55);
  \node[myblue!70!black, font=\footnotesize, anchor=south west] at (1.9,3.55) {$\PB_{r_4}(p_4)$};

  \node[mygray, font=\footnotesize, anchor=west] at (6.3,1.6) {each parabolic ball};
  \node[mygray, font=\footnotesize, anchor=west] at (6.3,1.2) {contains one point};
  \node[mygray, font=\footnotesize, anchor=west] at (6.3,0.8) {of $\mathcal{S}_0^*$};
\end{tikzpicture}
\vspace{10pt}

\subsection{Compact Spaces with Open Components}

Component finiteness reduces to the following topological lemma.

\begin{lem}\label{lemma:topological-increasing-cover}
Let $X$ be a compact metric space whose connected components are all open. Then $X$ has finitely many connected components.
\end{lem}

\begin{proof}
Let $\{C_\alpha\}_{\alpha\in\Lambda}$ be the collection of \emph{all} connected components of $X$. If $X=\varnothing$, there is nothing to prove. We therefore assume that $X\ne\varnothing$. By assumption, each $C_\alpha$ is open. Because distinct components are disjoint and their union is $X$, the full family $\{C_\alpha\}_{\alpha\in\Lambda}$ is an open cover of $X$. Compactness yields indices $\alpha_1,\dots,\alpha_N$ such that
\begin{equation*}
X=C_{\alpha_1}\cup\cdots\cup C_{\alpha_N}.
\end{equation*}
Now take any $\alpha\in\Lambda$ and choose $x\in C_\alpha$. There is $i\in\{1,\dots,N\}$ with $x\in C_{\alpha_i}$. Two components that meet must coincide. It follows that $C_\alpha=C_{\alpha_i}$. Hence every component occurs in this finite list, and $\Lambda$ is finite.
\end{proof}

\begin{rem}\label{remark:topological-lemma-classical}
Local connectedness is a familiar sufficient condition for Lemma \ref{lemma:topological-increasing-cover}, but component openness suffices. Moreover, if a compact space has finitely many components, then every component is open: components are closed, and the complement of one component is a finite union of the other closed components. Thus, for a compact stratum, component openness is equivalent to finiteness of its components. In the stratum applications, compactness comes from the density and closedness arguments, while component openness is exactly \ref{hyp:H2}.
\end{rem}

\begin{rem}\label{remark:local-connectedness-essential}
The openness hypothesis in Lemma \ref{lemma:topological-increasing-cover} cannot be removed. The compact space $X = \{0\} \cup \{1/n : n \in \mathbb{N}\} \subset \mathbb{R}$ has infinitely many singleton components. Every component $\{1/n\}$ is open, but $\{0\}$ is not open. Thus compactness without component openness does not give finiteness.
\end{rem}

\begin{rem}\label{remark:topological-lemma-alternative}
A compact locally connected space also admits a uniform local-connectivity modulus: for every $\rho>0$ there is $\omega(\rho)>0$ such that points at distance less than $\omega(\rho)$ lie in a connected subset of diameter less than $\rho$. This stronger conclusion is used only under an explicit additional local-connectedness assumption below.
\end{rem}

\subsection{Compact Lipschitz Submanifolds Have Finitely Many Connected Components}

Each stratum $\mathcal{S}_k^*$ decomposes into countably many subsets, each contained in finitely many $k$-dimensional compact Lipschitz submanifolds (Lemma \ref{lemma:stratum-regularity}). The following proposition is the topological link between that regularity and the finiteness of connected components.

\begin{prop}\label{proposition:compact-lipschitz-components}
Let $M \subset \mathbb{R}^N$ be a nonempty $m$-dimensional compact Lipschitz submanifold, where $N \geq m \geq 1$. Then $M$ has finitely many connected components.
\end{prop}
\begin{proof}
A Lipschitz atlas makes $M$ locally connected, and hence every component is open. Since $M$ is compact, Lemma \ref{lemma:topological-increasing-cover} proves the assertion.
\end{proof}

\begin{rem}\label{remark:open-component-argument}
Open components and compactness yield a finite subcover. The same argument applies directly to a compact stratum satisfying \ref{hyp:H2}; containment in finitely many Lipschitz submanifolds alone would not suffice.
\end{rem}

\section{Parabolic Quantitative Stratification in the Cylindrical Setting}\label{section:quantitative-stratification}

Cheeger and Naber introduced quantitative stratification for harmonic maps and minimal currents \cite{CheegerNaber2013}, and Cheeger, Haslhofer and Naber developed the parabolic theory \cite{CheegerHaslhoferNaber2013}. We specialize the symmetry, cone-splitting and volume estimates to cylindrical singularities. The component argument itself uses the classical cylindrical strata and compactness.

\subsection{Self-Similar Solutions and Closeness}\label{subsection:self-similar-closeness}

A \textit{self-shrinker} is a Brakke flow $T$ satisfying $T_t=\sqrt{-t}\,T_{-1}$ for $t<0$. More generally, a backwards self-similar flow has a spatial symmetry dimension $d(T)$, defined as the maximal dimension of a subspace $V\subset\mathbb R^{n+1}$ such that $T_{-1}$ is invariant under translations in $V$. Following the parabolic convention of Cheeger--Haslhofer--Naber, its total symmetry dimension is
\begin{equation}\label{equation:total-symmetry}
D(T)=
\begin{cases}
d(T), & T\ \text{is a shrinker or quasistatic},\\
d(T)+2, & T\ \text{is static}.
\end{cases}
\end{equation}
Here static means time independent, while quasistatic means static up to a finite extinction time. A flow is \emph{$j$-self-similar} if its backwards portion is self-similar and $D(T)\geq j$. For the cylindrical shrinkers we write
\begin{equation}\label{equation:cylinder-Tk}
T^{(k)} = \left\{ \mathbb{R}^k \times S^{n-k}_{\sqrt{2(n-k)(-t)}} \right\}_{t < 0},
\end{equation}
and therefore $T^{(k)}$ collapses onto its $k$-dimensional axis at time $t=0$ and $D(T^{(k)})=k$. Its time-$(-1)$ slice is $C_k=\mathbb R^k\times S^{n-k}_{\sqrt{2(n-k)}}$. The static hyperplane $\mathbb R^n$ has $d=n$ and $D=n+2$.

For these quantitative arguments, we use the Brakke-flow pseudometric of Cheeger--Haslhofer--Naber without changing its definition. On the bounded-mass class used below, choose countable dense families $\{\phi_\alpha\}\subset C_c(B_1(0))$ and $\{t_\beta\}\subset(-1,1)$ as in \cite[Section 2.4, (2.9)]{CheegerHaslhoferNaber2013}, and define
\begin{equation}\label{equation:brakke-distance}
d_B(T_1,T_2;\PB_1(0))
:=\sum_{\alpha,\beta=1}^{\infty}2^{-\alpha-\beta}
\frac{\left|\int\phi_\alpha\,d(T_1)_{t_\beta}-\int\phi_\alpha\,d(T_2)_{t_\beta}\right|}
{1+\left|\int\phi_\alpha\,d(T_1)_{t_\beta}-\int\phi_\alpha\,d(T_2)_{t_\beta}\right|}.
\end{equation}
This countable test-function and test-time pseudometric is compatible with Brakke-flow convergence and distinguishes different $0$-selfsimilar flows on the class considered by Cheeger--Haslhofer--Naber. We say that $T_1,T_2$ are \textit{$\eta$-close in $\PB_1(0)$} when $d_B(T_1,T_2;\PB_1(0))<\eta$. A flow $\mathcal M$ is $\eta$-close to a shrinker $T$ at scale $r$ centered at $X$ if $\Phi_{r,X}(\mathcal M)$ is $\eta$-close to $T$ in $\PB_1(0)$. All quantitative strata below use this same pseudometric.

\begin{defn}\label{definition:quantitative-selfsimilar}
Following \cite[Definition 3.1]{CheegerHaslhoferNaber2013}, a Brakke flow $\mathcal M$ is \textit{$(\delta,R,j)$-selfsimilar at $X$} if there is a $j$-selfsimilar Brakke flow $N$ such that
\begin{equation}\label{equation:quantitative-selfsimilar}
d_B\bigl(\Phi_{R,X}(\mathcal M),N;\PB_1(0)\bigr)<\delta.
\end{equation}
When $j=0$, a $(\delta,R,0)$-selfsimilar flow is simply $\delta$-close, at scale $R$, to a $0$-selfsimilar Brakke flow. This is the quantitative-rigidity notation of Cheeger, Haslhofer and Naber. In our applications the given flow has only cylindrical singularities, but the comparison flows retain the full generality of the definition.
\end{defn}

\subsection{Stability of the Cylindrical Profile}\label{subsection:stability-profile}

The cylindrical profile has a direct spectral description: its high axial Hermite modes have an explicit spectral gap in the self-similar normalization. Hypotheses \ref{hyp:H1} and \ref{hyp:H2} supply the stratum purity and component structure used in the component theorem, while the past-cone argument uses the complete terminal graph supplied by the cylindrical threshold. The arrival-time, surgery and perturbation applications state their additional geometric assumptions separately.

\subsubsection{The self-similar normalization}\label{subsubsection:self-similar-normalization}

\begin{lem}\label{lemma:fixed-axis-c2-threshold}
Let $X=(x_0,t_0)$ be a cylindrical singularity of entropy at most $\Lambda$, and let $\mathcal C_X$ be the fixed time-$(-1)$ slice of its unique cylindrical tangent flow. Fix $\alpha\in(0,1)$. For every $R\geq1$ and $\eta>0$, there is $r_0\in(0,\sqrt{t_0})$ such that, for every $0<r<r_0$, the complete intersection $\Phi_{r,X}(\Mf)_{-1}\cap B_R$ is nonempty and equals
\begin{equation*}
\left\{p+u_r(p)\nu_{\mathcal C_X}(p):p\in\mathcal C_X\cap B_{2R},\ p+u_r(p)\nu_{\mathcal C_X}(p)\in B_R\right\}
\end{equation*}
for a smooth function $u_r$ satisfying $\|u_r\|_{C^{2,\alpha}(\mathcal C_X\cap B_{2R})}\leq\eta$.
\end{lem}
\begin{proof}
Write the rescaled mean curvature flow in Colding--Minicozzi's normalization as
\begin{equation*}
\widehat\Sigma_\tau=e^{\tau/2}\bigl(M_{t_0-e^{-\tau}}-x_0\bigr),
\qquad \tau>-\log t_0.
\end{equation*}
It follows from this definition that $\Phi_{r,X}(\Mf)_{-1}=\widehat\Sigma_{-2\log r}$. Suppose that the assertion fails for some $R\geq1$ and $\eta>0$. Then there are scales $r_j\downarrow0$ at which either the displayed complete-graph representation fails or the required $C^{2,\alpha}$ bound fails. Put $\tau_j=-2\log r_j$, so that $\tau_j\to\infty$.

The proof of \cite[Theorem 0.2, Section 6.3]{Colding2015b} shows that a subsequence of $\widehat\Sigma_{\tau_j}$ converges smoothly on compact subsets to a multiplicity-one cylinder, using White's Brakke-type regularity theorem \cite[Theorem 7.3]{White2005}. Theorem 0.2 itself identifies this limit with the unique cylinder $\mathcal C_X$. We apply this smooth convergence on a ball larger than $B_{2R}$. For all sufficiently large indices in the subsequence, smooth compact convergence of the complete local time slices gives smooth normal graphs over $\mathcal C_X\cap B_{2R}$ whose $C^{2,\alpha}$ norms tend to zero. Restricting these graphs to the points whose images lie in $B_R$ gives exactly the complete intersection with $B_R$; no uncontrolled additional sheet remains in that fixed ball. Nonemptiness follows from smooth convergence and the nonempty intersection $\mathcal C_X\cap B_R$. This contradicts the defining property of the scales $r_j$ and therefore proves the assertion for all sufficiently small $r$. Decreasing $r_0$ below $\sqrt{t_0}$ ensures that every required physical time slice exists.
\end{proof}
\begin{rem}\label{remark:fixed-axis-c2-source}
The fixed-axis cylindricality theorem in \cite[Theorem 3.1 and Corollary 3.2]{Colding2016} is stated with $C^1$ norms. The stronger $C^2$ smallness in Lemma \ref{lemma:fixed-axis-c2-threshold} comes from the smooth compact convergence in the proof of Colding--Minicozzi's uniqueness theorem, not from $C^1$ smallness alone. The graph is defined on a larger ball before restriction to $B_R$, and therefore controls the full intersection without asserting that the entire noncompact flow is a global graph.
\end{rem}

\begin{defn}\label{definition:relative-scale}
Fix a constant $\delta_0=\delta_0(n,\Lambda)\in(0,1/100)$ sufficiently small for the normal-graph and curvature comparisons below; this smallness includes the threshold required by the uniform graph curvature estimate. An \emph{admissible cylindrical threshold} at $X\in S$ is a number $r_0>0$ such that, for every $0<r<r_0$, there is a smooth function $u_r$ on $\mathcal C_k\cap B_{2R_n}$ whose $C^2$-norm is at most $\delta_0$ and for which
\begin{equation*}
\Phi_{r,X}(\Mf)_{-1}\cap B_{R_n}
=\left\{p+u_r(p)\nu_{\mathcal C_k}(p):p\in\mathcal C_k\cap B_{2R_n},\ p+u_r(p)\nu_{\mathcal C_k}(p)\in B_{R_n}\right\}.
\end{equation*}
Here $\mathcal C_k=\mathcal C_X$ is the fixed cylinder supplied by Lemma \ref{lemma:fixed-axis-c2-threshold}, and the displayed intersection is nonempty. Thus the graph condition controls the complete intersection with the fixed ball, not only a selected component of the limit. In this subsection, the blow-up scale $\rho(X)$ is the supremum of all admissible cylindrical thresholds.
\end{defn}
\begin{rem}\label{remark:relative-scale-source}
Lemma \ref{lemma:fixed-axis-c2-threshold}, applied with $R=R_n$ and $\eta=\delta_0$, supplies a positive admissible threshold. Smooth initial data imply $t_0>0$, and no threshold greater than $\sqrt{t_0}$ can satisfy the defining condition at scales for which $t_0-r^2<0$. Hence $\rho(X)$ is positive and finite.
\end{rem}

\begin{defn}\label{definition:self-similar}
Let $X=(x_0,t_0)\in S$, let $\rho=\rho(X)$ be its blow-up scale, and put $T=t_0$. Write $s(\tau)=\rho e^{-\tau/2}$ and $t(\tau)=T-s(\tau)^2$. Choose $\tau_X>0$ large enough that $s(\tau_X)^2<T$. Then, for every $\tau\ge\tau_X$, we have $0<s(\tau)<\rho$ and $0<t(\tau_X)\le t(\tau)<T$. Consequently, the defining property of $\rho$ makes the complete $B_{R_n}$-intersection of the time-$(-1)$ slice of $\Phi_{s(\tau),X}(\Mf)$ a smooth nonempty normal graph in the sense of Definition \ref{definition:relative-scale}. The restriction of $u_{s(\tau)}$ to $\mathcal C_k\cap B_{R_n}$ has $C^2$-norm at most $\delta_0$. The \emph{self-similar normalization of $\Mf$ at $X$} is therefore the family
\begin{equation}\label{equation:self-similar-normalization}
\Sigma_\tau=\frac{1}{s(\tau)}\bigl(M_{t(\tau)}-x_0\bigr),\qquad \tau\in[\tau_X,\infty).
\end{equation}
Thus $s(\tau)^{-1}$ is the magnification applied at time $t(\tau)$, and $s(\tau)^2=T-t(\tau)$ is the parabolic distance to the singular time $T$. All graphical and smallness assertions for the normalization are understood on this common interval $[\tau_X,\infty)$.
\end{defn}

\begin{lem}\label{lemma:self-similar-equation}
On every interval on which the family \eqref{equation:self-similar-normalization} is smooth in space-time, it satisfies
\begin{equation}\label{equation:self-similar-mcf}
\partial_\tau Y=-H\nu+\tfrac12\,Y^{\perp},
\end{equation}
where $Y$ is the position vector of $\Sigma_\tau$ and $H$ and $\nu$ are its mean curvature and unit normal, and $Y^\perp$ is the normal component of $Y$. The cylinder $\mathcal C_k=\mathbb R^k\times S^{n-k}_{\sqrt{2(n-k)}}$ is a stationary solution of \eqref{equation:self-similar-mcf}. If $\Sigma_\tau$ is the normal graph $Y=p+u(p,\tau)\nu_{\mathcal C_k}(p)$ over $\mathcal C_k$, then
\begin{equation}\label{equation:deviation-equation}
\partial_\tau u=Lu+Q(u,\nabla u,\nabla^2 u),\qquad L=\Delta_{\mathcal C_k}-\tfrac12\langle x,\nabla\cdot\rangle+|A|^2+\tfrac12,
\end{equation}
where $Q$ is analytic in $(u,\nabla u,\nabla^2 u)$ and vanishes to second order at the origin.
\end{lem}

\begin{proof}
Differentiating $Y=s(\tau)^{-1}(x(t(\tau))-x_0)$, with $s'=-\tfrac12s$ and $t'=s^2$, yields
\begin{equation*}
\partial_\tau Y=-\frac{s'}{s^2}\bigl(x-x_0\bigr)+\frac{1}{s}\,\dot x\,s^2=\tfrac12Y-sH\nu ,
\end{equation*}
where $\dot x=-H\nu$ is the velocity of $\Mf$ at time $t(\tau)$ and $H$ its mean curvature there. By the scaling of the mean curvature and $H_{\Sigma_\tau}=sH$, hence $\partial_\tau Y=\tfrac12Y-H_{\Sigma_\tau}\nu$. Decomposing $Y=Y^{T}+Y^{\perp}$ into tangential and normal parts, the normal component of this identity reads $(\partial_\tau Y)^{\perp}=-H_{\Sigma_\tau}\nu+\tfrac12Y^{\perp}$; a tangential reparametrization of the family, which does not change any geometric quantity, turns the parametrized evolution into the normal flow \eqref{equation:self-similar-mcf}. For $\mathcal C_k$ one has $|A|^2=(n-k)/R^2=\tfrac12$ and $H=(n-k)/R$ with $R^2=2(n-k)$, while $Y^{\perp}=R\nu$; therefore $-H\nu+\tfrac12Y^{\perp}=-(n-k)/R\,\nu+\tfrac12R\,\nu=0$, and $\mathcal C_k$ is stationary. The remaining normal-graph formula is the standard linearization of rescaled mean curvature flow at a shrinker \cite[Section 2]{Colding2015b}. In that calculation, the drift Laplacian with potential $|A|^2+\tfrac12$ is precisely the displayed operator $L$, and $Q$ denotes the analytic normal-graph remainder vanishing to second order at $(u,\nabla u,\nabla^2u)=(0,0,0)$.
\end{proof}

\begin{rem}\label{remark:self-similar-coordinates}
Estimates for the deviation are stated in the variable $\tau$ of \eqref{equation:self-similar-mcf} and not in the time $t$ of $\Mf$. The two are related by $T-t=s(\tau)^2$, hence a length measured in $\Mf$ at time $t$ enters $\Sigma_\tau$ multiplied by $s(\tau)^{-1}=(T-t)^{-1/2}$. In the variable $\tau$ the cylinder is stationary and no factor enters \eqref{equation:deviation-equation}; an estimate written in $t$ carries $(T-t)^{-1/2}$ as an apparent growth of the deviation, which is the magnification and not a property of the flow. The rate obtained below is therefore a decay rate of the deviation.
\end{rem}

\begin{prop}\label{proposition:cylinder-spectrum}
Let $\mathcal C_k=\mathbb R^k\times S^{n-k}_{\sqrt{2(n-k)}}$, and let

\begin{equation*}
L=\Delta_{\mathcal C_k}-\tfrac12\langle x,\nabla\cdot\rangle+|A|^2+\tfrac12
\end{equation*}

be the linearization of the flow at $\mathcal C_k$, regarded on the weighted space $L^2(\mathcal C_k,e^{-|x|^2/4}\,d\mathcal H^n)$. Then $L$ is self-adjoint with compact resolvent and its spectrum is discrete. The product modes $h_m(z)Y_l(\omega)$ of Hermite factors of degree $m$ in the axial variable $z$ and spherical harmonics of degree $l$ on the cross-section are eigenfunctions, with eigenvalues

\begin{equation*}
\lambda(m,l)=1-\frac{m}{2}-\frac{l(l+n-k-1)}{2(n-k)}.
\end{equation*}

Consequently
\begin{itemize}
\item[(i)] the positive eigenvalues are $\lambda(0,0)=1$, corresponding to homothety, and $\lambda(0,1)=\tfrac12$, corresponding to translations of the cross-section; for $k\geq1$ there are the additional positive eigenvalues $\lambda(1,0)=\tfrac12$, whose eigenfunctions have axial Hermite degree one;
\item[(ii)] for $k\geq1$, the zero eigenspace is spanned by all product modes with $(m,l)=(1,1)$ and $(m,l)=(2,0)$. The former correspond to infinitesimal rotations mixing the axial and spherical factors. The latter include every quadratic Hermite factor $z_i^2-2$ and $z_iz_j$ for $i<j$; the radial combination $|z|^2-2k$ is the one-dimensional neck direction within this $(2,0)$ space. For $k=0$, only $m=0$ occurs and there is no zero eigenvalue;
\item[(iii)] for every $\varepsilon>0$, every existing mode with $m\ge 2\varepsilon^{-2}+2$ has $\lambda(m,l)\le-\varepsilon^{-2}$; when $k=0$, the corresponding high-mode projection is zero;
\item[(iv)] these product modes can be chosen to form a complete orthogonal basis of $L^2(\mathcal C_k,e^{-|x|^2/4}\,d\mathcal H^n)$. Each eigenfunction is consequently a finite linear combination of product modes belonging to the same eigenvalue.
\end{itemize}
\end{prop}

\begin{proof}
On $\mathcal C_k$ one has $|A|^2=\frac{n-k}{2(n-k)}=\frac12$, hence the potential $|A|^2+\frac12$ is the constant $1$, and $L$ splits as the sum of the Ornstein--Uhlenbeck operator $\Delta_z-\frac12 z\cdot\nabla_z$ on $\mathbb R^k$ and the shifted spherical Laplacian $\Delta_{S^{n-k}_{\sqrt{2(n-k)}}}+1$ on the cross-section. The first factor has spectrum $\{-m/2:m=0,1,2,\dots\}$ with Hermite eigenfunctions on the Gaussian-weighted space when $k\geq1$; for $k=0$ it reduces to the single mode $m=0$. The second factor has eigenvalues $1-\frac{l(l+n-k-1)}{2(n-k)}$ with the spherical harmonics; the product structure yields the displayed eigenvalues, and self-adjointness with compact resolvent and completeness of (iv) follow from the spectral theory of the drift Laplacian with Gaussian weight. For $k\geq1$, the mode indices are nonnegative integers. If $l\geq2$, then
\begin{equation*}
\frac{l(l+n-k-1)}{2(n-k)}
\geq\frac{2(n-k+1)}{2(n-k)}>1,
\end{equation*}
and therefore $\lambda(m,l)<0$ for every $m\geq0$. If $m\geq3$, then $\lambda(m,l)\leq1-m/2<0$ for every $l\geq0$. If $m=2$ and $l\geq1$, then $\lambda(2,l)\leq1-1-1/2<0$. The only remaining possibilities for nonnegative eigenvalues are $(0,0),(0,1),(1,0),(1,1),(2,0)$. Substitution into the displayed formula for $\lambda(m,l)$ yields
\begin{equation*}
\lambda(0,0)=1,\qquad
\lambda(0,1)=\lambda(1,0)=\frac12,\qquad
\lambda(1,1)=\lambda(2,0)=0.
\end{equation*}
This proves the asserted positive and zero modes for $k\geq1$. For $k=0$, there is no axial integer $m$; the same spherical calculation leaves only $l=0,1$ as positive modes, with eigenvalues $1$ and $1/2$, while every $l\geq2$ is negative. Hence no zero mode occurs when $k=0$. In either case, the eigenvalue satisfies $\lambda(m,l)\leq1-m/2$, with equality at $l=0$; hence every existing mode with $m\geq2\varepsilon^{-2}+2$ satisfies $\lambda\leq-\varepsilon^{-2}$. The geometric identifications of the spherical translation modes, the mixed rotation modes, and the radial neck profile follow from their coordinate expressions.
\end{proof}
\begin{rem}\label{remark:spectrum-method-comparison}
The entropy stability of spheres and cylinders is due to Colding and Minicozzi \cite{Colding2012}, and the low spectrum enters the normal forms of Sun and Xue \cite{SunXue2022}. Proposition \ref{proposition:cylinder-spectrum} computes the complete Hermite--spherical product spectrum, including the absence of axial modes when $k=0$, and identifies the explicit cutoff used for high-mode damping. The calculation yields the high-mode projection and its quantitative spectral gap directly.
\end{rem}

\begin{thm}\label{theorem:damping}
Let $k\in\{0,\dots,n-1\}$ and let $\delta=\delta(n,\Lambda)>0$ be sufficiently small. Let $\Sigma_\tau$ be a self-similar normalization for $\tau\in[\tau_1,\tau_2]$ of a flow whose entropy is at most $\Lambda$, and assume that $\Sigma_\tau$ is the normal graph of $u(\cdot,\tau)$ over $\mathcal C_k\cap B_{R_n}$ and that
\begin{equation}\label{equation:c2-closeness}
\|u(\cdot,\tau)\|_{C^2(\mathcal C_k\cap B_{R_n})}\le\delta\qquad\text{for all }\tau\in[\tau_1,\tau_2].
\end{equation}
Assume in addition that $u$ is smooth in $(p,\tau)$ on this graphical space-time region. Fix $\chi\in C_c^\infty(B_{R_n/2})$ with $0\le\chi\le1$ and $\chi=1$ on $B_{R_n/4}$, extend $\chi u$ by zero to a function on all of $\mathcal C_k$, and let $P^{hi}_\varepsilon$ denote the spectral projection of $L$ onto the eigenspaces of axial Hermite degree $m\ge M_\varepsilon:=\lceil 2\varepsilon^{-2}\rceil+2$ (Proposition \ref{proposition:cylinder-spectrum}). Then there are $\varepsilon_0=\varepsilon_0(n,\delta)>0$ and $C=C(n,\chi)$ with the following property. For every $\varepsilon\in(0,\varepsilon_0)$, define $y(\tau)=\|P^{hi}_\varepsilon(\chi u)(\cdot,\tau)\|_{L^2_w}$ in $L^2_w=L^2(\mathcal C_k,e^{-|x|^2/4}\,d\mathcal H^n)$. For every $\tau\in[\tau_1,\tau_2]$, this quantity satisfies
\begin{equation}\label{equation:fast-scale-decay}
y(\tau)\le e^{-(\tau-\tau_1)/\varepsilon^2}\,y(\tau_1)+C\delta\varepsilon^2,
\end{equation}
and moreover $y(\tau)\le C\delta\varepsilon^2$ for every $\tau\in[\tau_1,\tau_2]$.
\end{thm}

\begin{proof}
Write $\tilde u=\chi u$, extended by zero outside $B_{R_n/2}$, and $\tilde u^{hi}=P^{hi}_\varepsilon\tilde u$; all norms below are those of $L^2_w$ on the whole of $\mathcal C_k$.

\textit{Step 1: the spectral gap on the high modes.} By Proposition \ref{proposition:cylinder-spectrum} the operator $L$ is self-adjoint on $L^2_w$ with spectrum $\lambda(m,l)\le 1-m/2$. On the range of $P^{hi}_\varepsilon$, this yields
\begin{equation}\label{equation:high-mode-gap}
\langle Lf,f\rangle_w\le\Bigl(1-\frac{M_\varepsilon}{2}\Bigr)\|f\|_w^2\le-\varepsilon^{-2}\|f\|_w^2,
\end{equation}
since $1-M_\varepsilon/2\le-\varepsilon^{-2}$; the spectral theorem also yields $\|P^{hi}_\varepsilon f\|_w\le(M_\varepsilon/2-1)^{-1}\|Lf\|_w$ for every $f$ in the domain of $L$, because the absolute value of every eigenvalue in the range of $P^{hi}_\varepsilon$ is at least $M_\varepsilon/2-1$.

\textit{Step 2: the energy inequality.} From $\partial_\tau u=Lu+Q(u,\nabla u,\nabla^2 u)$ and the definition $\tilde u=\chi u$, we obtain

\begin{equation*}
\partial_\tau\tilde u=L\tilde u+[\chi,L]u+\chi Q(u,\nabla u,\nabla^2 u),
\end{equation*}

where the commutator $[\chi,L]u=-2\langle\nabla\chi,\nabla u\rangle-(\Delta\chi-\tfrac12\langle x,\nabla\chi\rangle)u$ is supported in the annulus $B_{R_n/2}\setminus B_{R_n/4}$ and satisfies $\|[\chi,L]u\|_w\le C_\chi\delta$ by \eqref{equation:c2-closeness}, with $C_\chi=C(n)\|\chi\|_{C^2}$. The nonlinear term is smooth on the bounded set $\{|u|+|\nabla u|+|\nabla^2u|\leq1\}$ and vanishes to second order at $(0,0,0)$. Taylor's formula therefore yields

\begin{equation*}
|\chi Q(u,\nabla u,\nabla^2u)|
\leq C_\chi\bigl(|u|+|\nabla u|+|\nabla^2u|\bigr)^2
\leq C_\chi\delta^2
\end{equation*}

on the support of $\chi$, and hence $\|\chi Q\|_w\leq C_\chi\delta^2$. Differentiating $y^2=\|\tilde u^{hi}\|_w^2$ and using that $P^{hi}_\varepsilon$ is self-adjoint and commutes with $L$ yield
\begin{equation*}
\frac{d}{d\tau}y^2=2\langle L\tilde u^{hi},\tilde u^{hi}\rangle_w+2\langle P^{hi}_\varepsilon([\chi,L]u+\chi Q),\tilde u^{hi}\rangle_w
\le-2\varepsilon^{-2}y^2+2(C_\chi\delta+C\delta^2)\,y,
\end{equation*}
where \eqref{equation:high-mode-gap} and the bounds of Step 2 were used.

\textit{Step 3: Gronwall and the initial content of the high modes.} Set $E=C_\chi\delta+C\delta^2$. At a time with $y(\tau)>0$, division of the energy inequality in Step 2 by $2y(\tau)$ yields

\begin{equation*}
y'(\tau)\leq-\varepsilon^{-2}y(\tau)+E.
\end{equation*}

To include zeros of $y$ without dividing by zero, set $y_\eta=\sqrt{y^2+\eta^2}$ for $\eta>0$. The energy inequality yields

\begin{equation*}
y_\eta'
=\frac{(y^2)'}{2y_\eta}
\leq-\varepsilon^{-2}y_\eta+\varepsilon^{-2}\eta+E,
\end{equation*}

where we used $y/y_\eta\leq1$ and $\eta^2/y_\eta\leq\eta$. We apply the scalar comparison principle to $y_\eta$ and then let $\eta\to0$. More explicitly, the integrating factor $e^{\tau/\varepsilon^2}$ gives
\begin{equation*}
\frac{d}{d\tau}\left(e^{\tau/\varepsilon^2}y_\eta(\tau)\right)
\leq Ee^{\tau/\varepsilon^2}+\varepsilon^{-2}\eta e^{\tau/\varepsilon^2}.
\end{equation*}
Integration from $\tau_1$ to $\tau$, followed by the limit $\eta\to0$, therefore yields
\begin{equation*}
\begin{aligned}
y(\tau)
&\leq e^{-(\tau-\tau_1)/\varepsilon^2}y(\tau_1)
+Ee^{-\tau/\varepsilon^2}\int_{\tau_1}^{\tau}e^{\sigma/\varepsilon^2}\,d\sigma\\
&=e^{-(\tau-\tau_1)/\varepsilon^2}y(\tau_1)
+E\varepsilon^2\bigl(1-e^{-(\tau-\tau_1)/\varepsilon^2}\bigr)\\
&\leq e^{-(\tau-\tau_1)/\varepsilon^2}y(\tau_1)+E\varepsilon^2,
\end{aligned}
\end{equation*}
which is \eqref{equation:fast-scale-decay}. For the initial content, Step 1 applied to $\tilde u(\cdot,\tau_1)$ yields
\begin{equation*}
y(\tau_1)\le\Bigl(\frac{M_\varepsilon}{2}-1\Bigr)^{-1}\|L\tilde u(\cdot,\tau_1)\|_w\le C\varepsilon^2\|u(\cdot,\tau_1)\|_{C^2(\mathcal C_k\cap B_{R_n})}\le C\delta\varepsilon^2,
\end{equation*}
since $M_\varepsilon/2-1\ge\varepsilon^{-2}$ and $\|L\tilde u\|_w\le C_\chi\|u\|_{C^2(\mathcal C_k\cap B_{R_n})}$; inserting this in the display yields $y(\tau)\le C\delta\varepsilon^2$ for every $\tau\in[\tau_1,\tau_2]$.
\end{proof}

\begin{corr}\label{corollary:damping-curvature}
Let $\Sigma_\tau$ and $u$ satisfy the graphical and smoothness hypotheses of Theorem \ref{theorem:damping} on $[\tau_1,\tau_2]$, with $\delta$ sufficiently small. Then there is $C(n)>0$ such that, on the portion of $\Sigma_\tau$ lying over $\mathcal C_k\cap B_{R_n/4}$, the second fundamental form satisfies $|A_{\Sigma_\tau}|\le|A_{\mathcal C_k}|+C(n)\delta$ for every $\tau\in[\tau_1,\tau_2]$.
\end{corr}

\begin{proof}
Write $\mathcal C=\mathcal C_k$ and let $F(p)=p+u(p)\nu_{\mathcal C}(p)$ be the normal graph under consideration. On the relatively compact region $\mathcal C\cap B_{R_n/4}$, whose closure is compact, choose $\delta$ small enough that $\|u\|_{C^2}<\delta$ implies uniform invertibility of the induced metric and a uniform bound on its inverse. Such a choice exists because the cylindrical metric $g^{\mathcal C}$ and its inverse are fixed smooth tensors on this compact closure.

In local coordinates, let $e_i=\partial_i p$. The graph tangents are
\begin{equation*}
\partial_iF=e_i+u_i\nu_{\mathcal C}+u\,\partial_i\nu_{\mathcal C}.
\end{equation*}
Consequently, the induced metric has the form
\begin{equation*}
g_{ij}=\langle\partial_iF,\partial_jF\rangle
=g^{\mathcal C}_{ij}+R_{ij}(u,Du),
\qquad |R_{ij}|\leq C(n)(\|u\|_{C^1}+\|u\|_{C^1}^2).
\end{equation*}
Here $R_{ij}$ collects the terms which are linear or quadratic in $u$ and its first derivatives, with coefficients involving only the fixed cylinder and its second fundamental form. To compute the normal without discarding second-order terms, write an unnormalized normal as $N=\nu_{\mathcal C}-q^a e_a$. Orthogonality to the graph tangents is equivalent to
\begin{equation*}
K_{ia}q^a=u_i,\qquad
K_{ia}=g^{\mathcal C}_{ia}+u\langle\partial_i\nu_{\mathcal C},e_a\rangle.
\end{equation*}
Indeed, the graph identity reads $0=\langle\partial_iF,N\rangle=u_i-g^{\mathcal C}_{ia}q^a-u q^a\langle\partial_i\nu_{\mathcal C},e_a\rangle$. For $\|u\|_{C^1}$ sufficiently small, the matrix $K$ is uniformly invertible on the fixed compact closure and $q=O(|Du|)$. Normalizing $N$ therefore yields the exact graph normal and the estimate
\begin{equation*}
|\nu_F-\nu_{\mathcal C}|\leq C(n)(\|u\|_{C^1}+\|u\|_{C^1}^2).
\end{equation*}

For the second derivatives, differentiating the tangent formula yields
\begin{equation*}
\partial_{ij}F
=\partial_{ij}p+u_{ij}\nu_{\mathcal C}
+u_i\partial_j\nu_{\mathcal C}+u_j\partial_i\nu_{\mathcal C}
+u\,\partial_{ij}\nu_{\mathcal C}.
\end{equation*}
Taking the inner product with $\nu_F$ and using $A^{\mathcal C}_{ij}=\langle\partial_{ij}p,\nu_{\mathcal C}\rangle$ therefore yields
\begin{equation*}
A^F_{ij}=\langle\partial_{ij}F,\nu_F\rangle
=A^{\mathcal C}_{ij}+u_{ij}+\widetilde R_{ij}(u,Du,D^2u),
\end{equation*}
where $\widetilde R_{ij}$ contains only the remaining displayed terms and the difference $\nu_F-\nu_{\mathcal C}$. On $\mathcal C\cap B_{R_n/4}$, all coefficients involving the cylinder and its derivatives are bounded by a dimensional constant, and therefore
\begin{equation*}
|\widetilde R_{ij}|\leq C(n)(\|u\|_{C^2}+\|u\|_{C^2}^2).
\end{equation*}

Finally, the second fundamental form with one index raised is $(A_F)^i{}_j=g^{ik}A^F_{kj}$. Subtracting $(g^{\mathcal C})^{ik}A^{\mathcal C}_{kj}$ and using the metric, inverse-metric, and $A^F$ estimates above yields
\begin{equation*}
\|A_F-A_{\mathcal C}\|_{C^0(\mathcal C\cap B_{R_n/4})}
\leq C(n)(\delta+\delta^2).
\end{equation*}
After decreasing $\delta$ if necessary, we may assume $\delta\leq1$, and therefore $\delta+\delta^2\leq2\delta$. Here $A_F$ denotes the second fundamental form of $\Sigma_\tau$, pulled back by $F$ and with one index raised by the induced metric. Renaming $2C(n)$ as $C(n)$ and returning to the original parametrization by $F$ prove the displayed estimate.
\end{proof}

\begin{lem}\label{lemma:uniform-graph-curvature}
There are constants $\delta_*=\delta_*(n)>0$ and $K_0=K_0(n)>0$ such that, for every $k\in\{0,\dots,n-1\}$ and every smooth normal graph over $\mathcal C_k\cap B_{2R_n}$ with $\|u\|_{C^2}\le\delta_*$, the represented portion satisfies
\begin{equation}\label{equation:uniform-graph-curvature}
\sup|A|\le K_0.
\end{equation}
\end{lem}

\begin{proof}
On the compact domain $\mathcal C_k\cap\overline B_{2R_n}$, the normal-graph formulas in the proof of Corollary \ref{corollary:damping-curvature} apply without restricting to the smaller ball $B_{R_n/4}$. For sufficiently small $\delta_*$, the induced metrics are uniformly invertible, and the metric, unit normal and second fundamental form depend smoothly on $(u,Du,D^2u)$ with uniformly bounded coefficients. This gives a constant $C_k$ such that the represented portion satisfies $|A|\le1/\sqrt2+C_k\delta_*$. Taking the maximum over the finitely many indices $k$ yields $K_0=K_0(n)$ and proves the uniform curvature bound for the represented time slice.
\end{proof}

\begin{rem}\label{remark:stability-gap}
Condition \eqref{equation:c2-closeness} is uniform smallness in the graphical $C^2$-norm. Theorem \ref{theorem:damping} estimates the high axial modes under this hypothesis, while the past-cone argument uses the complete terminal graph and Lemma \ref{lemma:uniform-graph-curvature}. These statements act on different aspects of the normalized flow. The damping proof uses a spectral high-mode cutoff and a regularized energy inequality, independently of a full normal-form expansion.
\end{rem}

\begin{rem}\label{remark:dichotomy-scope}
The past-cone estimate is formulated in the fixed self-similar normalization. Its inputs are the complete terminal graph and a good scale at the nearby singular point, compared at the same physical time.
\end{rem}

\begin{rem}\label{remark:purity-scope}
Upper semicontinuity excludes higher-index singularities near a point of $\mathcal S_k^*$, and Hypothesis \ref{hypothesis:stratum-purity} excludes lower-index singularities. For $k=0$ the latter condition is automatic. At a nondegenerate neckpinch, past isolation follows from \cite[Theorem 1.7]{SunXue2022}, and full space-time isolation follows from \cite[Theorem 1.1(i)]{SunWangXue2025}. The mean-convex neighborhood property for cylindrical singularities is established in \cite{BamlerLai2025}, following \cite{ChoiHaslhoferHershkovits2022,ChoiHaslhoferHershkovitsWhite2022}.

More precisely, \cite[Theorem 1.11]{BamlerLai2025} states that every singular point sufficiently near a multiplicity-one $(n,k)$-cylindrical singularity has a multiplicity-one round $(n,k')$-cylindrical tangent flow with $k'\leq k$. Upper semicontinuity and $\Theta_0<\cdots<\Theta_{n-1}$ exclude $k'>k$ in a smaller neighborhood. The lower-index alternative $k'<k$ remains possible. H1 is therefore a separate input for the unit-regular integral Brakke flows in the main theorem. The index bound alone leaves H2, the path condition, isolation of singular points, and a finite component count unresolved.
\end{rem}

\begin{rem}\label{remark:component-structure-scope}
Hypothesis \ref{hyp:H2} supplies relatively open components. For $k=0$, it follows from the isolation of spherical singularities in Lemma \ref{lemma:spherical-singularity-isolation}. The parabolic H\"older paths used to analyze the time coordinate are required separately only in the statements of the general-dimensional time-slice results. A comb space illustrates why compactness alone is not a substitute for component openness.
\end{rem}

\subsection{Classes in which the hypotheses are theorems}\label{subsection:benchmark-classes}

Nondegenerate singularities and generic finite-singularity flows provide two benchmark classes. Space-time isolation of nondegenerate cylindrical singularities follows from \cite[Theorem 1.1(i)]{SunWangXue2025}, while the generic perturbation theorem of \cite{DanielsHolgateHershkovitsSzekelyhidi2026} yields finite singular sets and hence verifies Hypotheses \ref{hyp:H1} and \ref{hyp:H2}.

\begin{prop}\label{proposition:nondegenerate-isolation}
Let $M_t$ be a mean curvature flow with only cylindrical singularities, and let $1\leq k\leq n-1$ and let $X\in\mathcal S_k^*$ be nondegenerate in the sense of Sun and Xue \cite[Definition 1.6]{SunXue2022}. Then $X$ is isolated in the space-time singular set: there is a parabolic neighbourhood $\PB_\delta(X)$ with
\begin{equation}\label{equation:nondegenerate-isolation}
S\cap\PB_\delta(X)=\{X\}.
\end{equation}
Consequently the stratum purity holds at $X$, the component structure holds on a neighbourhood of $X$, and $\{X\}$ is a connected component of $S$.
\end{prop}
\begin{rem}\label{remark:nondegenerate-isolation-source}
The isolation statement is \cite[Theorem 1.1(i)]{SunWangXue2025}; the corresponding past-only neighborhood was established in \cite[Theorem 1.7]{SunXue2022}. A singleton component satisfies local purity, component openness, and the path requirement directly.
\end{rem}

\begin{corr}\label{corollary:generic-unconditional}
For every flow produced by the generic perturbation theorem of \cite{DanielsHolgateHershkovitsSzekelyhidi2026}, Hypotheses \ref{hyp:H1} and \ref{hyp:H2} hold and the singular set is a finite union of singleton components.
\end{corr}
\begin{proof}
The perturbation theorem yields a finite space-time singular set. Write this set as $S=\{X_1,\dots,X_N\}$. If $S=\emptyset$, every assertion is immediate. Otherwise, define
\begin{equation*}
d=\min\{\dist_P(X_a,X_b):a\ne b\}>0,
\end{equation*}
where positivity follows because this is a minimum over finitely many positive distances. For each $X\in S$, choose $\rho_X\in(0,d/2)$. Then $\PB_{\rho_X}(X)\cap S=\{X\}$.

To verify H1, suppose $X\in\mathcal S_k^*$ with $k\geq1$. Every singular point of a lower stratum $\mathcal S_j^*$ with $j<k$ is a point of $S$ different from $X$, because the strata are pairwise disjoint. It therefore lies outside $\PB_{\rho_X}(X)$. This proves \eqref{equation:stratum-purity}.

To verify \ref{hyp:H2}, fix a stratum $\mathcal S_k^*$. Every component is a singleton $\{X\}=\mathcal S_k^*\cap\PB_{\rho_X}(X)$, which is open in $\mathcal S_k^*$. For the additional path condition used in the time-slice results, observe that any connected subset of a finite set is a singleton: if it contained two distinct points, the same isolating balls would separate it into two nonempty relatively open sets. Hence every component is $\{X\}$, and the constant path $\gamma(u)=X$ joins its points and is parabolic $\beta$-H\"older with constant zero for every $\beta\in(1/2,1]$.

Theorem \ref{theorem:main-finiteness} applies under \ref{hyp:H1} and \ref{hyp:H2}. Its component conclusion is here immediate: the components are precisely the $N$ singletons $\{X_a\}$. The additional componentwise path condition holds by constant paths as well; hence the subsequent time-slice results also apply.
\end{proof}
\begin{rem}\label{remark:nondegeneracy-versus-strata}
If every singular point is either spherical or is a nondegenerate cylindrical singularity with $1\leq k\leq n-1$, Lemma \ref{lemma:spherical-singularity-isolation}, Proposition \ref{proposition:nondegenerate-isolation} and the compactness of $S$ yield the finiteness conclusion directly. The isolating parabolic neighborhoods form an open cover of $S$, and a finite subcover contains only finitely many singular points. Hypotheses \ref{hyp:H1} and \ref{hyp:H2} then hold automatically, and every component is a singleton. Degenerate singularities need not be isolated in full space-time; accordingly, the general component theorem uses H1 and H2 to count components even when a singular stratum contains a smooth closed curve, as in the marriage-ring construction \cite{SunWangXue2025,HJ25}. The generic theorem of \cite{DanielsHolgateHershkovitsSzekelyhidi2026} concerns perturbed initial data with nondegenerate spherical and cylindrical singularities; its finite point count and the present finite component count address different geometric conclusions.
\end{rem}

\subsection{Past-cone isolation from the terminal graph}

We prove a past-only isolation statement at every cylindrical singularity using the complete terminal cylindrical graph.

\begin{thm}\label{theorem:stability}
Let $\Lambda$ be the entropy bound and let $k\in\{0,\dots,n-1\}$. For every $X\in\mathcal S_k^*$ there is $\rho_X>0$ such that $S\cap\PB_{\rho_X}(X)$ contains no point $Y=(x_Y,t_Y)\ne X$ with $t_Y<t_0$ and
\begin{equation}\label{equation:separation}
|x_Y-x_0|\le\sqrt{t_0-t_Y}.
\end{equation}
The constant $\rho_X$ depends on $X$ and on $(n,\Lambda)$.
\end{thm}

\begin{rem}\label{remark:past-cone-scope}
Theorem \ref{theorem:stability} is independent of the component-counting hypotheses. Finite component counts use Hypotheses \ref{hyp:H1} and \ref{hyp:H2}; finite singular times additionally use the componentwise path condition stated in Theorem \ref{theorem:finiteness-singular-times}. The arrival-time, surgery, and perturbation theorems carry the geometric hypotheses stated in their respective sections. The local parabolic cone property in \cite[Section 5]{Colding2016} concerns a H\"older graph constraint and its time-slice consequences; it is distinct from the past-only singular-point exclusion proved here.
\end{rem}

\begin{proof}[Proof of Theorem \ref{theorem:stability}]
Fix $X=(x_0,t_0)\in\mathcal S_k^*$ and choose $\tau_X>0$ as in Definition \ref{definition:self-similar}. By Definition \ref{definition:relative-scale} and the choice of $\rho(X)$, every radius $0<r<\rho(X)$ is admissible. Since $s(\tau)=\rho(X)e^{-\tau/2}<\rho(X)$ for $\tau>0$, the normalization $\Sigma_\tau$ of Definition \ref{definition:self-similar} satisfies
\begin{equation}\label{equation:normalized-closeness}
\Sigma_\tau\cap B_{R_n} \text{ is described by Definition \ref{definition:relative-scale}, with}\ \|u(\cdot,\tau)\|_{C^2}\le\delta_0\le\delta_*
\end{equation}
for every $\tau\ge\tau_X$. Thus the graph covers the complete intersection with $B_{R_n}$. Lemma \ref{lemma:uniform-graph-curvature} supplies a fixed $K_0=K_0(n)$ such that the represented portion has second fundamental form at most $K_0$.

Let $C_*=C_*(n)\geq1$ and $C=C(n)$ be graphical comparison constants with the following property. Whenever the time-$(-1)$ slice of $\Phi_{r,Y}(\Mf)$ is $C^2$-$\delta_0$-close to $\mathcal C_j$, its model sphere has radius $\sqrt{2(n-j)}$, and there is a point of the original slice $M_{t_Y-r^2}$ at distance at most $C_*r$ from $x_Y$ at which the original, unscaled second fundamental form satisfies
\begin{equation}\label{equation:good-scale-curvature}
|A_{M_{t_Y-r^2}}|\geq\frac{1}{r}\left(\frac1{\sqrt2}-C\delta_0\right)\geq\frac1{2r}.
\end{equation}
The existence of such a point follows by taking a point over the model sphere nearest to the origin in the axial coordinate and using the $C^2$ comparison of the second fundamental form. We therefore decrease $\delta_0$, if necessary, until the last inequality holds. Now set
\begin{equation*}
\rho_X=\min\{\rho(X)/4,s(\tau_X)/2\},
\qquad
\varepsilon_X=\min\left\{\frac1{8K_0},\frac{\sqrt{\delta_0}}8,\frac1{4C_*}\right\}.
\end{equation*}
Let $Y=(x_Y,t_Y)\in S\cap\PB_{\rho_X}(X)$ be distinct from $X$ and satisfy \eqref{equation:separation}. Write $a=\sqrt{t_0-t_Y}$. Choose $\tau_Y$ with $s(\tau_Y)=a$. Since $Y\in\PB_{\rho_X}(X)$, we have $a\leq\rho_X\leq s(\tau_X)/2$ and hence $\tau_Y>\tau_X$.

By the definition of $\rho(Y)$ as a supremum of admissible thresholds, every scale $0<r<\rho(Y)$ is admissible. Choose a good scale
\begin{equation*}
0<r_Y<\min\{\rho(Y),\varepsilon_X a\},
\end{equation*}
for which $\Phi_{r_Y,Y}(\Mf)$ at time $-1$ is $C^2$-$\delta_0$-close to $\mathcal C_j$, where $j$ is the stratum index of $Y$. Both quantities in this minimum are positive, and hence the choice is always possible. Define $\tau_*$ and the associated normalized center and scale by
\begin{equation}\label{equation:past-cone-time-layer}
s(\tau_*)^2=a^2+r_Y^2,
\qquad
y_*=\frac{x_Y-x_0}{s(\tau_*)},
\qquad
\sigma'=\frac{r_Y}{s(\tau_*)}.
\end{equation}
Since $r_Y<\varepsilon_Xa$ and $\varepsilon_X\leq1/8$, it follows that
\begin{equation*}
s(\tau_*)^2=a^2+r_Y^2
<a^2(1+\varepsilon_X^2)
\leq\frac{65}{256}s(\tau_X)^2.
\end{equation*}
It follows from the strict monotonicity of $s$ that $s(\tau_X)>s(\tau_*)>a=s(\tau_Y)$, and hence $\tau_X<\tau_*<\tau_Y$. The time-$(-1)$ slice of $\Phi_{r_Y,Y}(\Mf)$ is, after the dilation $r_Y/s(\tau_*)$ and translation to $y_*$, exactly the corresponding portion of $\Sigma_{\tau_*}$. Indeed, its physical time is
\begin{equation*}
t_Y-r_Y^2=t_0-(a^2+r_Y^2)=t_0-s(\tau_*)^2=t(\tau_*),
\end{equation*}
and, if $w$ is a point of that dilated slice, the identity
\begin{equation}\label{equation:past-cone-spatial-comparison}
w=\frac{x-x_Y}{r_Y}
\quad\Longleftrightarrow\quad
\frac{x-x_0}{s(\tau_*)}=y_*+\sigma'w
\end{equation}
identifies the two normalizations.

Since $\tau_*>\tau_X$, the complete-graph property \eqref{equation:normalized-closeness} and Lemma \ref{lemma:uniform-graph-curvature} yield
\begin{equation}\label{equation:past-cone-upper}
\sup_{\Sigma_{\tau_*}\cap B_{R_n}}|A|\leq K_0.
\end{equation}
On the other hand, let $x$ be the point of $M_{t_Y-r_Y^2}$ supplied by \eqref{equation:good-scale-curvature}, and define $p=(x-x_0)/s(\tau_*)$. The spatial identity \eqref{equation:past-cone-spatial-comparison} places $p$ in $\Sigma_{\tau_*}$. Spatial dilation by $s(\tau_*)^{-1}$ multiplies the second fundamental form by $s(\tau_*)$; consequently, we obtain
\begin{equation}\label{equation:past-cone-lower}
|p-y_*|\leq C_*\sigma',
\qquad
|A_{\Sigma_{\tau_*}}(p)|
=s(\tau_*)\,|A_{M_{t_Y-r_Y^2}}(x)|
\geq\frac{s(\tau_*)}{2r_Y}
=\frac1{2\sigma'}.
\end{equation}
Since $r_Y<\varepsilon_Xa$ and $s(\tau_*)>a$, we have $\sigma'<\varepsilon_X$. Moreover, the separation condition \eqref{equation:separation} yields
\begin{equation*}
|y_*|=\frac{|x_Y-x_0|}{s(\tau_*)}\leq\frac{a}{s(\tau_*)}<1,
\end{equation*}
and hence
\begin{equation*}
|p|\leq |y_*|+C_*\sigma'<1+C_*\varepsilon_X\leq\frac54<R_n.
\end{equation*}
Thus $p$ lies in the domain of \eqref{equation:past-cone-upper}, while
\begin{equation*}
|A(p)|\geq\frac1{2\sigma'}>\frac1{2\varepsilon_X}\geq4K_0.
\end{equation*}
This contradicts \eqref{equation:past-cone-upper} and proves that no such $Y$ exists.
\end{proof}

\begin{rem}\label{remark:graphical-terminal-input}
The curvature upper bound is used at the terminal time $\tau_*$ defined by \eqref{equation:past-cone-time-layer}, and the strict inequality $\tau_*>\tau_X$ places this time inside the complete-graph interval. Since every scale below $\rho(Y)$ remains admissible, the good scale can be chosen with $r_Y<\varepsilon_Xa$ without imposing a relation between $\rho(Y)$ and $a$. The conclusion excludes past singular points satisfying \eqref{equation:separation}.
\end{rem}

\begin{corr}\label{corollary:no-accumulation}
For every $X\in\mathcal S_k^*$ there is $\rho_X>0$ such that $S\cap\PB_{\rho_X}(X)$ contains no point $Y=(x_Y,t_Y)\ne X$ with $t_Y<t_0$ and $|x_Y-x_0|\le\sqrt{t_0-t_Y}$. In particular, no sequence of singular points in the past cone of $X$ accumulates at $X$.
\end{corr}
\begin{proof}
The first assertion is exactly Theorem \ref{theorem:stability}. For the non-accumulation assertion, suppose instead that points $Y_i\in S$ converge to $X$ and satisfy the past-time inequality $t_{Y_i}<t_0$ together with the spatial inequality $|x_{Y_i}-x_0|\le\sqrt{t_0-t_{Y_i}}$. Since $Y_i\to X$ in space-time, every sufficiently large $i$ satisfies $Y_i\in\PB_{\rho_X}(X)$ and $Y_i\ne X$. Such a point lies in the neighborhood excluded by the first assertion, a contradiction. Therefore no sequence of the specified past-cone singular points accumulates at $X$.
\end{proof}

\begin{defn}\label{definition:cm-cylindricality}
Following \cite[Section 3.2]{Colding2016}, we say that $\Mf$ is \emph{$(k,\eta)$-cylindrical at $X=(x,t)$ on the time-scale $\tau>0$} if for every $0<s\leq\tau$, the rescaled slice

\begin{equation*}
s^{-1/2}\bigl(B_{\eta^{-1}\sqrt s}(x)\cap M_{t-s}-x\bigr)
\end{equation*}

is a graph over a fixed cylinder in $\mathcal C_k$ of a function with $C^1$ norm at most $\eta$. The cylinder at $X$ is fixed as $s$ varies. The flow is \emph{uniformly $(k,\eta)$-cylindrical on a set $A\subset S$ on the time-scale $\tau$} when this holds at every $X\in A$ with the same $\tau$; the cylinder and its axis may vary with $X$. This is a time-slice graphical condition, not a statement in the CHN pseudometric $d_B$.
\end{defn}

\begin{lem}\label{lemma:local-cylindrical-neighborhoods}
Assume Hypothesis \ref{hypothesis:stratum-purity}. Let $\eta>0$. For every $k\in\{0,\dots,n-1\}$ and every $X\in\mathcal{S}_k^*$, there exist a parabolic neighborhood $\PB_{\rho_X}(X)$ and a time-scale $\tau_X>0$ such that:
\begin{itemize}
  \item[(i)] $\Mf$ is uniformly $(k,\eta)$-cylindrical, in the sense of Definition \ref{definition:cm-cylindricality}, on $S\cap\PB_{\rho_X}(X)$ on the time-scale $\tau_X$;
  \item[(ii)] $S\cap\PB_{\rho_X}(X)\subset\mathcal{S}_k^*$.
\end{itemize}
\end{lem}

\begin{proof}
We first prove (ii), separating the two possible directions in which the stratum index could change. Let $X\in\mathcal S_k^*$; then $\Theta(X)=\Theta_k$.

\textit{Step 1: exclusion of higher-index points.} Suppose that every neighborhood of $X$ contained a point of $\mathcal S_m^*$ for some $m>k$. Since there are only finitely many indices, we could select a fixed $m>k$ and a sequence $Y_i\in\mathcal S_m^*$ with $Y_i\to X$. Upper semicontinuity of the Gaussian density would then yield
\begin{equation*}
\Theta_k=\Theta(X)\geq\limsup_{i\to\infty}\Theta(Y_i)=\Theta_m,
\end{equation*}
whereas Lemma \ref{lemma:stratification-gaussian-equivalence} yields $\Theta_m>\Theta_k$. This contradiction produces $\rho_{\mathrm{high}}>0$ such that $\PB_{\rho_{\mathrm{high}}}(X)\cap S$ contains no point of index greater than $k$. No hypothesis is needed for this direction.

\textit{Step 2: exclusion of lower-index points.} If $k\geq1$, Hypothesis \ref{hypothesis:stratum-purity} supplies $\rho_{\mathrm{low}}>0$ such that $\PB_{\rho_{\mathrm{low}}}(X)$ contains no point of $\mathcal S_j^*$ with $j<k$. If $k=0$, there is no lower index and we take $\rho_{\mathrm{low}}=1$. Put $\rho=\min\{\rho_{\mathrm{high}},\rho_{\mathrm{low}}\}$. Every point of $S$ belongs to exactly one stratum; hence Steps 1 and 2 leave only the index $k$. Thus
\begin{equation*}
S\cap\PB_\rho(X)\subset\mathcal S_k^*,
\end{equation*}
which is precisely (ii).

\textit{Step 3: uniform cylindrical scales on the resulting compact piece.} Choose $0<\rho_X<\rho/2$. Then the closure of $\PB_{\rho_X}(X)$ is contained in $\PB_\rho(X)$, and hence
\begin{equation*}
K:=S\cap\overline{\PB_{\rho_X}(X)}
\end{equation*}
is a compact subset of $\mathcal S_k^*$. If $k=n-1$, the first assertion of Colding--Minicozzi's uniform cylindrical time-scale theorem \cite[Proposition 4.4]{Colding2016} applies directly to $K$. Suppose now that $k<n-1$. For each $Z\in K$, Steps 1 and 2 supply $r_Z>0$ such that $\PB_{r_Z}(Z)\cap(S\setminus\mathcal S_k)=\emptyset$. Compactness of $K$ gives finitely many centers $Z_1,\dots,Z_m$ for which the balls $\PB_{r_{Z_a}/4}(Z_a)$ cover $K$. Set $\varepsilon_K=\frac14\min_a r_{Z_a}>0$. If $Y\in K$ and $W\in S\setminus\mathcal S_k$ satisfied $\dist_P(Y,W)<\varepsilon_K$, then choosing $a$ with $Y\in\PB_{r_{Z_a}/4}(Z_a)$ would give $\dist_P(W,Z_a)<r_{Z_a}/2$, contrary to the defining exclusion ball. Consequently, the distance from every point of $K$ to $S\setminus\mathcal S_k$ is at least $\varepsilon_K$, and therefore
\begin{equation*}
K\subset \mathcal S_k^*\setminus \mathcal{PT}_{\varepsilon_K}(S\setminus\mathcal S_k).
\end{equation*}
Therefore, the second, truncated-stratum assertion of the same proposition applies to $K$; here $\mathcal{PT}_{\varepsilon}(A)$ denotes the open parabolic $\varepsilon$-neighborhood of $A$. In either case, with the prescribed accuracy $\eta$, Proposition 4.4 supplies $\tau_X>0$ such that $\Mf$ is uniformly $(k,\eta)$-cylindrical on $K$ on the time-scale $\tau_X$, in exactly the sense of Definition \ref{definition:cm-cylindricality}. Uniqueness of the cylindrical tangent flow \cite{Colding2015b} identifies the model at each such $Y$ with $T^{(k)}$; no other cylinder can occur because $Y$ remains in $\mathcal S_k^*$. Restricting to $Y\in S\cap\PB_{\rho_X}(X)\subset K$ proves (i).
\end{proof}

\begin{rem}\label{remark:cm16a-imports}
The uniform scale conclusion uses \cite[Proposition 4.4]{Colding2016}; the index of nearby singular points is supplied separately by upper semicontinuity and Hypothesis \ref{hypothesis:stratum-purity}.
\end{rem}

\begin{lem}\label{lemma:uniform-reference-scale}
Assume Hypothesis \ref{hypothesis:stratum-purity}. For every prescribed $\delta>0$, there exists $r_0=r_0(\mathcal M,\delta)>0$ such that, for every $X\in S$, the flow $\Mf$ is $(k,\delta)$-cylindrical at $X$ on the time-scale $r_0^2$, where $k$ is determined by the unique stratum containing $X$ and the cylindrical axis may vary with $X$.
\end{lem}

\begin{proof}
If $S=\varnothing$, the assertion is vacuous. Assume $S\ne\varnothing$ and choose $\eta\in(0,\delta)$. For each $X\in S$, Lemma \ref{lemma:local-cylindrical-neighborhoods} supplies $\rho_X>0$ and $\tau_X>0$ such that all singular points in $\PB_{\rho_X}(X)$ lie in the same stratum as $X$ and $\Mf$ is uniformly $(k,\eta)$-cylindrical there on the time-scale $\tau_X$. Since $S$ is compact, there are finitely many points $X_1,\dots,X_N$ such that
\begin{equation}\label{equation:finite-cylindrical-cover}
S\subset\bigcup_{i=1}^N\PB_{\rho_{X_i}}(X_i).
\end{equation}
Set $\tau_0=\min_i\tau_{X_i}>0$ and $r_0=\sqrt{\tau_0}$. If $Y\in S$, choose $i$ with $Y\in\PB_{\rho_{X_i}}(X_i)$. Part (ii) of the local lemma fixes the index $k_i$ of $Y$, and part (i) gives $(k_i,\eta)$-cylindricality on the time-scale $\tau_{X_i}\ge\tau_0$. Restricting to the smaller time-scale $\tau_0$ preserves the condition. Since $\eta<\delta$, this proves the assertion.
\end{proof}

\begin{rem}\label{remark:reference-scale}
Here $r_0$ is a spatial reference parameter and $r_0^2$ is the corresponding CM time-scale. The proof uses the graphical cylindricality of Definition \ref{definition:cm-cylindricality} and is independent of the CHN pseudometric used in the separate quantitative-stratification module.
\end{rem}

\subsection{Definition of Quantitative Singular Strata}\label{subsection:quantitative-strata-definition}

The quantitative strata record, at every scale in a fixed range, how far the flow is from splitting off additional Euclidean symmetries.

\begin{defn}\label{definition:quantitative-strata}
Given a Brakke flow $\mathcal M$, parameters $\eta>0$ and $0<r<r_0$, and an integer $0\leq j\leq n-1$, define
\begin{equation}\label{equation:quantitative-strata-def}
\begin{aligned}
\mathcal S^j_{\eta,r}(\mathcal M)
=\bigl\{X\in\spt(\mathcal M)\;\big|\;
&\forall s\in[r,r_0],\ \Phi_{s,X}(\mathcal M)\text{ is not }\eta\text{-close}\\
&\text{to any }(j+1)\text{-self-similar Brakke flow }T\bigr\}.
\end{aligned}
\end{equation}
The total symmetry dimension $D(T)$ in \eqref{equation:total-symmetry} is used in this definition. We also define
\begin{equation}\label{equation:quantitative-eta-stratum}
\mathcal S^j_\eta(\mathcal M)=\bigcap_{0<r<r_0}\mathcal S^j_{\eta,r}(\mathcal M).
\end{equation}
At a singular point of a flow with only cylindrical singularities, the tangent flow is a shrinking sphere or cylinder. This tangent-flow restriction does not restrict the comparison flows in the quantitative definition: static and quasistatic models remain included, exactly as in \cite[Definition 1.10]{CheegerHaslhoferNaber2013}.
\end{defn}

The quantitative strata are nested in the increasing direction:
\begin{equation}\label{equation:quantitative-nesting}
\mathcal S^0_{\eta,r}\subset\mathcal S^1_{\eta,r}\subset\cdots\subset\mathcal S^{n-1}_{\eta,r}.
\end{equation}
Indeed, if $X\in\mathcal S^j_{\eta,r}$, then no scale in $[r,r_0]$ is $\eta$-close to a model with $D\geq j+1$. Since $D\geq j+2$ implies $D\geq j+1$, the same point belongs to $\mathcal S^{j+1}_{\eta,r}$. The intersection over $r$ in \eqref{equation:quantitative-eta-stratum} preserves this nesting.

\begin{rem}\label{remark:quantitative-nesting}
The increasing nesting direction is consistent with the classical stratification, where $\mathcal{S}_j = \bigcup_{i \leq j} \mathcal{S}_i^*$ is also increasing in $j$: the condition ``not close to a shrinker with at least $j+1$ symmetries'' becomes weaker as $j$ increases, hence the $j$-th quantitative stratum becomes larger.
\end{rem}

\begin{defn}\label{definition:bounded-brakke-class}
Following \cite[Section 2.1]{CheegerHaslhoferNaber2013}, for an open spatial set $V\subset\mathbb R^{n+1}$ and a time interval $I$, we write $\mathcal M\in\mathcal B^n_\Lambda(V\times I)$ when $\mathcal M$ is a Brakke flow of $n$-dimensional integral varifolds on $V\times I$ whose mass measures satisfy $\mu_t(V)\le\Lambda$ for every $t\in I$. Thus the notation includes both the integral-varifold Brakke-flow condition and the uniform local mass bound used by Cheeger, Haslhofer and Naber.
\end{defn}

\subsection{Cone-Splitting Lemma}\label{subsection:cone-splitting}

The cone-splitting principle states that an approximate $j$-symmetry together with a transverse approximate self-similar direction produces an approximate $(j+1)$-symmetry. We use the parabolic version proved by Cheeger, Haslhofer and Naber, specialized to cylindrical shrinkers.

\begin{lem}\label{lemma:cone-splitting}
For every $n$ and $\Lambda$ and $\eta>0$ and $\rho\in(0,1)$, and $R\ge2$, there exists $\delta=\delta(n,\Lambda,\eta,\rho,R)>0$ such that the following holds. Let $\mathcal M\in\mathcal B^n_\Lambda(B_{2R}(0)\times(-4R^2,4R^2))$ have entropy $\lambda(\mathcal M)\le\Lambda$ and only cylindrical singularities. Suppose that:
\begin{itemize}
  \item[(i)] the flow $\mathcal M$ is $(\delta,R,j)$-selfsimilar at $X=(0,0)$ with respect to the axis $V^j\times\{0\}$ of a cylindrical shrinker;
  \item[(ii)] there is a point $Y=(y,s)\in\PB_1(0)$ satisfying $|s|<\rho^2$ and $\operatorname{dist}(y,V)\ge\rho$, at which $\mathcal M$ is $(\delta,2,0)$-selfsimilar.
\end{itemize}
Then $\mathcal M$ is $(\eta,1,j+1)$-selfsimilar at $X$.
\end{lem}

\begin{rem}\label{remark:cone-splitting-source}
This is the shrinking-cylinder alternative of \cite[Lemma 3.9]{CheegerHaslhoferNaber2013}. The transversality condition $\operatorname{dist}(y,V)\ge\rho$ creates one additional spatial symmetry. The general line-up and propagation statement that follows from cone-splitting and quantitative rigidity is \cite[Corollary 3.10]{CheegerHaslhoferNaber2013}; we use that formulation directly.
\end{rem}

\subsection{Volume Estimate for Quantitative Strata}\label{subsection:volume-estimate}

The quantitative strata satisfy Minkowski volume estimates in the spirit of the Cheeger--Naber theory.

\begin{thm}\label{theorem:volume-estimate}
Fix $j\in\{0,\dots,n-1\}$. Fix $\varepsilon>0$ and $\eta>0$. Also fix $\Lambda<\infty$ and a reference scale $r_0>0$. There exists $C=C(n,\Lambda,\eta,\varepsilon,r_0)<\infty$ with the following property. For every $\mathcal M\in\mathcal B^n_\Lambda(B_{2r_0}(0)\times(-4r_0^2,4r_0^2))$ with $\lambda(\mathcal M)\leq\Lambda$ and every $0<r<r_0$, the volume estimate reads
\begin{equation}\label{equation:volume-estimate}
\Vol\left(\PB_r(\mathcal S^j_{\eta,r}(\mathcal M))\cap\PB_{r_0}(0)\right)\leq C r^{n+3-j-\varepsilon},
\end{equation}
where $\PB_r(A)=\{X:\dist_P(X,A)<r\}$ denotes the parabolic $r$-neighborhood.
\end{thm}

\begin{rem}\label{remark:volume-estimate-role}
The estimate is \cite[Theorem 1.14]{CheegerHaslhoferNaber2013} after parabolic rescaling by $r_0$; the exponent is $N+2-j-\varepsilon=n+3-j-\varepsilon$ for hypersurfaces in $\mathbb R^{n+1}$. For $\mathcal S^j_\eta=\bigcap_{0<r<r_0}\mathcal S^j_{\eta,r}$, the inclusion $\mathcal S^j_\eta\subset\mathcal S^j_{\eta,r}$ makes \eqref{equation:volume-estimate} available at every scale $r$. The covering argument below converts this family of estimates into a Minkowski-dimension bound. The component proof uses the classical cylindrical strata and the local cylindricality of Lemma \ref{lemma:local-cylindrical-neighborhoods}.
\end{rem}

\subsection{Separation of Cylindrical Tangent Flows}\label{subsection:separation}

Distinct cylindrical shrinkers are uniformly separated, hence a flow close to one of them cannot be close to another.

\begin{lem}\label{lemma:separation-shrinkers}
There exists $\eta_0 = \eta_0(n) > 0$ such that for any $k \neq m$ with $0 \leq k, m \leq n-1$, the cylindrical shrinkers $T^{(k)}$ and $T^{(m)}$ satisfy
\begin{equation}\label{equation:separation-bound}
d_B(T^{(k)}, T^{(m)}; \PB_1(0)) \geq \eta_0.
\end{equation}
Consequently, for $0 < \eta < \eta_0$, no flow can be simultaneously $\eta$-close to $T^{(k)}$ and to $T^{(m)}$ with $k \neq m$.
\end{lem}

\begin{proof}
To prove the separation, we argue by contradiction. Suppose there exist sequences $k_i \neq m_i$ such that
\begin{equation}\label{equation:shrinker-distance-to-zero}
d_B(T^{(k_i)}, T^{(m_i)}; \PB_1(0)) \to 0.
\end{equation}
Since $k_i,m_i\in\{0,\dots,n-1\}$, after passing to a subsequence we may assume that $k_i\equiv k$ and $m_i\equiv m$ are constant, with $k\ne m$. Equation \eqref{equation:shrinker-distance-to-zero} then yields
\begin{equation}\label{equation:equal-shrinker-distance}
d_B(T^{(k)},T^{(m)};\PB_1(0))=0,
\end{equation} and hence $T^{(k)}=T^{(m)}$ on the relevant local domain, because the CHN pseudometric distinguishes different $0$-selfsimilar flows \cite[Section 2.4]{CheegerHaslhoferNaber2013}.

At any regular time $t\in(-1,0)$ the supports are the cylinders $\mathbb R^k\times S^{n-k}_{\sqrt{2(n-k)(-t)}}$ and $\mathbb R^m\times S^{n-m}_{\sqrt{2(n-m)(-t)}}$. Equality of these supports would identify their maximal Euclidean translation subspaces, whose dimensions are $k$ and $m$, respectively, contradicting $k\neq m$. Moreover, the difference of their squared spherical radii is $2(m-k)(-t)\neq0$. Thus the two local flows cannot coincide.

Therefore $\min_{k \neq m} d_B(T^{(k)}, T^{(m)}; \PB_1(0)) > 0$, and we take $\eta_0$ to be half of this minimum. If a flow were simultaneously $\eta$-close to $T^{(k)}$ and $T^{(m)}$, the triangle inequality for $d_B$ would yield $d_B(T^{(k)},T^{(m)};\PB_1(0))\leq2\eta<2\eta_0$, contradicting the definition of the minimum. This proves the final assertion.
\end{proof}

\begin{rem}\label{remark:separation-density}
The separation also follows directly from the CHN property that $d_B$ distinguishes different $0$-selfsimilar flows. For an explicit support argument, choose $0<\tau<1/(2n)$ and look at $t=-\tau$. The cylindrical radii are $\sqrt{2(n-k)\tau}<1$, and consequently the axial point with zero axial coordinate gives a nonempty intersection with the open unit spatial ball. For distinct $k,m$ these radii are different, and hence the supports in that ball are unequal.
\end{rem}
\subsection{Compatibility with Classical Strata}\label{subsection:compatibility}

In the cylindrical setting, the quantitative strata recover the classical strata exactly.

\begin{prop}\label{proposition:compatibility-strata}
Let $\mathcal{M}$ be a Brakke flow with only cylindrical singularities, and fix the reference scale $r_0$ in Definition \ref{definition:quantitative-strata}. For $X\in\spt(\mathcal M)$ and $k\in\{0,\dots,n-1\}$, the following two statements are equivalent:
\begin{itemize}
\item[(i)] $X\in\mathcal S_k^*$;
\item[(ii)] for every sufficiently small $\eta>0$, there is $r_X(\eta)>0$ such that
\begin{equation}\label{equation:quantitative-sandwich-small-scales}
X\in\mathcal S^k_{\eta,r}\setminus\mathcal S^{k-1}_{\eta,r}
\qquad\text{for every }0<r<r_X(\eta),
\end{equation}
where $\mathcal S^{-1}_{\eta,r}=\emptyset$.
\end{itemize}
\end{prop}

\begin{proof}
\textit{Step 1: recall the recovery formula and its monotonicity in $\eta$.} Cheeger, Haslhofer and Naber \cite[(1.13)]{CheegerHaslhoferNaber2013} identify the classical symmetry stratum with
\begin{equation*}
\bigcup_{\eta>0}\bigcap_{0<r<r_0}\mathcal S^j_{\eta,r}
=\bigcup_{\eta>0}\mathcal S^j_\eta.
\end{equation*}
Under the cylindrical hypothesis, uniqueness of the tangent flow identifies this classical stratum with $\mathcal S_j=\bigcup_{i\le j}\mathcal S_i^*$. If $\eta_2<\eta_1$, then being $\eta_2$-close implies being $\eta_1$-close; equivalently, failure to be $\eta_1$-close implies failure to be $\eta_2$-close. Consequently, membership in the quantitative stratum for one positive accuracy persists for every smaller accuracy.

\textit{Step 2: prove (i)$\Rightarrow$(ii).} Let $X\in\mathcal S_k^*$. Step 1 with $j=k$ supplies $\eta_0>0$ such that $X\in\mathcal S^k_\eta$ for every $0<\eta<\eta_0$. In particular, we have
\begin{equation}\label{equation:upper-quantitative-membership}
X\in\mathcal S^k_{\eta,r}\qquad(0<r<r_0).
\end{equation}
It remains to exclude the $(k-1)$-st quantitative stratum; when $k=0$ this is automatic because $\mathcal S^{-1}_{\eta,r}=\emptyset$.

Fix $0<\eta<\eta_0$. Convergence of dilations to the unique $k$-selfsimilar tangent cylinder allows us to choose one scale $s_\eta\in(0,r_0)$ such that $\Phi_{s_\eta,X}(\mathcal M)$ is $\eta$-close to that cylinder. Set $r_X(\eta)=s_\eta$. For every $0<r<r_X(\eta)$, we have $s_\eta\in[r,r_0]$. Since the selected model has total symmetry dimension $k$, this single scale violates the universal condition defining $\mathcal S^{k-1}_{\eta,r}$. Therefore
\begin{equation*}
X\notin\mathcal S^{k-1}_{\eta,r}\qquad(0<r<r_X(\eta)).
\end{equation*}
Together with \eqref{equation:upper-quantitative-membership}, this is exactly \eqref{equation:quantitative-sandwich-small-scales}. One fixed good scale $s_\eta$ belongs to every interval $[r,r_0]$ with $r<s_\eta$, and this suffices for the exclusion.

\textit{Step 3: prove (ii)$\Rightarrow$(i).} Assume \eqref{equation:quantitative-sandwich-small-scales} for every sufficiently small $\eta>0$, and fix one such $\eta$. For any scale $s\in(0,r_0]$, choose
\begin{equation*}
0<r<\min\{r_X(\eta),s\}.
\end{equation*}
Then $s\in[r,r_0]$, and the membership $X\in\mathcal S^k_{\eta,r}$ says that the dilation at scale $s$ is not $\eta$-close to any $(k+1)$-selfsimilar flow. Since $s$ was arbitrary, we obtain $X\in\bigcap_{0<r<r_0}\mathcal S^k_{\eta,r}$. The recovery formula therefore yields $X\in\mathcal S_k$, and hence $X\in\mathcal S_j^*$ for some $j\le k$.

If $j<k$, choose a smaller accuracy $\eta'>0$ for which both the hypothesis (ii) and Step 2 at $X\in\mathcal S_j^*$ are valid. For every sufficiently small $r$, Step 2 gives $X\in\mathcal S^j_{\eta',r}$, and nesting yields $X\in\mathcal S^{k-1}_{\eta',r}$. This contradicts the exclusion in \eqref{equation:quantitative-sandwich-small-scales} at the same accuracy $\eta'$ and the same scale $r$. Therefore $j=k$, which is (i).
\end{proof}

\subsection{Blaschke Selection and Closeness Propagation}\label{subsection:blaschke-closeness}

Compactness of the family of closed subsets and a density-based continuation principle support the accumulation arguments used below.

\begin{lem}\label{lemma:blaschke-selection}
Let $\{A_m\}$ be a sequence of nonempty compact subsets of a compact metric space $K$. Then there exists a subsequence converging in the Hausdorff metric to a nonempty compact subset $A_\infty \subset K$.
\end{lem}
\begin{proof}
Write $d_K$ for the metric on $K$ and $d_H$ for the induced Hausdorff metric on its nonempty compact subsets. We first prove total boundedness. Given $\varepsilon>0$, compactness of $K$ supplies a finite $\varepsilon$-net $E$. For every nonempty compact $A\subset K$, let $E_A=\{p\in E:\dist(p,A)<\varepsilon\}$. Then $E_A$ is nonempty, every point of $A$ lies within distance $\varepsilon$ of $E_A$, and every point of $E_A$ lies within distance $\varepsilon$ of $A$. Hence $d_H(A,E_A)\leq\varepsilon$. There are only finitely many nonempty subsets of $E$, and they therefore form a finite $\varepsilon$-net for the hyperspace.

Total boundedness yields a subsequence $\{A_{m_j}\}$ which is Cauchy for $d_H$: for each integer $q$, cover the hyperspace by finitely many balls of radius $2^{-q}$ and select a nested subsequence lying in one such ball. A diagonal selection gives $d_H(A_{m_i},A_{m_j})\leq2^{-q+1}$ whenever $i,j\geq q$. Define
\begin{equation*}
A_\infty=\bigcap_{N=1}^\infty\overline{\bigcup_{j\geq N}A_{m_j}}.
\end{equation*}
This is a nested intersection of nonempty compact sets and is therefore nonempty and compact. Fix $\varepsilon>0$ and choose $N$ such that $d_H(A_{m_i},A_{m_j})<\varepsilon$ for $i,j\geq N$. For $x\in A_{m_i}$ with $i\geq N$, choose $x_j\in A_{m_j}$ for $j\geq i$, with $x_i=x$ and $d_K(x_j,x)<\varepsilon$; this is possible because $d_H(A_{m_i},A_{m_j})<\varepsilon$. Compactness of $K$ gives a convergent subsequence whose limit belongs to $A_\infty$ and lies at distance at most $\varepsilon$ from $x$. Conversely, every point of $A_\infty$ is a limit of points from sets $A_{m_j}$ with arbitrarily large $j$, and hence lies within distance $\varepsilon$ of $A_{m_i}$ for $i\geq N$. Thus $d_H(A_{m_i},A_\infty)\leq\varepsilon$ for all $i\geq N$, which proves convergence.
\end{proof}
\begin{rem}\label{remark:blaschke-selection-classical}
This is a direct proof of the classical Blaschke selection theorem. See \cite[Section 45]{Munkres1999} for the general equivalence between compactness and the combination of completeness with total boundedness. The accumulation arguments below use only the Hausdorff-limit conclusion proved above.
\end{rem}

\begin{lem}\label{lemma:closeness-propagation}
Fix $n$ and $\Lambda$. For every $\eta>0$, there exists $\delta=\delta(n,\Lambda,\eta)>0$ such that the following holds. Let $\mathcal M\in\mathcal B^n_\Lambda(B_2(0)\times(-4,4))$ have entropy at most $\Lambda$. If $X\in\PB_1(0)$ belongs to its support and $0<s_0<r<1/2$ satisfy
\begin{equation}\label{equation:density-locked-hypotheses}
s_0<\delta r,
\qquad
F_{X,r}(\mathcal M)-F_{X,s_0}(\mathcal M)<\delta,
\end{equation}
then $\Phi_{r,X}(\mathcal M)$ is $\eta$-close in $\PB_1(0)$ to a $0$-selfsimilar Brakke flow.
\end{lem}

\begin{rem}\label{remark:closeness-propagation-role}
This is the quantitative rigidity lemma of Cheeger, Haslhofer and Naber \cite[Lemma 3.2]{CheegerHaslhoferNaber2013}, restated in our scale notation. The conclusion identifies a selfsimilar model; at a cylindrical singular point, the more precise cylinder index and axis are supplied separately by tangent-flow uniqueness and Lemma \ref{lemma:local-cylindrical-neighborhoods}.
\end{rem}

\subsection{Non-Accumulation at Higher Strata}\label{subsection:non-accumulation-higher}

Lower-dimensional strata cannot accumulate at points lying in higher-dimensional strata.

\begin{lem}\label{lemma:higher-stratum-separation} Assume the stratum purity (Hypothesis \ref{hypothesis:stratum-purity}). 
Let $m > k$. If $X \in \mathcal{S}_m^*$, then $X \notin \overline{\mathcal{S}_k^*}$; more precisely, there exists a neighborhood of $X$ disjoint from $\mathcal{S}_k^*$.
\end{lem}

\begin{proof}
Apply Lemma \ref{lemma:local-cylindrical-neighborhoods} to $X\in\mathcal{S}_m^*$. There is a parabolic neighborhood $\PB_{\rho_X}(X)$ such that
\begin{equation}\label{equation:higher-stratum-openness}
S\cap\PB_{\rho_X}(X)\subset\mathcal{S}_m^*.
\end{equation}
If a point $Y$ belonged to $\mathcal S_k^*\cap\PB_{\rho_X}(X)$, then $Y\in S$ and \eqref{equation:higher-stratum-openness} would force $Y\in\mathcal S_m^*$. Thus $Y$ would belong to both $\mathcal S_k^*$ and $\mathcal S_m^*$, contradicting the disjointness of the stratification because $k<m$. Consequently, we obtain
\begin{equation*}
\mathcal S_k^*\cap\PB_{\rho_X}(X)=\emptyset.
\end{equation*}
If $X$ belonged to $\overline{\mathcal S_k^*}$, every neighborhood of $X$ would meet $\mathcal S_k^*$, including $\PB_{\rho_X}(X)$. The displayed identity rules this out. Hence $X\notin\overline{\mathcal S_k^*}$. The argument uses the fixed-index neighborhood from Lemma \ref{lemma:local-cylindrical-neighborhoods}; no closedness statement for quantitative strata enters.
\end{proof}

\subsection{Reifenberg Property of the Whole Singular Set}\label{subsection:reifenberg-singular-set}

Near any singular point, the full singular set inherits a Reifenberg property from the cylindrical tangent flow.

\begin{lem}\label{lemma:reifenberg-singular-set} Assume the stratum purity (Hypothesis \ref{hypothesis:stratum-purity}).
Let $X \in \mathcal{S}_\ell^*$. Then for every $\varepsilon > 0$, there exists $r_X > 0$ such that for every $Y \in S \cap \PB_{r_X}(X)$, writing $Y = (y_Y, t_Y)$, and every $0 < \rho < r_X$, the fixed axis $V_Y$ of the unique cylindrical tangent flow at $Y$ satisfies
\begin{equation}\label{equation:reifenberg-whole-set}
S \cap \PB_\rho(Y) \subset \bigl\{ Z \in \PB_\rho(Y) : \mathrm{dist}_P(Z, V_Y) \leq \varepsilon \rho \bigr\}.
\end{equation}
Each $V_Y$ is an $\ell$-dimensional affine subspace of $\mathbb R^{n+1}\times\{t_Y\}$ and is independent of $\rho$. \end{lem}

\begin{rem}\label{remark:reifenberg-restated}
In other words, the conclusion of Lemma \ref{lemma:reifenberg-singular-set} says that $S$ satisfies the one-sided strong parabolic $\ell$-dimensional Reifenberg vanishing condition near $X$, in the sense of Definition \ref{definition:reifenberg-vanishing}.
\end{rem}

\begin{proof}[Proof of Lemma \ref{lemma:reifenberg-singular-set}]
Fix $X\in\mathcal S_\ell^*$ and $\varepsilon>0$. Lemma \ref{lemma:local-cylindrical-neighborhoods}(ii) first supplies $R_X>0$ such that
\begin{equation*}
A_X:=S\cap\PB_{R_X}(X)\subset\mathcal S_\ell^*.
\end{equation*}
Colding--Minicozzi's Proposition 4.3 \cite{Colding2016}, together with its proof, supplies a cylindrical accuracy $\eta=\eta(\varepsilon,n)>0$ for which uniform $(\ell,\eta)$-cylindricality gives the half-Reifenberg estimate with error $\varepsilon$. Lemma \ref{lemma:uniform-reference-scale}, applied with this $\eta$, gives a common time-scale at which every point of $\mathcal S_\ell^*$ has that accuracy. Consequently, Proposition 4.3 applies to $A_X$ and supplies a radius $\rho_\varepsilon>0$ such that, for every $Y\in A_X$ and every $0<\rho<\rho_\varepsilon$, its proof yields
\begin{equation*}
A_X\cap\PB_\rho(Y)\subset\bigl\{Z\in\PB_\rho(Y):\dist_P(Z,V_Y)\leq\varepsilon\rho\bigr\},
\end{equation*}
where $V_Y$ is the fixed axis of the unique cylindrical tangent flow at $Y$. Now choose
\begin{equation*}
0<r_X<\min\{R_X/2,\rho_\varepsilon\}.
\end{equation*}
If $Y\in S\cap\PB_{r_X}(X)$ and $0<\rho<r_X$, then every $Z\in\PB_\rho(Y)$ satisfies
\begin{equation*}
\dist_P(Z,X)\leq\dist_P(Z,Y)+\dist_P(Y,X)<\rho+r_X<2r_X<R_X.
\end{equation*}
Thus $\PB_\rho(Y)\subset\PB_{R_X}(X)$ and hence $S\cap\PB_\rho(Y)=A_X\cap\PB_\rho(Y)$. The preceding CM estimate therefore includes the full set $S\cap\PB_\rho(Y)$, which proves \eqref{equation:reifenberg-whole-set}. The axis $V_Y$ lies in $\mathbb R^{n+1}\times\{t_Y\}$ and is independent of $\rho$. The proposition also yields a vanishing modulus and $f$-regularity of the axis distribution; only the fixed-axis inclusion is needed here.
\end{proof}
\subsection{Dimension Obstruction}\label{subsection:dimension-obstruction}

A dimensional incompatibility prevents higher strata from accumulating at lower-dimensional points.

\begin{rem}\label{remark:ahlfors-regularity}
The countable Lipschitz decomposition of Lemma \ref{lemma:stratum-regularity} yields $\dim_P(\mathcal S_k^*)\leq k$. For the top stratum, Colding--Minicozzi additionally prove finite $\mathcal H^k_P$-measure and a finite Lipschitz decomposition; for a lower stratum, the countable decomposition alone yields no uniform local Ahlfors upper bound. A matching lower bound can fail: at a space-time isolated non-degenerate neckpinch, the stratum $\mathcal S_1^*$ near the point is a single space-time point, of $1$-dimensional measure zero. Hence an estimate $\Haus^k_P(\mathcal{S}_k^* \cap \PB_r(X)) \ge c_k r^k$ is false in general.
\end{rem}

\begin{lem}\label{lemma:dimension-obstruction}
Let $\ell < k$. For every $X \in \mathcal{S}_\ell^*$, there exists $r_X > 0$ such that
\begin{equation}\label{equation:dimension-obstruction}
\mathcal{S}_k^* \cap \PB_{r_X}(X) = \emptyset.
\end{equation}
\end{lem}

\begin{proof}
Suppose, contrary to the assertion, that no such radius exists. For every integer $i\geq1$, the ball $\PB_{1/i}(X)$ must then meet $\mathcal S_k^*$. Choose $Y_i\in\mathcal S_k^*\cap\PB_{1/i}(X)$. By construction, we have $Y_i\to X$ in the parabolic metric, and every $Y_i$ has Gaussian density $\Theta_k$.

Upper semicontinuity at $X$ yields
\begin{equation*}
\Theta(X)\geq\limsup_{i\to\infty}\Theta(Y_i).
\end{equation*}
The left-hand side is $\Theta_\ell$ because $X\in\mathcal S_\ell^*$, while the right-hand side is $\Theta_k$ because the sequence is constantly equal to $\Theta_k$. Hence
\begin{equation*}
\Theta_\ell\geq\Theta_k.
\end{equation*}
On the other hand, the index satisfies $\ell<k$ and Lemma \ref{lemma:stratification-gaussian-equivalence} yields the strict inequality $\Theta_\ell<\Theta_k$. These two inequalities cannot both hold. Therefore some $i$ must satisfy $\mathcal S_k^*\cap\PB_{1/i}(X)=\emptyset$, and we may take $r_X=1/i$.
\end{proof}

\begin{rem}\label{remark:dimension-obstruction-role}
The dimension obstruction excludes the accumulation of higher-dimensional strata at lower-dimensional points. In the other direction, the upper semi-continuity of the density only yields $\Theta(X) \geq \limsup \Theta(X_m)$, hence it does not exclude the accumulation of lower strata at higher-dimensional points either; that direction is handled by the stratum purity of Hypothesis \ref{hypothesis:stratum-purity}. The two mechanisms are complementary.
\end{rem}

\subsection{Quantitative Consequences}\label{subsection:quantitative-consequences}

The volume estimate has the following quantitative consequences, which are used in the examples and in the discussion of effective bounds.

\begin{corr}\label{corollary:minkowski-bound}
Let $\mathcal M$ be a Brakke flow with entropy at most $\Lambda$ and with locally bounded mass: on every bounded spatial domain and compact time interval, its mass measures have a finite uniform bound. Fix $j\in\{0,\dots,n-1\}$. For every $\eta>0$ and every bounded set $K\subset\PB_{r_0}(0)$, the upper parabolic Minkowski dimension of $\mathcal S^j_\eta(\mathcal M)\cap K$ is at most $j$. More precisely, for every $\varepsilon>0$ there is $C=C(n,\Lambda,\eta,\varepsilon,r_0,K,\mathcal M)$ with the following property. For every $0<r<r_0$, the tube volume satisfies
\begin{equation}\label{equation:minkowski-bound}
\Vol\left(\PB_r(\mathcal S^j_\eta\cap K)\right)
\leq C r^{n+3-j-\varepsilon}.
\end{equation}
\end{corr}

\begin{proof}
Put $A=\mathcal S^j_\eta\cap K$. Since $r<r_0$, we have $\PB_r(A)\subset\PB_{r_0}(K)$. The closure of $\PB_{r_0}(K)$ is compact. Covering it by the open balls $\PB_{r_0}(Z)$ centered at its points and a finite subcover provides centers $Z_1,\dots,Z_Q$ such that
\begin{equation}\label{equation:fixed-scale-tube-cover}
\PB_r(A)\subset\PB_{r_0}(K)\subset\bigcup_{q=1}^Q\PB_{r_0}(Z_q).
\end{equation}
For each $q$, the local mass hypothesis supplies $\Lambda_q<\infty$ such that, after translating $Z_q$ to the origin, the restricted flow belongs to $\mathcal B^n_{\Lambda_q}(B_{2r_0}(0)\times(-4r_0^2,4r_0^2))$. Theorem \ref{theorem:volume-estimate} applies at the unchanged reference scale $r_0$ and yields a constant $C_q$. Definition \ref{definition:quantitative-strata} also yields $\mathcal S^j_\eta\subset\mathcal S^j_{\eta,r}$. Summing over $q$ in \eqref{equation:fixed-scale-tube-cover} therefore yields
\begin{equation*}
\Vol(\PB_r(A))
\le\sum_{q=1}^Q\Vol\bigl(\PB_r(\mathcal S^j_{\eta,r})\cap\PB_{r_0}(Z_q)\bigr)
\le C_{\star}r^{n+3-j-\varepsilon},
\qquad C_{\star}:=\sum_{q=1}^Q C_q.
\end{equation*}
This proves \eqref{equation:minkowski-bound} for the full tube of $A$. The finite cover keeps the upper scale in the definition of the quantitative strata fixed at $r_0$ throughout the argument.

Next, let $N(r)$ be the minimal number of parabolic balls of radius $r$ needed to cover $A$. If $A=\varnothing$, then $N(r)=0$ and the dimension assertion is immediate; assume therefore that $A\ne\varnothing$. Every $r/2$-separated subset of $A$ is finite: its balls of radius $r/4$ are pairwise disjoint, have the same positive volume, and are contained in the bounded set $\PB_r(A)$, whose volume is finite. A maximal $r/2$-separated subset exists by Zorn's lemma and is therefore a finite set $\{X_i\}_{i=1}^{M(r)}\subset A$; here $M(r)$ counts the separated points, whereas $N(r)$ is the minimal covering number. Maximality means that every point of $A$ lies within $r/2$ of some $X_i$. Hence the balls $\PB_{r/2}(X_i)$, and therefore also the balls $\PB_r(X_i)$, cover $A$. Minimality of $N(r)$ yields
\begin{equation}\label{equation:covering-separated-comparison}
N(r)\leq M(r).
\end{equation}

The balls $\PB_{r/4}(X_i)$ are pairwise disjoint: if one such pair intersected, the triangle inequality would yield $\dist_P(X_i,X_j)<r/2$, contradicting the separation assumption. Each small ball is contained in $\PB_r(A)$ because $X_i\in A$ and $r/4<r$. Since a parabolic ball of radius $r/4$ has volume $c_n(r/4)^{n+3}$, disjointness yields
\begin{equation*}
M(r)c_n(r/4)^{n+3}
=\sum_{i=1}^{M(r)}\Vol(\PB_{r/4}(X_i))
\leq\Vol(\PB_r(A))
\leq C_{\star}r^{n+3-j-\varepsilon}.
\end{equation*}
Dividing by $c_n(r/4)^{n+3}$ and using \eqref{equation:covering-separated-comparison} yields
\begin{equation}\label{equation:minkowski-covering-number}
N(r)\leq M(r)\leq C'r^{-j-\varepsilon},
\end{equation}
where $C'$ depends on the same data. Taking logarithms and dividing by $\log(1/r)>0$ for small $r$ yields
\begin{equation*}
\limsup_{r\to0^+}\frac{\log N(r)}{\log(1/r)}\leq j+\varepsilon.
\end{equation*}
Finally, let $\varepsilon\to0^+$ to obtain the asserted upper Minkowski-dimension bound.
\end{proof}

\section{Proof of Theorem \ref{theorem:main-finiteness}}\label{section:main-proof}

Throughout this section, we assume stratum purity and component openness (Hypotheses \ref{hypothesis:stratum-purity} and \ref{hypothesis:component-structure}). Upper semicontinuity of the Gaussian density excludes higher indices near a point of $\mathcal S_k^*$, while stratum purity excludes lower indices. Each exact stratum is therefore clopen in $S$ and compact. Hypothesis \ref{hyp:H2} makes its components relatively open; the open-component lemma therefore gives finiteness within each stratum. Aggregation over the finitely many strata proves the main theorem. The componentwise path property enters only in the time-slice results.

\subsection{Strategy of the Proof}\label{subsection:proof-strategy}
Under Hypothesis \ref{hyp:H1}, upper semicontinuity of the density and the finite stratification make each stratum open and closed in $S$. Connectivity therefore confines a component to one stratum. Hypothesis \ref{hyp:H2}, compactness and the open-component argument then yield finiteness within each stratum, and summing over the finitely many indices proves the theorem.

\subsection{Closedness of the Strata and Stratum Confinement}\label{subsection:stratum-confinement}

Closedness of the strata is the topological input for the confinement of connected components.

\begin{thm}\label{theorem:strata-closed} Assume the stratum purity (Hypothesis \ref{hypothesis:stratum-purity}). 
For every $k \in \{0, 1, \dots, n-1\}$, the stratum $\mathcal{S}_k^*$ is a closed subset of $S$.
\end{thm}

\begin{proof}
For each $X\in\mathcal S_k^*$, Lemma \ref{lemma:local-cylindrical-neighborhoods} supplies $\rho_X>0$ such that
\begin{equation}\label{equation:stratum-local-openness}
S\cap\PB_{\rho_X}(X)\subset\mathcal S_k^*.
\end{equation}
Thus $U_X:=S\cap\PB_{\rho_X}(X)$ is an open neighborhood of $X$ in the relative topology of $S$ and is entirely contained in $\mathcal S_k^*$. Consequently, we obtain
\begin{equation*}
\mathcal S_k^*=\bigcup_{X\in\mathcal S_k^*}U_X
\end{equation*}
is open in $S$. The equality holds because every $U_X$ is contained in $\mathcal S_k^*$, while each $X\in\mathcal S_k^*$ belongs to its own $U_X$.

It remains to prove closedness. The disjoint stratification yields
\begin{equation}\label{equation:stratum-finite-complement}
S\setminus\mathcal S_k^*=\bigcup_{m\ne k}\mathcal S_m^*.
\end{equation}
The preceding argument did not use any special property of the index $k$; hence every $\mathcal S_m^*$ on the right-hand side is open in $S$. There are only finitely many indices $m\in\{0,\dots,n-1\}$, and a finite union of open sets is open. Hence $S\setminus\mathcal S_k^*$ is open in $S$, which is equivalent to $\mathcal S_k^*$ being closed in $S$. Thus each stratum is simultaneously open and closed in the relative topology of $S$.
\end{proof}

\begin{corr}\label{corollary:strata-clopen} Assume the stratum purity (Hypothesis \ref{hypothesis:stratum-purity}). 
For every $k \in \{0, 1, \dots, n-1\}$, the sets $\mathcal{S}_k$ and $\mathcal{S}_k^*$ are both open and closed in $S$.
\end{corr}

\begin{proof}
Throughout this argument, we use the convention $\Theta_n=+\infty$ and therefore the following argument also includes $k=n-1$. For $k<n-1$, there is no density value strictly between $\Theta_k$ and $\Theta_{k+1}$; for $k=n-1$, the convention makes the strict condition vacuous. Lemma \ref{lemma:stratification-gaussian-equivalence}(ii) therefore yields the following identity for every $k$:
\begin{equation}\label{equation:sk-sublevel}
\mathcal S_k=\{X\in S:\Theta(X)\leq\Theta_k\}
=\{X\in S:\Theta(X)<\Theta_{k+1}\}.
\end{equation}
Upper semicontinuity says precisely that a strict sublevel set $\{\Theta<a\}$ is open: if $\Theta(X)<a$, the defining inequality $\limsup_{Y\to X}\Theta(Y)\leq\Theta(X)$ prevents points sufficiently close to $X$ from having density at least $a$. Hence \eqref{equation:sk-sublevel} shows that $\mathcal S_k$ is open in $S$.

For closedness, write
\begin{equation*}
\mathcal S_k=\bigcup_{j=0}^k\mathcal S_j^*.
\end{equation*}
Theorem \ref{theorem:strata-closed} shows that every set in this finite union is closed in $S$; hence $\mathcal S_k$ is closed in $S$. Thus $\mathcal S_k$ is clopen.

Finally, with $\mathcal S_{-1}=\emptyset$, we have
\begin{equation*}
\mathcal S_k^*=\mathcal S_k\setminus\mathcal S_{k-1}
=\mathcal S_k\cap(S\setminus\mathcal S_{k-1}).
\end{equation*}
Because $\mathcal S_{k-1}$ is clopen, its complement is clopen. The intersection of the two clopen sets on the right-hand side is therefore clopen, proving the assertion for $\mathcal S_k^*$. The boundary cases require no separate argument: $\mathcal S_0^*=\mathcal S_0$, and the convention $\Theta_n=+\infty$ handles $\mathcal S_{n-1}=S$.
\end{proof}

\begin{thm}\label{theorem:stratum-confinement} Assume the stratum purity (Hypothesis \ref{hypothesis:stratum-purity}). 
Every connected component $C$ of $S$ is contained in a single stratum $\mathcal{S}_k^*$ for some $k \in \{0, 1, \dots, n-1\}$. Consequently, the connected components of $S$ are exactly the connected components of the strata $\mathcal{S}_k^*$.
\end{thm}

\begin{proof}
Let $C$ be a connected component of $S$. Since $S=\bigcup_{j=0}^{n-1}\mathcal S_j$ and $\mathcal S_{n-1}=S$, there is a smallest integer $k_{\min}$ such that $C\cap\mathcal S_{k_{\min}}\neq\emptyset$. By Corollary \ref{corollary:strata-clopen}, the stratum $\mathcal S_{k_{\min}}$ is clopen in $S$. Intersecting with $C$ preserves both properties in the subspace topology; hence $C\cap\mathcal S_{k_{\min}}$ is a nonempty clopen subset of the connected space $C$. The only such subset is $C$ itself. Hence
\begin{equation*}
C=C\cap\mathcal S_{k_{\min}},
\qquad\text{or equivalently}\qquad C\subset\mathcal S_{k_{\min}}.
\end{equation*}
If $k_{\min}>0$, minimality yields $C\cap\mathcal S_{k_{\min}-1}=\emptyset$; if $k_{\min}=0$, the same statement holds with $\mathcal S_{-1}=\emptyset$. Therefore
\begin{equation*}
C\subset\mathcal S_{k_{\min}}\setminus\mathcal S_{k_{\min}-1}
=\mathcal S_{k_{\min}}^*.
\end{equation*}
This proves that no connected component can meet two different strata.

We next identify the components of $S$ with those of the individual strata. If $C$ is a component of $S$ and $C\subset\mathcal S_k^*$, consider any connected set $E\subset\mathcal S_k^*$ containing $C$. Then $E$ is also connected in $S$; hence maximality of $C$ in $S$ forces $E=C$. Thus $C$ is a connected component of $\mathcal S_k^*$.

Conversely, let $D$ be a connected component of $\mathcal S_k^*$. Since $D$ is connected in $S$, it is contained in a connected component $C$ of $S$. By the first paragraph, the component satisfies $C\subset\mathcal S_\ell^*$ for some $\ell$. The inclusion $D\subset C$ yields $D\subset\mathcal S_\ell^*$ as well as $D\subset\mathcal S_k^*$; disjointness of the strata and nonemptiness of $D$ imply $\ell=k$. Hence $C$ is a connected subset of $\mathcal S_k^*$ containing $D$, and maximality of $D$ in that stratum yields $C=D$. This proves the second assertion, including the fact that every component of a stratum occurs as a component of $S$.
\end{proof}

\begin{corr}\label{corollary:constant-theta-on-component} Assume the stratum purity (Hypothesis \ref{hypothesis:stratum-purity}). 
If $C \subset S$ is a connected component, then the Gaussian density is constant on $C$: there exists $k$ such that $\Theta(x) = \Theta_k$ for every $x \in C$.
\end{corr}

\begin{proof}
By Theorem \ref{theorem:stratum-confinement}, there is a unique $k$ such that $C\subset\mathcal S_k^*$. The index is unique because the strata are pairwise disjoint. For every $X\in C$, the inclusion $X\in\mathcal S_k^*$ means that the tangent flow at $X$ is the multiplicity-one shrinking cylinder $\mathbb R^k\times S^{n-k}$. Lemma \ref{lemma:stratification-gaussian-equivalence}(iii) assigns to precisely this tangent-flow type the density value $\Theta_k$. Hence $\Theta(X)=\Theta_k$ for every $X\in C$, which is the asserted constancy.
\end{proof}

\begin{rem}\label{remark:confinement-mechanism}
The confinement rests on two inputs: the discreteness and strict monotonicity of the density values (Lemma \ref{lemma:stratification-gaussian-equivalence}), which makes $\mathcal{S}_k$ a strict sublevel set, and the closedness of the strata (Theorem \ref{theorem:strata-closed}), which comes from the fixed-index neighborhood in Lemma \ref{lemma:local-cylindrical-neighborhoods}(ii), independently of the cylindrical approximation in part (i). The cylindrical structure theorem of Colding and Minicozzi \cite[Theorem 4.6]{Colding2016} provides the $k$-rectifiability behind the stratum regularity of Section \ref{section:stratum-properties}.
\end{rem}

\subsection{Openness of Components and Componentwise Paths}

Path connectivity requires explicit paths between points. In the parabolic metric, which encodes the anisotropic scaling of mean curvature flow, such paths reflect the local geometry of the singular set and are used to control the time coordinate along a connected component. Component openness in Hypothesis \ref{hypothesis:component-structure} is independent of the existence of paths. The additional parabolic H\"older path condition is stated separately in the componentwise time-slice results below. This subsection records the component-level statement and the regularity inherited from the hosting stratum.

We next adapt the stratum-level regularity of Lemma \ref{lemma:stratum-regularity} to individual connected components, with emphasis on the time coordinate and the Reifenberg approximation.

\begin{lem}\label{lemma:component-regularity-adaptation} Assume the stratum purity (Hypothesis \ref{hypothesis:stratum-purity}). 
Let \( C \) be a connected component of the space-time singular set \( S \), and let \( \mathcal{S}_k^* \) denote the stratum containing \( C \) as guaranteed by Theorem \ref{theorem:stratum-confinement}. For any \( (x,t) \in C \), there exists a radius \( r_0 > 0 \), depending on the fixed flow and the base point \( (x,t) \), such that \( C \cap \PB_{r_0}(x,t) \) satisfies two regularity conditions:
\begin{itemize}
 \item[(i)] The time coordinate \( t': \mathcal{S}_k^* \cap \PB_{r_0}(x,t) \to \mathbb{R} \), defined by \( t'(y,s)=s \), satisfies the 2-H\"{o}lder condition \( |t'(p) - t'(q)| \leq |y_1 - y_2|^2 \) for all \( p = (y_1,s_1) \) and \( q = (y_2,s_2) \in \mathcal{S}_k^* \cap \PB_{r_0}(x,t) \); in particular, the time coordinate is locally a $2$-H\"{o}lder function of the spatial coordinates on \( C \);

  \item[(ii)] There exists a $k$-dimensional affine plane \( V_{x,t} \subset \mathbb{R}^{n+1} \times \{t\} \), namely the axis of the tangent cylinder at \( (x,t) \), such that \( C \cap \PB_{r_0}(x,t) \subset \mathcal{P}T_{\epsilon r_0}(V_{x,t}) \) with \( \epsilon = 1/2 \), where \( \mathcal{P}T_{\delta}(V) \) denotes the $\delta$-parabolic tubular neighborhood of \( V \) as defined in Definition \ref{definition:reifenberg-vanishing}.
\end{itemize}
\end{lem}

\begin{proof}
By Theorem \ref{theorem:stratum-confinement}, the connected component \( C \) satisfies the inclusion relation
\begin{equation}\label{equation:component-inclusion-stratum}
C \subset \mathcal{S}_k^*
\end{equation}
for some fixed index \( k \in \{0,1,\dots,n-1\} \). Fix \( X = (x,t) \in C \). Both conditions are derived from the Reifenberg property of the full singular set near \( X \), established in Lemma \ref{lemma:reifenberg-singular-set}. That lemma, applied with \( \ell = k \), provides a radius \( r_X > 0 \) such that, for every \( \varepsilon > 0 \) (after shrinking \( r_X \)), every center \( Y \in S \cap \PB_{r_X}(X) \), and every \( 0 < \rho < r_X \), the fixed cylindrical axis \( V_Y \) lies in the time-slice through \( Y \) and satisfies
\begin{equation}\label{equation:adaptation-reifenberg}
S \cap \PB_\rho(Y) \subset \bigl\{ Z \in \PB_\rho(Y) : \mathrm{dist}_P(Z, V_Y) \leq \varepsilon \rho \bigr\}.
\end{equation}
For the center \( Y = X \) itself, the plane in \eqref{equation:adaptation-reifenberg} is the fixed axis \( V_X \) of the tangent cylinder at \( X \), which lies in \( \mathbb{R}^{n+1} \times \{t\} \). Shrinking \( r_X \) once more if necessary, Lemma \ref{lemma:local-cylindrical-neighborhoods}(ii) yields \( S \cap \PB_{r_X}(X) \subset \mathcal{S}_k^* \), hence the estimate \eqref{equation:adaptation-reifenberg} concerns \( k \)-planes throughout \( \PB_{r_X}(X) \).

Next, we verify condition (ii) with \( \epsilon = 1/2 \). Apply Lemma \ref{lemma:reifenberg-singular-set} with \( \varepsilon = 1/8 \), and define \( V_{x,t} := V_X \). Let \( 0 < r \leq r_X/2 \) and \( p \in C \cap \PB_r(X) \). If $p=X$ there is nothing to prove. Otherwise, applying \eqref{equation:adaptation-reifenberg} at the center \( Y = X \) with scale \( \rho = 2\,\mathrm{dist}_P(p,X)>0 \), which satisfies \( \rho < 2r \leq r_X \), yields
\begin{equation*}
\mathrm{dist}_P(p, V_{x,t}) \leq \varepsilon \rho = 2\varepsilon\,\mathrm{dist}_P(p,X) \leq 2\varepsilon r = \frac{r}{4}<\frac{r}{2},
\end{equation*}
and therefore \( C \cap \PB_r(X) \subset \mathcal{P}T_{r/2}(V_{x,t}) \).

We then verify condition (i). If $p=q$ the estimate is immediate; accordingly, assume $p\ne q$. Let \( 0 < r \leq r_X/8 \) and let \( p = (y_1,s_1) \) and \( q = (y_2,s_2) \) belong to \( S \cap \PB_r(X) \); by the preceding inclusion \( S \cap \PB_{r_X}(X) \subset \mathcal{S}_k^* \), these points lie in \( \mathcal{S}_k^* \). Set

\begin{equation*}
D := \mathrm{dist}_P(p,q) = \max\left\{|y_1-y_2|,\ |s_1-s_2|^{1/2}\right\},
\qquad
\rho := 2D.
\end{equation*}

Since \( p \in S \cap \PB_{r_X}(X) \) and \( \rho \leq 2 \cdot 2r \leq r_X/2<r_X \), estimate \eqref{equation:adaptation-reifenberg} applies at the center \( Y = p \) with scale \( \rho \), and \( q \in S \cap \PB_\rho(p) \). Because the plane \( V_p \) lies in the time-slice \( \mathbb{R}^{n+1} \times \{s_1\} \), every point of \( V_p \) has time coordinate \( s_1 \), hence
\begin{equation*}
|s_1 - s_2|^{1/2} \leq \mathrm{dist}_P(q, V_p) \leq \varepsilon \rho = \frac{D}{4}.
\end{equation*}
If \( D = |s_1-s_2|^{1/2} \), the preceding inequality yields $D\le D/4$, contradicting $D>0$. Therefore $D = |y_1-y_2|$, and then

\begin{equation*}
|t'(p) - t'(q)| = |s_1 - s_2| \leq \frac{D^2}{4} \leq |y_1 - y_2|^2.
\end{equation*}

This proves condition (i).

Finally, set \( r_0 := r_X/8 \). Then both (i) and (ii) hold for \( C \cap \PB_{r_0}(x,t) \), completing the proof.
\end{proof}

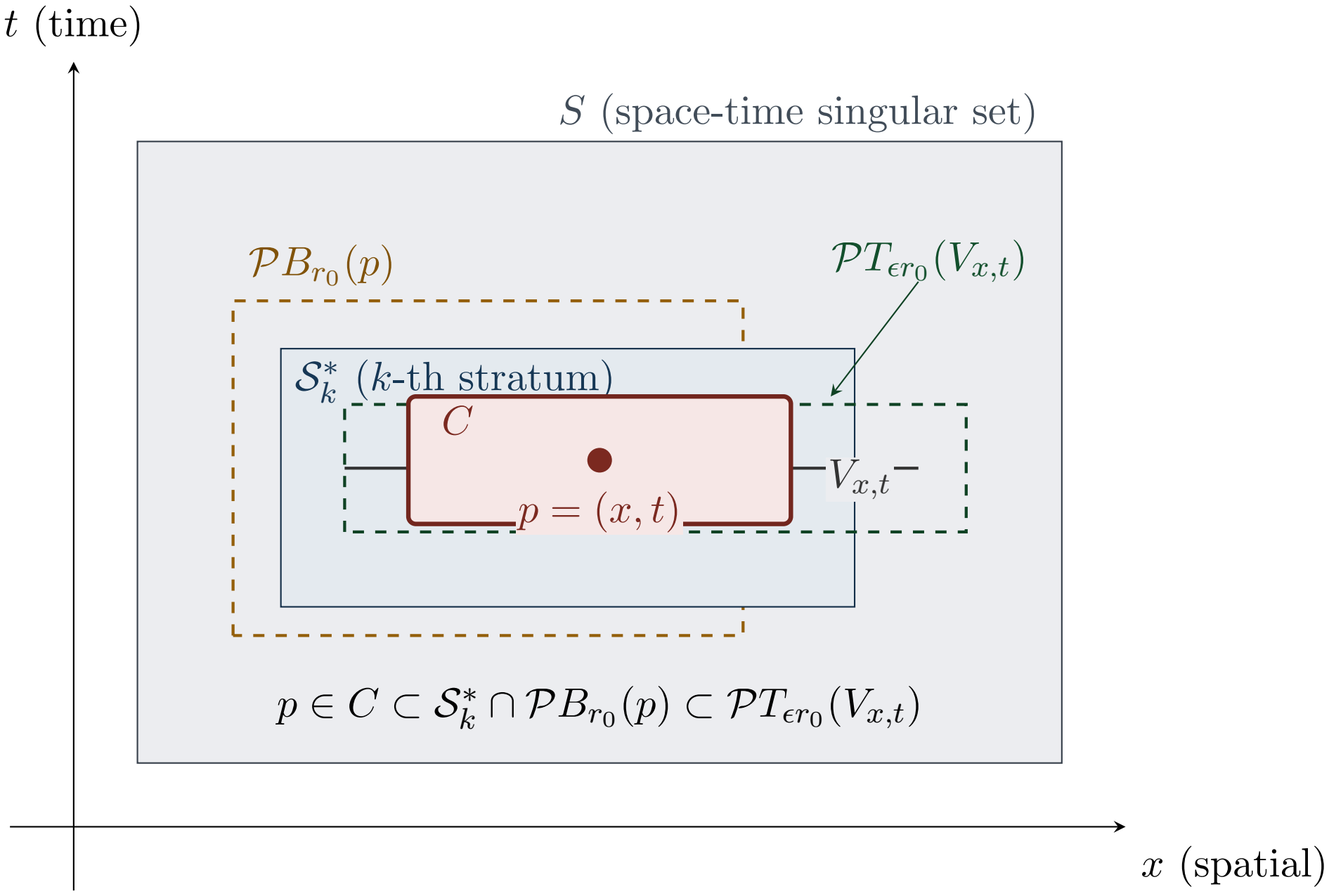
\begin{figure}[htbp]
\centering
\begin{tikzpicture}[scale=1.5, >=stealth]
  \draw[thin,->] (-0.4,0) -- (6.6,0) node[below right=1pt and 0pt, font=\small] {$x$ (spatial)};
  \draw[thin,->] (0,-0.4) -- (0,4.8) node[above, font=\small] {$t$ (time)};

  \fill[mygray!12, draw=mygray!60!black, thin] (0.4,0.4) rectangle (6.2,4.3);
  \node[mygray!70!black, font=\small, anchor=south east] at (6.15,4.25) {$S$ (space-time singular set)};

  \draw[myamber!80!black, thick, dashed] (1.0,1.2) rectangle (4.2,3.3);
  \node[myamber!70!black, font=\small, anchor=south west] at (1.0,3.3) {$\PB_{r_0}(p)$};

  \fill[myblue!12, draw=myblue!60!black, thin] (1.3,1.38) rectangle (4.9,3.0);
  \node[myblue!70!black, font=\small, anchor=north west, fill=myblue!12, inner sep=1pt] at (1.36,2.96) {$\mathcal{S}_k^*$ ($k$-th stratum)};

  \draw[mygreen!50!black, thick, dashed] (1.7,1.85) rectangle (5.6,2.65);
    \node[mygreen!60!black, font=\small, anchor=east] at (6.08,3.55) {$\mathcal{P}T_{\epsilon r_0}(V_{x,t})$};
  \draw[mygreen!50!black, thin, ->] (5.3,3.42) -- (4.75,2.7);

  \draw[black!80, thick] (1.7,2.25) -- (5.3,2.25);

  \draw[myred!65!black, very thick, rounded corners=2pt, fill=myred!12] (2.1,1.9) rectangle (4.5,2.7);
    \node[myred!70!black, font=\small, anchor=west, fill=myred!12, inner sep=1pt] at (2.28,2.55) {$C$};
  \node[black!80, font=\small, anchor=east, fill=mygray!12, inner sep=0.5pt] at (5.15,2.18) {$V_{x,t}$};

  \fill[myred!70!black] (3.3,2.3) circle (2.2pt);
  \node[myred!70!black, font=\small, anchor=north, fill=myred!12, inner sep=0.5pt] at (3.3,2.12) {$p=(x,t)$};

  \node[font=\small, anchor=north, fill=mygray!12, inner sep=0.5pt] at (3.3,0.9) {$p \in C \subset \mathcal{S}_k^* \cap \PB_{r_0}(p) \subset \mathcal{P}T_{\epsilon r_0}(V_{x,t})$};
\end{tikzpicture}
\caption{Local inclusions: singular point, connected component, parabolic ball, stratum, and parabolic tubular neighborhood of the Reifenberg $k$-plane (Lemma \ref{lemma:component-regularity-adaptation}).}
\label{fig:local-singular-inclusions}
\end{figure}

\begin{prop}\label{proposition:component-local-path-connectivity}
Assume Hypotheses \ref{hyp:H1} and \ref{hyp:H2}. If $C$ is a connected component of $S$ contained in $\mathcal S_k^*$, then $C$ is open in $S$.
\end{prop}
\begin{proof}
Theorem \ref{theorem:stratum-confinement} shows that $C$ is a connected component of $\mathcal S_k^*$. Hypothesis \ref{hyp:H2} makes $C$ open in $\mathcal S_k^*$. Corollary \ref{corollary:strata-clopen} shows that $\mathcal S_k^*$ is open in $S$, and therefore $C$ is open in $S$.
\end{proof}

\subsection{Finiteness of Connected Components for Each Stratum}\label{subsection:stratum-finiteness}

Finiteness is proved stratum by stratum, combining compactness with component openness.

\begin{prop}\label{proposition:stratum-finiteness} Assume the stratum purity and component openness of the strata (Hypotheses \ref{hypothesis:stratum-purity} and \ref{hypothesis:component-structure}). 
For every $k \in \{0, 1, \dots, n-1\}$, the stratum $\mathcal{S}_k^*$ has finitely many connected components.
\end{prop}

\begin{proof}
If $\mathcal S_k^*$ is empty, there is nothing to prove. Otherwise, Theorem \ref{theorem:strata-closed} and Proposition \ref{proposition:singular-set-compactness} make $\mathcal S_k^*$ compact, and Hypothesis \ref{hypothesis:component-structure} makes every component relatively open. Lemma \ref{lemma:topological-increasing-cover} therefore proves finiteness.
\end{proof}

\subsubsection{Lowest Stratum $\mathcal{S}_0^*$}\label{subsubsection:lowest-stratum}

For the lowest stratum, finiteness follows from the isolation of spherical singularities.

\begin{corr}\label{corollary:lowest-stratum-finiteness}
Under Hypothesis \ref{hyp:H1}, the lowest stratum $\mathcal S_0^*$ is a finite set of isolated spherical singularities.
\end{corr}
\begin{proof}
Corollary \ref{corollary:strata-clopen} shows that $\mathcal S_0^*$ is clopen in $S$. In particular it is closed in the compact space $S$ supplied by Proposition \ref{proposition:singular-set-compactness}, and therefore $\mathcal S_0^*$ is compact. This compactness uses H1; upper semicontinuity alone would not prevent points of $\mathcal S_0^*$ from accumulating at a higher-density stratum.

Next, let $X\in\mathcal S_0^*$. Lemma \ref{lemma:spherical-singularity-isolation} states that $X$ is isolated in the full space-time singular set $S$. Hence there is $\rho_X>0$ such that
\begin{equation*}
S\cap\PB_{\rho_X}(X)=\{X\}.
\end{equation*}
The set $U_X:=S\cap\PB_{\rho_X}(X)$ is open in $S$; hence $\{X\}=U_X\cap\mathcal S_0^*$ is an open singleton in $\mathcal S_0^*$. Thus the sets $\{X\}$, as $X$ ranges over $\mathcal S_0^*$, form an open cover of $\mathcal S_0^*$.

By compactness, finitely many of these singleton open sets still cover $\mathcal S_0^*$, say
\begin{equation*}
\mathcal S_0^*\subset\{X_1\}\cup\cdots\cup\{X_N\}.
\end{equation*}
Since every $X_i$ belongs to $\mathcal S_0^*$, the reverse inclusion is immediate. Therefore $\mathcal S_0^*=\{X_1,\dots,X_N\}$, possibly with repetitions removed from the list. This proves finiteness. Every point has index zero; hence its tangent flow is $\mathbb R^0\times S^n$; hence these are spherical singularities, each isolated in $S$.
\end{proof}

\begin{rem}\label{remark:lowest-stratum-countable}
Colding--Minicozzi prove countability and pointwise isolation of the spherical stratum in \cite[Lemma 4.2]{Colding2016}. Hypothesis \ref{hyp:H1} supplies compactness of that stratum, and compactness together with pointwise isolation yields finiteness.
\end{rem}

\subsubsection{Top Stratum $\mathcal{S}_{n-1}^*$}\label{subsubsection:top-stratum}

The top stratum is the case in which compactness is available directly from the density.

\begin{corr}\label{corollary:top-stratum-finiteness} Assume that every connected component of the top stratum is relatively open in it (Hypothesis \ref{hypothesis:component-structure} for $\mathcal S_{n-1}^*$).
The top stratum $\mathcal{S}_{n-1}^*$ has finitely many connected components.
\end{corr}

\begin{proof}
The density characterization yields
\begin{equation*}
\mathcal S_{n-1}^*=\{X\in S:\Theta(X)\geq\Theta_{n-1}\}.
\end{equation*}
Indeed, the value $\Theta_{n-1}$ is the largest of the finitely many cylindrical density values. Upper semicontinuity makes this superlevel set closed in the compact space $S$, and hence compact. If it is empty, the assertion is immediate. Otherwise, Hypothesis \ref{hypothesis:component-structure} makes every component relatively open, and Lemma \ref{lemma:topological-increasing-cover} therefore proves finiteness. Only upper semicontinuity, compactness and component openness of the top stratum enter the argument.
\end{proof}

\begin{rem}\label{remark:top-stratum-alternative}
The intermediate strata require a different compactness input. For $0 < k < n-1$, the set $\mathcal{S}_k^*$ is not closed by upper semi-continuity alone; its compactness uses the stratum purity through Theorem \ref{theorem:strata-closed}. This explains why H1 is unnecessary for the top-stratum corollary but remains in the intermediate-stratum and global component statements.
\end{rem}

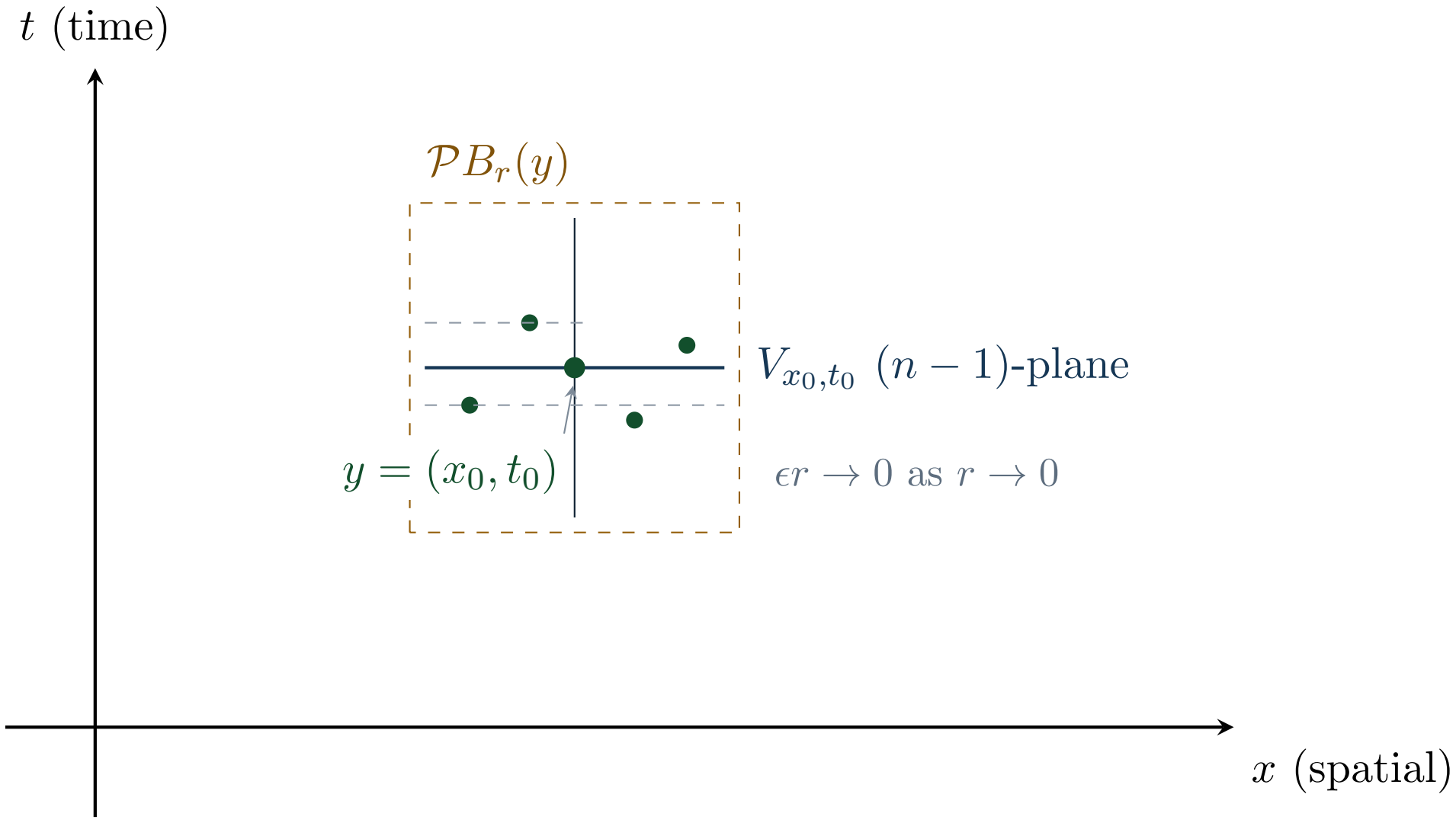
\begin{figure}[htbp]
\centering
\begin{tikzpicture}[scale=1.3, >=stealth]
  \draw[thick,->] (-0.6,0) -- (7.6,0) node[below right=1pt and 0pt, font=\small] {$x$ (spatial)};
  \draw[thick,->] (0,-0.6) -- (0,4.4) node[above, font=\small] {$t$ (time)};
  \def\x0{3.2} \def\t0{2.4}
  \draw[myamber!80!black, dashed] (\x0 - 1.1, \t0 - 1.1) rectangle (\x0 + 1.1, \t0 + 1.1);
  \node[myamber!70!black, font=\small, anchor=south west] at (\x0 - 1.1, \t0 + 1.1) {$\PB_r(y)$};
  \draw[myblue!70!black, thick] (\x0 - 1.0, \t0) -- (\x0 + 1.0, \t0);
  \node[myblue!70!black, font=\small, anchor=west] at (\x0 + 1.1, \t0) {$V_{x_0,t_0}$ ($n-1$)-plane};
  \draw[myblue!40!black, thin] (\x0, \t0 - 1.0) -- (\x0, \t0 + 1.0);
    \fill[mygreen!60!black] (\x0,\t0) circle (2pt);
  \node[mygreen!60!black, font=\small, anchor=north east, fill=white, inner sep=1.5pt] at (\x0-0.06, \t0-0.5) {$y=(x_0,t_0)$};
  \draw[mygray!80, thin, ->] (\x0-0.07, \t0-0.44) -- (\x0-0.01, \t0-0.12);
  \fill[mygreen!60!black] (\x0 - 0.7, \t0 - 0.25) circle (1.6pt);
  \fill[mygreen!60!black] (\x0 - 0.3, \t0 + 0.3) circle (1.6pt);
  \fill[mygreen!60!black] (\x0 + 0.4, \t0 - 0.35) circle (1.6pt);
  \fill[mygreen!60!black] (\x0 + 0.75, \t0 + 0.15) circle (1.6pt);
  \draw[mygray!70, dashed] (\x0 - 1.0, \t0 - 0.25) -- (\x0 + 1.0, \t0 - 0.25);
  \draw[mygray!70, dashed] (\x0 - 1.0, \t0 + 0.3) -- (\x0 + 0.1, \t0 + 0.3);
  \node[mygray, font=\footnotesize, anchor=west, fill=white, inner sep=1pt] at (\x0 + 1.3, \t0 - 0.7) {$\epsilon r \to 0$ as $r \to 0$};
\end{tikzpicture}
\caption{Reifenberg local approximation for the finite Lipschitz decomposition of truncated strata (Lemma \ref{lemma:stratum-regularity}).}
\label{fig:top-stratum-reifenberg}
\end{figure}

\begin{rem}\label{remark:top-stratum-figure}
The figure illustrates the local input behind the Lipschitz decomposition of Lemma \ref{lemma:stratum-regularity}: near $y$, the stratum is approximated by the Reifenberg plane $V_{x_0,t_0}$ with vanishing error, which yields the finite Lipschitz submanifold covering of each truncated set.
\end{rem}

\subsubsection{Intermediate Strata $\mathcal{S}_k^*$ ($0 < k < n-1$)}\label{subsubsection:intermediate-strata}

The intermediate strata require both the closedness argument and the isolation mechanism.

\begin{corr}\label{corollary:intermediate-stratum-finiteness} Assume the stratum purity and component openness of the strata (Hypotheses \ref{hypothesis:stratum-purity} and \ref{hypothesis:component-structure}). 
For every $k$ with $0 < k < n-1$, the stratum $\mathcal{S}_k^*$ has finitely many connected components.
\end{corr}

\begin{proof}
Fix any $k$ with $0<k<n-1$. The hypotheses of Proposition \ref{proposition:stratum-finiteness} are exactly \ref{hyp:H1} and \ref{hyp:H2}, both of which are assumed here. That proposition applies to every index in $\{0,\dots,n-1\}$ and therefore, in particular, to the chosen intermediate index $k$. It yields a finite list $C_{k,1},\dots,C_{k,N_k}$ of connected components such that
\begin{equation*}
\mathcal S_k^*=\bigsqcup_{i=1}^{N_k}C_{k,i},
\qquad N_k<\infty.
\end{equation*}
The required compactness comes from Theorem \ref{theorem:strata-closed}, and component openness comes from \ref{hyp:H2}. Since $k$ was arbitrary, the corollary follows for every intermediate stratum.
\end{proof}

\begin{rem}\label{remark:truncation-induction-viewpoint}
An alternative strategy for the intermediate strata proceeds by compact truncation and backward induction on $k$: the truncated sets $K_{k,\epsilon}$ of Lemma \ref{lemma:stratum-compactness} are compact and exhaust $\mathcal{S}_k^*$ as $\epsilon = 1/i \to 0$, and finiteness passes from $\mathcal{S}_{n-1}^*$ down to $\mathcal{S}_k^*$ provided that components cannot accumulate at higher or lower strata. The required exclusion of such accumulation is precisely the dimension obstruction (Lemma \ref{lemma:dimension-obstruction}) for lower strata and the higher-stratum separation (Lemma \ref{lemma:higher-stratum-separation}) for higher strata. The Blaschke selection theorem (Lemma \ref{lemma:blaschke-selection}) supplies the compactness input for Hausdorff limits of components in such arguments.
\end{rem}

\subsection{A Hausdorff-Limit Intersection Criterion}\label{subsection:blaschke-intersection}

Blaschke selection yields the following intersection criterion for accumulation arguments.

\begin{lem}\label{lemma:blaschke-intersect}
Let $\{D_j\}_{j \in \mathbb{N}}$ be a sequence of pairwise disjoint nonempty closed subsets of the compact singular set $S$, and let $A\subset S$ be closed. Suppose that
\begin{equation}\label{equation:blaschke-liminf-zero}
\liminf_{j\to\infty}\mathrm{dist}_P(D_j,A)=0.
\end{equation}
Then some subsequence of $\{D_j\}$ converges in the Hausdorff metric to a nonempty closed set $C_\infty \subset S$ satisfying $C_\infty\cap A\ne\emptyset$.
\end{lem}

\begin{proof}
By the definition of limit inferior, there is a subsequence $\{j_t\}$ with
\begin{equation}\label{equation:liminf-dist-zero}
\lim_{t \to \infty} \mathrm{dist}_P(D_{j_t}, A) = 0.
\end{equation}
After passing to a further subsequence, still indexed by $t$, we may assume that $\mathrm{dist}_P(D_{j_t}, A) < 1/t$. Both $D_{j_t}$ and $A$ are compact, hence we may choose $d_t \in D_{j_t}$ and $a_t \in A$ attaining this distance; in particular, we have $\mathrm{dist}_P(d_t, a_t) < 1/t$. Since $S$ is compact, a common subsequence yields $d_{t'} \to z$ and $a_{t'} \to z$ for some $z \in S$, and closedness of $A$ yields $z \in A$. By the Blaschke selection theorem (Lemma \ref{lemma:blaschke-selection}), a further subsequence of $\{D_{j_{t'}}\}$ converges in the Hausdorff metric to a nonempty closed set $C_\infty \subset S$. Since $d_{t'} \in D_{j_{t'}}$ and $d_{t'} \to z$, the definition of Hausdorff convergence and the closedness of $C_\infty$ force $z \in C_\infty$. Hence $z \in C_\infty \cap A$.
\end{proof}

\begin{rem}\label{remark:blaschke-intersect-role}
Under Hypothesis \ref{hyp:H1}, the premise of Lemma \ref{lemma:blaschke-intersect} with $A = \mathcal{S}_k^*$ and $D_j \subset \bigcup_{m > k} \mathcal{S}_m^*$ cannot occur. Indeed, Theorem \ref{theorem:strata-closed} makes $A$ and $B:=\bigcup_{m>k}\mathcal S_m^*$ disjoint compact subsets of $S$, and hence their parabolic distance is positive whenever both are nonempty. Consequently, it follows that $\liminf_j \mathrm{dist}_P(D_j,A)>0$ for every such family. The criterion itself is the standard compactness step in Hausdorff-limit arguments.
\end{rem}

\subsection{Aggregation to Prove the Main Result}\label{subsection:aggregation}
Combining the stratum-wise finiteness results, we prove Theorem \ref{theorem:main-finiteness}, thereby confirming Conjecture \ref{conjecture:colding-minicozzi-2016} under its standing hypotheses.

\begin{thmrestate}{theorem:main-finiteness}
Assume the stratum purity and component openness of the strata (Hypotheses \ref{hypothesis:stratum-purity} and \ref{hypothesis:component-structure}). For a mean curvature flow $M_t \subset \mathbb{R}^{n+1}$ that originates from a closed smooth embedded hypersurface and admits only cylindrical singularities, the space-time singular set $S$ of the flow $M_t$ has finitely many connected components.
\end{thmrestate}

\begin{proof}

\textit{Step 1: enumerate the components stratum by stratum.} By Definition \ref{definition:stratified-singular-set}, we have the decomposition
\begin{equation*}
S=\bigsqcup_{k=0}^{n-1}\mathcal S_k^*.
\end{equation*}
Proposition \ref{proposition:stratum-finiteness} applies under \ref{hyp:H1} and \ref{hyp:H2}; hence for each $k$ there is a finite integer $N_k\geq0$ and a decomposition
\begin{equation*}
\mathcal S_k^*=\bigsqcup_{i=1}^{N_k}C_{k,i},
\end{equation*}
where each $C_{k,i}$ is a connected component of $\mathcal S_k^*$. If a stratum is empty, we take $N_k=0$ and omit it from all subsequent sums.

\textit{Step 2: verify that this list is precisely the component decomposition of $S$.} Theorem \ref{theorem:stratum-confinement} states that the connected components of $S$ are exactly the connected components of the strata. Hence every $C_{k,i}$ in the list is a connected component of $S$, and every connected component of $S$ occurs as some $C_{k,i}$. There are no duplicates: if two listed sets were equal, their common stratum indices would coincide because the strata are disjoint, and within one stratum two distinct components are disjoint. Combining the displayed decompositions therefore yields
\begin{equation}\label{equation:global-component-list}
S=\bigsqcup_{k=0}^{n-1}\ \bigsqcup_{i=1}^{N_k}C_{k,i}.
\end{equation}
Step 2 identifies \eqref{equation:global-component-list} with the maximal-connected-set decomposition of $S$.

\textit{Step 3: count the finite list.} The number of sets in \eqref{equation:global-component-list} is
\begin{equation}\label{equation:total-components}
N=\sum_{k=0}^{n-1}N_k.
\end{equation}
There are $n$ indices $k$, and Proposition \ref{proposition:stratum-finiteness} yields $N_k<\infty$ for every one of them. Therefore $N$ is a finite sum of finite nonnegative integers, hence is finite. This completes the proof.
\end{proof}

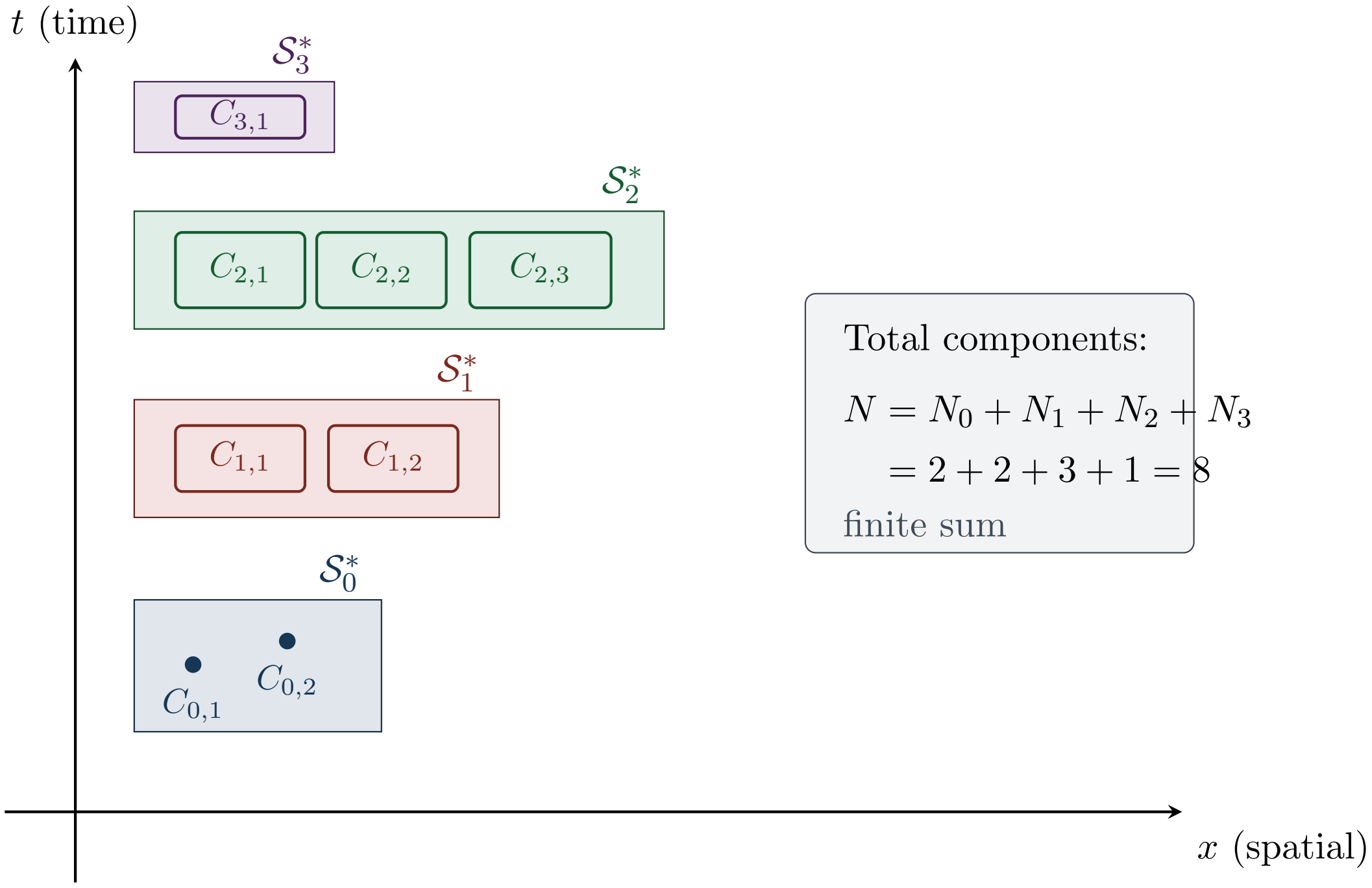
\begin{tikzpicture}[scale=1.2, >=stealth]
  \draw[thick,->] (-0.6,0) -- (9.4,0) node[below right=1pt and 0pt, font=\small] {$x$ (spatial)};
  \draw[thick,->] (0,-0.6) -- (0,6.4) node[above, font=\small] {$t$ (time)};

  \fill[myblue!14, draw=myblue!50!black, thin] (0.5,0.68) rectangle (2.6,1.8);
  \node[myblue!70!black, font=\small, anchor=south east] at (2.55,1.75) {$\mathcal{S}_0^*$};
  \fill[myblue!70!black] (1.0,1.25) circle (2pt) node[below=3pt, font=\footnotesize, text=myblue!70!black] {$C_{0,1}$};
  \fill[myblue!70!black] (1.8,1.45) circle (2pt) node[below=3pt, font=\footnotesize, text=myblue!70!black] {$C_{0,2}$};

  \fill[myred!14, draw=myred!50!black, thin] (0.5,2.5) rectangle (3.6,3.5);
  \node[myred!70!black, font=\small, anchor=south east] at (3.55,3.45) {$\mathcal{S}_1^*$};
  \draw[myred!70!black, thick, rounded corners=2pt] (0.85,2.72) rectangle (1.95,3.28);
  \node[myred!70!black, font=\footnotesize] at (1.4,3.0) {$C_{1,1}$};
  \draw[myred!70!black, thick, rounded corners=2pt] (2.15,2.72) rectangle (3.25,3.28);
  \node[myred!70!black, font=\footnotesize] at (2.7,3.0) {$C_{1,2}$};

  \fill[mygreen!14, draw=mygreen!50!black, thin] (0.5,4.1) rectangle (5.0,5.1);
  \node[mygreen!70!black, font=\small, anchor=south east] at (4.95,5.05) {$\mathcal{S}_2^*$};
  \draw[mygreen!70!black, thick, rounded corners=2pt] (0.85,4.28) rectangle (1.95,4.92);
  \node[mygreen!70!black, font=\footnotesize] at (1.4,4.6) {$C_{2,1}$};
  \draw[mygreen!70!black, thick, rounded corners=2pt] (2.05,4.28) rectangle (3.15,4.92);
  \node[mygreen!70!black, font=\footnotesize] at (2.6,4.6) {$C_{2,2}$};
  \draw[mygreen!70!black, thick, rounded corners=2pt] (3.35,4.28) rectangle (4.55,4.92);
  \node[mygreen!70!black, font=\footnotesize] at (3.95,4.6) {$C_{2,3}$};

  \fill[mypurple!14, draw=mypurple!50!black, thin] (0.5,5.6) rectangle (2.2,6.2);
  \node[mypurple!70!black, font=\small, anchor=south east] at (2.15,6.15) {$\mathcal{S}_3^*$};
  \draw[mypurple!70!black, thick, rounded corners=2pt] (0.85,5.72) rectangle (1.95,6.08);
  \node[mypurple!70!black, font=\footnotesize] at (1.4,5.9) {$C_{3,1}$};

  \draw[mygray!60!black, thin, rounded corners=3pt, fill=mygray!8] (6.2,2.2) rectangle (9.5,4.4);
  \node[font=\small, anchor=west] at (6.4,4.0) {Total components:};
  \node[font=\small, anchor=west] at (6.4,3.4) {$N = N_0 + N_1 + N_2 + N_3$};
  \node[font=\small, anchor=west] at (6.4,2.9) {$\phantom{N} = 2 + 2 + 3 + 1 = 8$};
  \node[font=\small, text=mygray!70!black, anchor=west] at (6.4,2.45) {finite sum};
\end{tikzpicture}
\vspace{6pt}

\begin{rem}\label{remark:aggregation-figure}
The figure illustrates the aggregation: the strata are pairwise disjoint (Definition \ref{definition:stratified-singular-set}), each has finitely many components (Proposition \ref{proposition:stratum-finiteness}), and the total number of components of $S$ is the finite sum $N = \sum_k N_k$ (Section \ref{subsection:aggregation}).
\end{rem}

\begin{rem}\label{remark:alternative-proofs}
The appendix contains three supplementary arguments: a minimal-index proof of stratum confinement, a compact-truncation induction for intermediate strata, and a Hausdorff-limit proof based on Blaschke selection. The latter two combine component openness with their respective separation mechanisms.
\end{rem}

\section{Uniform Reifenberg Structure of Singular Components}\label{section:uniform-component-structure}

Theorem \ref{theorem:uniform-component-structure} is proved here. The result turns the pointwise Reifenberg regularity of Section \ref{section:stratum-properties} into uniform estimates over each compact stratum and its finitely many connected components. The first two ingredients are positive separation and a uniform Reifenberg modulus on each stratum. A uniform local-connectivity modulus is then obtained under the additional assumption that the strata are locally connected.

\subsection{Separation of Strata and Components}

Uniformity begins with the positive separation of distinct strata and of distinct components within one stratum.

\begin{lem}\label{lemma:uniform-positive-separation} Assume the stratum purity and component openness of the strata (Hypotheses \ref{hypothesis:stratum-purity} and \ref{hypothesis:component-structure}). 
There exists $\epsilon_S>0$ such that
\begin{equation}\label{equation:positive-stratum-separation}
\mathrm{dist}_P(\mathcal{S}_k^*,\mathcal{S}_m^*)\ge\epsilon_S
\end{equation}
for every pair of distinct nonempty strata $\mathcal{S}_k^*$ and $\mathcal{S}_m^*$. Moreover, write
\begin{equation}\label{equation:component-list}
\mathcal{S}_k^*=\bigsqcup_{i=1}^{N_k}C_{k,i}
\end{equation}
for the decomposition into connected components, and define
\begin{equation}\label{equation:positive-component-separation}
d_k:=
\begin{cases}
\displaystyle\min_{1\le i<j\le N_k}\mathrm{dist}_P(C_{k,i},C_{k,j}), & N_k\ge2,\\
1, & N_k<2.
\end{cases}
\end{equation}
Then $d_k>0$ for every $k$.
\end{lem}

\begin{proof}
\textit{Step 1: separate distinct strata.} Theorem \ref{theorem:strata-closed} shows that each stratum is closed in $S$, and Proposition \ref{proposition:singular-set-compactness} makes $S$ compact. Hence every nonempty stratum is compact. If $\mathcal S_k^*$ and $\mathcal S_m^*$ are distinct and nonempty, consider the continuous function
\begin{equation*}
\mathcal S_k^*\times\mathcal S_m^*\ni(X,Y)\longmapsto\dist_P(X,Y).
\end{equation*}
Its domain is compact; hence the function attains a minimum at some pair $(X_0,Y_0)$. The two strata are disjoint, hence $X_0\ne Y_0$ and the minimum is strictly positive. If at least two nonempty strata exist, define $\epsilon_S$ to be the smallest of these finitely many pairwise minima; if there is only one nonempty stratum, or none, set $\epsilon_S=1$. This proves \eqref{equation:positive-stratum-separation}, including the vacuous cases.

\textit{Step 2: separate the components within one stratum.} Proposition \ref{proposition:stratum-finiteness} yields the finite decomposition \eqref{equation:component-list}. Each connected component $C_{k,i}$ is closed in $\mathcal S_k^*$: its closure is connected and therefore, by maximality, equals $C_{k,i}$. Since $\mathcal S_k^*$ is compact, every $C_{k,i}$ is compact.

For $i\ne j$, the components $C_{k,i}$ and $C_{k,j}$ are disjoint compact sets. The same minimum argument as in Step 1 therefore yields
\begin{equation*}
\dist_P(C_{k,i},C_{k,j})>0.
\end{equation*}
If the stratum has at least two components, define $d_k$ to be the minimum of these finitely many pairwise distances; if it has zero or one component, set $d_k=1$. Then \eqref{equation:positive-component-separation} holds by construction. This directly proves the uniform separation of distinct components within the $k$th stratum.
\end{proof}

\begin{rem}\label{remark:separation-quantitative-meaning}
The constants $\epsilon_S$ and $d_k$ are not controlled by $n$ and the entropy alone. They depend on the particular flow and reflect the absence of accumulation between distinct strata and between distinct components of the same stratum.
\end{rem}

\subsection{A Uniform Reifenberg Modulus}

The pointwise Reifenberg regularity of the strata becomes a uniform modulus on compact pieces.

\begin{lem}\label{lemma:uniform-reifenberg-modulus}
Assume Hypothesis \ref{hyp:H1} and let $A\subset\mathcal S_k^*$ be compact. Then there exist $r_A>0$ and a nondecreasing modulus $\delta_A(r)\to0$ such that, for every $X\in A$ and $0<r\leq r_A$, the unique cylindrical axis $V_X$ satisfies
\begin{equation}\label{equation:uniform-reifenberg-on-A}
A\cap\PB_r(X)\subset\mathcal PT_{\delta_A(r)r}(V_X).
\end{equation}
\end{lem}
\begin{proof}
For each integer $q\geq1$, Colding--Minicozzi's cylindrical Reifenberg theorem \cite[Proposition 4.3]{Colding2016} supplies a cylindrical accuracy $\eta_q>0$ such that a set on which the flow is uniformly $(k,\eta_q)$-cylindrical has Reifenberg error at most $1/q$. Lemma \ref{lemma:uniform-reference-scale} supplies $r_q>0$ such that the flow has that cylindrical accuracy at every point of $\mathcal S_k^*$ on the time-scale $r_q^2$. Applying Proposition 4.3 to $A$ and decreasing $r_q$ if necessary yield
\begin{equation}\label{equation:uniform-reifenberg-q}
A\cap\PB_r(X)\subset\mathcal PT_{r/q}(V_X)
\qquad
(X\in A,\ 0<r\leq r_q),
\end{equation}
where $V_X$ is the axis of the unique cylindrical tangent flow at $X$. Choose the $r_q$ strictly decreasing with $r_q\to0$, put $r_A=r_1$, and define $\delta_A(r)=1/q$ for $r_{q+1}<r\leq r_q$. Then $\delta_A$ is nondecreasing as a function of $r$ and tends to zero as $r\to0$. Equation \eqref{equation:uniform-reifenberg-q} yields \eqref{equation:uniform-reifenberg-on-A}. The $f$-regularity conclusion of Proposition 4.3 also controls the variation of $V_X$; uniqueness fixes one and the same axis at every scale.
\end{proof}

\begin{rem}\label{remark:why-compactness-is-needed}
The uniform cylindrical accuracy is supplied globally on each stratum by Lemma \ref{lemma:uniform-reference-scale}, whose proof uses compactness of $S$. Colding--Minicozzi's Proposition 4.3 then yields the fixed axis at each point and the vanishing modulus on $A$. Compactness of $A$ is additionally used when this estimate is combined with the component-separation and local-connectivity arguments.
\end{rem}

\subsection{Uniform Local Connectivity}

Local connectivity, like the Reifenberg modulus, admits a uniform version on compact spaces.

\begin{lem}\label{lemma:uniform-local-connectivity-modulus}
Let $X$ be a nonempty compact locally connected metric space. Then there exists a function $\omega:(0,\infty)\to(0,\infty)$ such that, for every $\rho>0$ and all $x,y\in X$ satisfying $d(x,y)<\omega(\rho)$, there is a connected subset $E\subset X$ with
\begin{equation}\label{equation:uniform-connectivity-estimate}
x,y\in E,\qquad \operatorname{diam}(E)<\rho.
\end{equation}
\end{lem}

\begin{proof}
The proof constructs the modulus explicitly from a Lebesgue number for a cover by small connected open sets.

\textit{Step 1: A cover by small connected sets.} Fix $\rho>0$. Local connectedness of $X$ means that every point has a basis of connected open neighborhoods. Consequently, for each $x\in X$, there exists a connected open set $U_x\subset X$ such that $x\in U_x$ and
\begin{equation}\label{equation:small-connected-neighborhood}
\operatorname{diam}(U_x)<\frac{\rho}{2}.
\end{equation}
The family
\begin{equation}\label{equation:connected-cover}
\mathcal U_\rho:=\{U_x\}_{x\in X}
\end{equation}
is an open cover of $X$. Compactness yields finitely many centers $x_1,\dots,x_m$ such that
\begin{equation}\label{equation:finite-connected-subcover}
X=\bigcup_{a=1}^m U_{x_a}.
\end{equation}

\textit{Step 2: A Lebesgue number for the cover.} We claim that there exists $\lambda(\rho)>0$ such that every subset $B\subset X$ with $\operatorname{diam}(B)<\lambda(\rho)$ is contained in some member of the finite subcover \eqref{equation:finite-connected-subcover}, and hence in a member of $\mathcal U_\rho$. Suppose not. Then for every integer $n\geq1$ there is a nonempty set $B_n\subset X$ such that
\begin{equation}\label{equation:lebesgue-counterexample}
\operatorname{diam}(B_n)<\frac1n,
\end{equation}
but $B_n$ is contained in no member of the finite subcover \eqref{equation:finite-connected-subcover}. Choose $x_n\in B_n$. Compactness yields a subsequence $x_{n_j}\to x_\infty\in X$. By \eqref{equation:finite-connected-subcover}, there is $a$ with $x_\infty\in U_{x_a}$. Since this set is open, choose $\delta>0$ such that $B_X(x_\infty,\delta)\subset U_{x_a}$. For all sufficiently large $j$, we obtain
\begin{equation*}
d(x_{n_j},x_\infty)<\frac{\delta}{2},
\qquad \operatorname{diam}(B_{n_j})<\frac{\delta}{2}.
\end{equation*}
For any $y\in B_{n_j}$, the triangle inequality then yields
\begin{equation*}
d(y,x_\infty)\leq d(y,x_{n_j})+d(x_{n_j},x_\infty)
\leq\operatorname{diam}(B_{n_j})+d(x_{n_j},x_\infty)<\delta.
\end{equation*}
Thus $B_{n_j}\subset B_X(x_\infty,\delta)\subset U_{x_a}$, contrary to the choice of $B_{n_j}$. This proves the existence of $\lambda(\rho)$.

\textit{Step 3: Definition of the modulus.} Set
\begin{equation}\label{equation:lebesgue-choice}
\omega(\rho)=\frac{\lambda(\rho)}{2}.
\end{equation}
If $x,y\in X$ satisfy $d(x,y)<\omega(\rho)$, then
\begin{equation}\label{equation:pair-diameter}
\operatorname{diam}(\{x,y\})=d(x,y)<\lambda(\rho).
\end{equation}
By Step 2, there is a selected center $z\in\{x_1,\dots,x_m\}$ such that
\begin{equation}\label{equation:common-cover-element}
\{x,y\}\subset U_z.
\end{equation}

\textit{Step 4: Connected set of small diameter.} Define $E=U_z$. Then $E$ is connected by the construction of the cover, and \eqref{equation:common-cover-element} yields $x,y\in E$. Finally, its diameter satisfies
\begin{equation}\label{equation:E-diameter}
\operatorname{diam}(E)=\operatorname{diam}(U_z)<\frac{\rho}{2}<\rho,
\end{equation}
where the first inequality is \eqref{equation:small-connected-neighborhood}. This proves \eqref{equation:uniform-connectivity-estimate}.

The dependence of $\omega$ on $\rho$ can be arranged to be monotone and bounded. First set $\omega_0(\sigma)=\min\{\omega(\sigma),1\}$; Step 4 still applies whenever $d(x,y)<\omega_0(\sigma)$. Then define
\begin{equation}\label{equation:monotone-modulus}
\widetilde\omega(\rho)=\sup_{0<\sigma\le\rho}\omega_0(\sigma).
\end{equation}
Since $0<\omega_0\leq1$, the supremum is positive and finite. It is nondecreasing in $\rho$. If $d(x,y)<\widetilde\omega(\rho)$, the definition of the supremum yields $\sigma\leq\rho$ with $d(x,y)<\omega_0(\sigma)$; Step 4 then yields a connected set of diameter less than $\sigma$, hence less than $\rho$.
\end{proof}

\begin{rem}\label{remark:modulus-can-be-monotone}
The nondecreasing representative constructed in \eqref{equation:monotone-modulus} takes values in $(0,1]$ and preserves the connected-neighborhood conclusion. Accordingly, we use the same symbol $\omega$ for this representative in the applications.
\end{rem}

\subsection{Proof of the Uniform Structure Theorem}

The three uniform ingredients are now assembled into the structure theorem.

\begin{thmrestate}{theorem:uniform-component-structure}
Assume the stratum purity and component openness of the strata (Hypotheses \ref{hypothesis:stratum-purity} and \ref{hypothesis:component-structure}). For each $k\in\{0,\dots,n-1\}$ there exist a radius $r_k>0$, a function $\delta_k(r)\to0$ as $r\to0^+$, and a constant $d_k>0$ with the following properties.
\begin{itemize}
  \item[(i)] If $C$ is a connected component of $S$ contained in $\mathcal{S}_k^*$, then for every $X\in C$ and every $0<r\le r_k$ there is a $k$-dimensional affine plane $V_X\subset\mathbb{R}^{n+1}\times\{t_X\}$ such that
  \begin{equation}
  C\cap\PB_r(X)\subset\mathcal{P}T_{\delta_k(r)r}(V_X).
  \end{equation}
  \item[(ii)] If $C$ and $C'$ are distinct connected components of $S$ contained in $\mathcal{S}_k^*$, then
  \begin{equation}
  \mathrm{dist}_P(C,C')\ge d_k.
  \end{equation}
  \item[(iii)] If, in addition, every stratum is locally connected, then there exists a function $\omega_k(\rho)>0$ for $\rho>0$ such that, whenever $x,y$ belong to the same connected component $C\subset\mathcal{S}_k^*$ and $\mathrm{dist}_P(x,y)<\omega_k(\rho)$, there is a connected set $E\subset C$ with
  \begin{equation}
  x,y\in E,\qquad \operatorname{diam}_P(E)<\rho.
  \end{equation}
\end{itemize}
\end{thmrestate}

\begin{proof}
Fix $k$. If $\mathcal S_k^*$ is empty, all three conclusions are vacuous; we may take $r_k=d_k=1$ and choose arbitrary positive moduli. We therefore assume that $\mathcal S_k^*$ is nonempty. Lemma \ref{lemma:uniform-positive-separation} shows that $\mathcal{S}_k^*$ is compact and satisfies
\begin{equation}\label{equation:stratum-positive-distance}
\mathrm{dist}_P(\mathcal{S}_k^*,S\setminus\mathcal{S}_k^*)\ge\epsilon_S>0.
\end{equation}
Apply Lemma \ref{lemma:uniform-reifenberg-modulus} to $A=\mathcal{S}_k^*$. This yields $r_k>0$, a function $\delta_k(r)\to0$, and, for each $X\in\mathcal{S}_k^*$, a $k$-plane $V_X$ such that
\begin{equation}\label{equation:stratum-uniform-reifenberg}
\mathcal{S}_k^*\cap\PB_r(X)\subset\mathcal{P}T_{\delta_k(r)r}(V_X),
\qquad 0<r\le r_k.
\end{equation}
Every connected component $C\subset S$ lying in $\mathcal{S}_k^*$ satisfies $C\cap\PB_r(X)\subset\mathcal{S}_k^*\cap\PB_r(X)$. Restricting \eqref{equation:stratum-uniform-reifenberg} to $C$ proves \eqref{equation:uniform-component-reifenberg}.

Part (ii) is exactly \eqref{equation:positive-component-separation} from Lemma \ref{lemma:uniform-positive-separation}. Finally, under the additional assumption in part (iii), the stratum $\mathcal{S}_k^*$ is locally connected. Applying Lemma \ref{lemma:uniform-local-connectivity-modulus} to the compact metric space $\mathcal{S}_k^*$ yields a function $\omega_k(\rho)>0$ such that any two points $x,y\in\mathcal{S}_k^*$ with $\mathrm{dist}_P(x,y)<\omega_k(\rho)$ lie in a connected subset $F\subset\mathcal{S}_k^*$ of parabolic diameter less than $\rho$. If $x$ and $y$ lie in the same component $C$, then $F$ intersects $C$; maximality of connected components yields $F\subset C$. Taking $E=F$ proves part (iii).
\end{proof}

\begin{rem}\label{remark:uniform-structure-and-stability}
The constants in Theorem \ref{theorem:uniform-component-structure} quantify separation for the fixed flow and, under the additional assumption in part (iii), local connectivity. They are independent of the individual component within a given stratum.
\end{rem}

\begin{rem}\label{remark:uniform-structure-nonquantitative}
The constants $r_k$ and $d_k$ and, when part (iii) applies, the modulus $\omega_k$ depend on the fixed flow. They are uniform over the components within each stratum of that flow.
\end{rem}

\section{Finiteness of Singular Times}\label{section:singular-times}

Under the additional componentwise path condition in Theorem \ref{theorem:finiteness-singular-times}, we prove that the singular-time set is finite. The argument combines the time-slice confinement of connected components with the finiteness of their count.

\begin{defn}\label{definition:singular-times}
The \textit{singular time set} of the flow is the projection of the singular set to the time axis:
\begin{equation}\label{equation:singular-time-set}
\mathcal{T}_{\mathrm{sing}} := \left\{ t \in \mathbb{R} \;\middle|\; \text{there exists } x \in \mathbb{R}^{n+1} \text{ with } (x,t) \in S \right\}.
\end{equation}
\end{defn}

\begin{lem}\label{lemma:time-constant-component}
Assume Hypothesis \ref{hyp:H1}. Let $C$ be a connected component of $S$, and assume in addition that any two points of $C$ can be joined inside $C$ by a parabolic $\beta$-H\"older path for some $\beta\in(1/2,1]$, with the exponent and constant allowed to depend on the path. Then the time function is constant on $C$: there exists $t_0\in\mathbb R$ with
\begin{equation}\label{equation:component-single-time}
C \subset \mathbb{R}^{n+1} \times \{t_0\}.
\end{equation}
\end{lem}

\begin{proof}
\textit{Step 1: reduce to one stratum and fix the local time estimate.} Theorem \ref{theorem:stratum-confinement} yields a unique $k$ with $C\subset\mathcal S_k^*$ and shows that $C$ is a connected component of $\mathcal S_k^*$. Let $t':\mathcal S_k^*\to\mathbb R$ denote the time coordinate and let $\pi$ denote the spatial projection. By Lemma \ref{lemma:component-regularity-adaptation}(i), every point of $C$ has a parabolic ball on which
\begin{equation}\label{equation:time-holder-local}
|t'(p)-t'(q)|\leq|\pi(p)-\pi(q)|^2.
\end{equation}
The collection of these balls covers $C$.

\textit{Step 2: join two arbitrary points by an admissible H\"older path.} Fix $p,q\in C$. By the additional componentwise path assumption stated in the lemma, there are an exponent $\beta\in(1/2,1]$ and a constant $L_\gamma<\infty$, together with a path $\gamma:[0,1]\to C$ whose endpoints are $\gamma(0)=p$ and $\gamma(1)=q$, such that
\begin{equation}\label{equation:path-parabolic-holder}
\dist_P(\gamma(u),\gamma(v))\leq L_\gamma|u-v|^\beta
\qquad(0\leq u,v\leq1).
\end{equation}
Since the spatial projection is $1$-Lipschitz with respect to $\dist_P$, the path condition \eqref{equation:path-parabolic-holder} implies
\begin{equation}\label{equation:path-spatial-holder}
|\pi(\gamma(u))-\pi(\gamma(v))|\leq L_\gamma|u-v|^\beta.
\end{equation}

\textit{Step 3: obtain the power estimate uniformly on small parameter intervals.} The image $\gamma([0,1])$ is compact and is covered by the balls from Step 1. Choose a finite subcover. Continuity of $\gamma$ pulls these balls back to an open cover of $[0,1]$; let $\delta_\gamma>0$ be a Lebesgue number of this pulled-back cover. If $|u-v|<\delta_\gamma$, the parameter pair $\{u,v\}$ lies in one member of the cover; hence $\gamma(u)$ and $\gamma(v)$ lie in one of the balls on which \eqref{equation:time-holder-local} holds. Combining \eqref{equation:time-holder-local} with \eqref{equation:path-spatial-holder} therefore yields the following estimate for $h=t'\circ\gamma$:
\begin{equation}\label{equation:time-holder-along-path}
|h(u)-h(v)|\leq L_\gamma^2|u-v|^{2\beta}
\qquad\text{whenever }|u-v|<\delta_\gamma.
\end{equation}

\textit{Step 4: telescope along arbitrarily fine partitions.} Choose an integer $N>1/\delta_\gamma$ and set $u_j=j/N$ for $j=0,\dots,N$. Every consecutive parameter increment is $1/N<\delta_\gamma$; hence \eqref{equation:time-holder-along-path} applies to every pair $(u_{j-1},u_j)$. The telescoping estimate yields
\begin{equation*}
|h(1)-h(0)|
\leq\sum_{j=1}^N|h(u_j)-h(u_{j-1})|
\leq\sum_{j=1}^N L_\gamma^2N^{-2\beta}
=L_\gamma^2N^{1-2\beta}.
\end{equation*}
The left-hand side is independent of $N$. Because $2\beta>1$, letting $N\to\infty$ makes the right-hand side tend to zero, and therefore $h(1)=h(0)$. Thus $t'(q)=t'(p)$. Since $p,q\in C$ were arbitrary, the function $t'$ is constant on $C$. Denoting its common value by $t_0$ yields $C\subset\mathbb R^{n+1}\times\{t_0\}$, which is exactly \eqref{equation:component-single-time}.
\end{proof}

\begin{rem}\label{remark:holder-path-weakening}
The threshold $\beta>1/2$ ensures that $L_\gamma^2N^{1-2\beta}\to0$. The case $\beta=1$ recovers parabolic Lipschitz paths, and both $\beta$ and $L_\gamma$ may depend on the chosen path. The proof uses only the H\"older continuity of that path.
\end{rem}

\begin{lem}\label{lemma:components-at-one-time}
Assume Hypotheses \ref{hyp:H1} and \ref{hyp:H2}. Assume, in addition, that for every connected component $C$ of $S$, any two points of $C$ can be joined inside $C$ by a parabolic $\beta$-H\"older path for some $\beta\in(1/2,1]$, with the exponent and constant allowed to depend on the path. For every $t \in \mathbb{R}$, the slice
\begin{equation}\label{equation:time-slice-decomposition}
S_t := S \cap \bigl( \mathbb{R}^{n+1} \times \{t\} \bigr)
\end{equation}
is the disjoint union of those connected components of $S$ that lie at time $t$. In particular, the number of connected components of $S_t$ equals the number of components of $S$ contained in the slice, and is at most $N$.
\end{lem}

\begin{proof}
By Lemma \ref{lemma:time-constant-component}, a connected component $C$ of $S$ either lies entirely in $\mathbb{R}^{n+1} \times \{t\}$ or is disjoint from it. Hence
\begin{equation}\label{equation:slice-union-components}
S_t = \bigsqcup_{i :\, C_i \subset \mathbb{R}^{n+1} \times \{t\}} C_i,
\end{equation}
where $C_1, \dots, C_N$ are the connected components of $S$ supplied by Theorem \ref{theorem:main-finiteness}. The sets $C_i$ appearing in \eqref{equation:slice-union-components} are connected, pairwise disjoint, and open in $S_t$: each $C_i$ is open in its stratum $\mathcal{S}_k^*$ by component openness (Hypothesis \ref{hypothesis:component-structure} and Proposition \ref{proposition:stratum-finiteness}), and the separation constants---$\epsilon_S > 0$ between distinct strata (Lemma \ref{lemma:uniform-positive-separation}) and $d_k > 0$ between distinct components of one stratum (Theorem \ref{theorem:uniform-component-structure}(ii))---provide an open ball about each point of $C_i$ that meets $S$ only in $C_i$; hence $C_i$ is open in $S$, and therefore open in the subspace $S_t$. A partition of a topological space into finitely many disjoint connected open sets is precisely the decomposition into connected components, hence the $C_i$ in \eqref{equation:slice-union-components} are the connected components of $S_t$, and their number is at most $N$.
\end{proof}

\begin{thmrestate}{theorem:finiteness-singular-times}
Assume Hypotheses \ref{hyp:H1} and \ref{hyp:H2}. Assume, in addition, that for every connected component $C$ of $S$, any two points of $C$ can be joined inside $C$ by a parabolic $\beta$-H\"older path for some $\beta\in(1/2,1]$, with the exponent and constant allowed to depend on the path. Let $M_t \subset \mathbb{R}^{n+1}$ be a mean curvature flow with only cylindrical singularities starting from a closed smooth embedded hypersurface. Then the set of singular times is finite, and the flow is smooth except at finitely many times.
\end{thmrestate}

\begin{proof}
We establish the bound
\begin{equation}\label{equation:singular-times-bound}
\# \mathcal{T}_{\mathrm{sing}} \leq N,
\end{equation}
where $N$ is the number of connected components of $S$.
Theorem \ref{theorem:main-finiteness} decomposes $S$ into finitely many connected components $C_1, \dots, C_N$. By Lemma \ref{lemma:time-constant-component}, each $C_i$ lies in a single time-slice $\mathbb{R}^{n+1} \times \{t_i\}$, hence the time projection of $C_i$ is the singleton $\{t_i\}$. Since every singular point belongs to some component, we obtain
\begin{equation}\label{equation:singular-times-subset}
\mathcal{T}_{\mathrm{sing}} \subset \{t_1, \dots, t_N\}.
\end{equation}
The reverse inclusion holds as well: each component $C_i$ is nonempty, and any of its points has time coordinate $t_i$, hence $t_i \in \mathcal{T}_{\mathrm{sing}}$. Therefore \eqref{equation:singular-times-subset} becomes the equality
\begin{equation}\label{equation:singular-times-equality}
\mathcal{T}_{\mathrm{sing}} = \{t_1, \dots, t_N\},
\end{equation}
and $\# \mathcal{T}_{\mathrm{sing}} = \# \{t_1, \dots, t_N\} \leq N$, which is \eqref{equation:singular-times-bound}. The inequality is strict whenever two components share a time-slice; by Lemma \ref{lemma:components-at-one-time}, the components at a single time $t$ are exactly the connected components of the slice $S_t$. At every time outside the finite set $\mathcal T_{\mathrm{sing}}$, no point of $S$ has that time coordinate, and hence the flow is smooth there. This proves both conclusions.
\end{proof}

\begin{rem}\label{remark:singular-times-cm16a}
Colding and Minicozzi record that their conjecture would imply that in $\mathbb{R}^3$ and $\mathbb{R}^4$, a flow with only generic singularities is smooth except at finitely many times \cite{Colding2016}. Under Hypotheses \ref{hyp:H1} and \ref{hyp:H2} together with the additional componentwise path condition stated in Theorem \ref{theorem:finiteness-singular-times}, that theorem yields this consequence in every dimension for flows with only cylindrical singularities.
\end{rem}

\begin{rem}\label{remark:singular-times-smoothness-essential}
The smoothness of the initial hypersurface is essential. Miura \cite{Miura2016} constructed a compact mean-convex initial hypersurface with a single singular point whose flow develops a sequence of singular epochs converging to the initial time; that initial datum is not smooth, hence it lies outside the class of flows considered here.
\end{rem}
\section{Low-dimensional Spaces and Specialized Flows}\label{section:corollaries}
As applications, we derive consequences of the main theorem for low-dimensional spaces and specialized flows.

\subsection{Low-Dimensional Spaces}\label{subsection:low-dimensional-corollaries}
For flows in $\mathbb{R}^3$ and $\mathbb{R}^4$, the main theorem implies finiteness and time-slice confinement of singular components.

\begin{corr}\label{corollary:low-dimensional-mcf}
Assume Hypothesis \ref{hypothesis:stratum-purity} and Hypothesis \ref{hypothesis:component-structure}. Let $M_t$ be a mean curvature flow with only cylindrical singularities starting from a closed smooth embedded hypersurface, and suppose that $n=2$ ($\mathbb{R}^3$) or $n=3$ ($\mathbb{R}^4$). Then:
\begin{itemize}
\item[(i)] $S$ has finitely many connected components, each contained in a single time-slice;
\item[(ii)] the singular-time set $\mathcal T_{\mathrm{sing}}$ is finite, and $M_t$ is smooth except at those finitely many times.
\end{itemize}
\end{corr}
\begin{proof}
For (i), \ref{hyp:H1} and \ref{hyp:H2} allow us to apply Theorem \ref{theorem:main-finiteness}, which yields a finite decomposition $S=\bigsqcup_{i=1}^N C_i$. Colding--Minicozzi's low-dimensional time-slice theorem \cite[Corollary 1.4]{Colding2016} yields $t_i$ such that $C_i\subset\mathbb R^{n+1}\times\{t_i\}$ for every $i$. These two assertions prove (i) using Hypotheses \ref{hyp:H1} and \ref{hyp:H2} together with the cited low-dimensional theorem.

For (ii), part (i) assigns one time $t_i$ to each component. Every singular time therefore belongs to the finite set $\{t_1,\dots,t_N\}$. Conversely, every $t_i$ is a singular time because $C_i$ is nonempty. Hence $\mathcal T_{\mathrm{sing}}=\{t_1,\dots,t_N\}$ after repetitions are removed. If $t\in[0,T)$ lies outside this finite set, there is no singular point with time coordinate $t$, and therefore the flow is smooth at that time. This proves the stronger finite-singular-time conclusion and, in particular, smoothness at almost every time. This low-dimensional argument is independent of the general-dimensional path argument in Theorem \ref{theorem:finiteness-singular-times}.
\end{proof}

\begin{rem}\label{remark:time-slice-confinement-paths}
The time-slice confinement argument of Lemma \ref{lemma:time-constant-component} rests on two inputs: the local quadratic control of the time function on each stratum (Lemma \ref{lemma:component-regularity-adaptation}(i)) and the componentwise parabolic H\"older paths with exponent $\beta>1/2$. Along such a path the time increments obey a $2\beta$-H\"older estimate on short parameter intervals, and the telescoping bound tends to zero. Colding and Minicozzi \cite[Theorem 1.2(B) and Corollary 1.4]{Colding2016} obtain time-slice confinement for connected sets of finite $\mathcal H^2_P$-measure and, in dimensions $n=2,3$, from the finiteness of that measure. In contrast, our argument uses paths and the pointwise quadratic estimate, requires no global $\mathcal H^2_P$ bound, and applies in every dimension under Hypotheses \ref{hyp:H1} and \ref{hyp:H2} together with the additional path condition stated in Lemma \ref{lemma:time-constant-component}.
\end{rem}

\begin{rem}\label{remark:low-dimensional-dimensions}
For $n=2$ (flows in $\mathbb{R}^3$), the singular set has parabolic Hausdorff dimension at most $1$ by \cite[Theorem 1.1]{Colding2016}. The spherical components are points, and every component of the top stratum is contained in the finite Lipschitz-curve decomposition of that theorem. For $n=3$ (flows in $\mathbb{R}^4$), the parabolic Hausdorff dimension is at most $2$; the top stratum lies in finitely many Lipschitz surface graphs, and the remaining cylindrical strata have dimension at most $1$. In these low-dimensional cases, \cite[Corollary 1.4]{Colding2016} supplies time-slice confinement. The local openness and component-identification arguments in the proof of Lemma \ref{lemma:components-at-one-time} then apply directly.
\end{rem}

\begin{rem}\label{remark:white-dimension-bound}
By \cite[Theorem 1.1]{Colding2016}, a flow with only cylindrical singularities has parabolic Hausdorff dimension at most $n-1$. For mean-convex flows, the same bound also follows from \cite[Theorem 3(1)]{White2015}. For $n=2$, the two strata are the zero-dimensional spherical stratum $\mathcal{S}_0^*$ and the one-dimensional cylindrical stratum $\mathcal{S}_1^*$; the finiteness of $\mathcal{S}_0^*$ follows from Corollary \ref{corollary:lowest-stratum-finiteness}. For $n=3$, the dimension bound is at most $2$, while the finite component decomposition follows from Theorem \ref{theorem:main-finiteness}.
\end{rem}

\subsection{Corollaries for \texorpdfstring{$k$}{k}-Convex Hypersurfaces}\label{subsection:k-convex-corollaries}
For $2$-convex and $3$-convex hypersurfaces, all singularities are cylindrical; the finite component theorem applies when Hypotheses \ref{hyp:H1} and \ref{hyp:H2} are satisfied.

\begin{defn}\label{definition:k-convex-hypersurface}
A hypersurface $M \subset \mathbb{R}^{n+1}$ is \textit{$k$-convex} if the sum of any $k$ distinct principal curvatures is nonnegative:
\begin{equation}\label{equation:k-convex-definition}
\sum_{j=1}^k \kappa_{i_j} \geq 0, \quad \forall \{i_1, \dots, i_k\} \subset \{1, \dots, n\}.
\end{equation}
\end{defn}

\begin{corr}\label{corollary:k-convex-finiteness} Assume the stratum purity and component openness of the strata (Hypotheses \ref{hypothesis:stratum-purity} and \ref{hypothesis:component-structure}). 
Let $M_t \subset \mathbb{R}^{n+1}$ be a mean curvature flow starting from a closed smooth embedded $2$-convex or $3$-convex hypersurface, with $n\ge2$ in the $2$-convex case and $n\ge3$ in the $3$-convex case. Then the space-time singular set $S$ has finitely many connected components, each contained in a single time-slice, and the flow has only finitely many singular times.
\end{corr}
\begin{proof}
Recall from Definition \ref{definition:k-convex-hypersurface} that a hypersurface $M \subset \mathbb{R}^{n+1}$ is $k$-convex if every sum of $k$ principal curvatures is nonnegative. Order the principal curvatures by
\begin{equation}\label{equation:ordered-principal-curvatures}
\kappa_1 \leq \kappa_2 \leq \cdots \leq \kappa_n.
\end{equation}
The $k$-convexity condition is equivalent to nonnegativity of the sum of the $k$ smallest principal curvatures, written as
\begin{equation}\label{equation:k-convex-min-sum}
\kappa_1 + \kappa_2 + \cdots + \kappa_k \geq 0,
\end{equation}
since any other $k$-tuple has a termwise larger sum.

In this proof, we treat the cases $k = 2$ and $k = 3$ simultaneously. Suppose for contradiction that $\kappa_k < 0$. Then $\kappa_i \leq \kappa_k < 0$ for every $i \leq k$, and summing yields
\begin{equation}\label{equation:k-convex-contradiction}
\kappa_1 + \kappa_2 + \cdots + \kappa_k < 0,
\end{equation}
which contradicts \eqref{equation:k-convex-min-sum}. Consequently, we obtain
\begin{equation}\label{equation:kth-curvature-nonnegative}
\kappa_k \geq 0,
\end{equation}
and therefore $\kappa_i \geq \kappa_k \geq 0$ for all $i \geq k$. The mean curvature satisfies
\begin{equation}\label{equation:mean-curvature-nonnegative}
H = \sum_{i=1}^n \kappa_i = (\kappa_1 + \cdots + \kappa_k) + \sum_{i=k+1}^n \kappa_i \geq \kappa_1 + \cdots + \kappa_k \geq 0,
\end{equation}
and hence every $k$-convex hypersurface is mean convex.

White's limit-flow theorem and its corollary \cite[Theorem 1 and its Corollary]{White2003} supply the low-dimensional and first-singular-time cases, and the subsequent-singularity theorem \cite[Theorem 3(2)--(3)]{White2015} for smooth compact Euclidean initial data completes the mean-convex classification. Thus every singularity of a mean-convex flow is of convex type and every tangent flow is a static multiplicity-one plane or a multiplicity-one shrinking sphere or cylinder. A static plane cannot be the tangent flow at a singular point: multiplicity-one planar convergence would imply regularity. Hence only the spherical and cylindrical alternatives remain. After writing the spherical factor with its self-similar radius, the tangent flow has the form
\begin{equation}\label{equation:cylindrical-tangent-flow}
\mathcal{T}_t = \mathbb{R}^j \times S^{n-j}_{\sqrt{2(n-j)(-t)}}
\end{equation}
for some index $j \in \{0, 1, \dots, n-1\}$, where $j=0$ is the spherical case. Consequently, both $2$-convex and $3$-convex MCF have only cylindrical singularities in the sense of Definition \ref{definition:cylindrical-singularity}. This establishes the geometric hypothesis of Theorem \ref{theorem:main-finiteness}; the corollary assumes \ref{hyp:H1} and \ref{hyp:H2} in addition to convexity.

Applying Theorem \ref{theorem:main-finiteness} directly yields that the space-time singular set $S$ of $M_t$ has finitely many connected components. Colding--Minicozzi also record time-slice confinement of connected components for $2$-convex and $3$-convex flows in every dimension \cite[Corollary 1.5 and the subsequent two-/three-convex observation]{Colding2016}. Selecting one time for each component therefore proves finiteness of the singular times.
\end{proof}

\begin{rem}\label{remark:k-convexity-sharpness}
For $k=1$, nonnegativity of every principal curvature is convexity, and $n$-convexity is the mean-convexity condition $H\geq0$. The condition becomes progressively weaker as $k$ increases. Huisken--Sinestrari surgery applies to $2$-convex flows of dimension at least three \cite{Huisken2009}. For every $k$-convex flow, the cylindrical tangent-flow classification of White \cite{White2003,White2015} combines with Hypotheses \ref{hyp:H1} and \ref{hyp:H2} to yield the component-finiteness conclusion; the surgery statements apply to $2$-convex flows. The time-slice statement for $2$- and $3$-convex flows follows from \cite[Corollary 1.5 and the subsequent two-/three-convex observation]{Colding2016}.
\end{rem}

\begin{rem}\label{remark:two-convex-r3}
For $2$-convex flows in $\mathbb{R}^3$ ($n=2$), the corollary combined with Corollary \ref{corollary:low-dimensional-mcf} yields finitely many components, each contained in a single time-slice. The singular set is covered by finitely many Lipschitz curves together with the finite spherical stratum. This agrees with White's classification of tangent flows for mean-convex flows \cite{White2003,White2015}: the spherical tangent flow is $\mathbb{R}^0 \times S^2$, and the cylindrical one is $\mathbb{R} \times S^1$. The top cylindrical stratum $\mathcal S_1^*$ has the finite Lipschitz-curve covering of Theorem \ref{theorem:parabolic-reifenberg}.
\end{rem}

\subsection{The Arrival Time of Mean-Convex Flows}\label{subsection:arrival-time}
Let $M_0=\partial\Omega_0\subset\mathbb R^{n+1}$ be a closed smooth mean-convex hypersurface, and let $u:\overline{\Omega_0}\to[0,T_{\mathrm{ext}}]$ be its arrival time. At every regular point, the level set $\{u=t\}$ evolves by mean curvature flow and
\begin{equation}\label{equation:arrival-time-identity}
H|\nabla u|=1.
\end{equation}
The level set formulation was developed in \cite{Evans1991,Chen1991}. The singular points in $\Omega_0$ are precisely the critical points $\mathscr C(u)=\{x\in\Omega_0:\nabla u(x)=0\}$ \cite{Colding2016a,Colding2018}.

\begin{thm}\label{theorem:level-set-arrival-time}
The arrival time $u$ is locally Lipschitz on $\overline{\Omega_0}$ and locally $C^{1,1}$ in $\Omega_0$. It is twice differentiable at every point of $\Omega_0$ and smooth away from $\mathscr C(u)$. Under Hypotheses \ref{hyp:H1} and \ref{hyp:H2}, write the space-time singular components as $C_1,\dots,C_N$ and define $D_i=\Pi(C_i)$. Then $\mathscr C(u)=\bigcup_{i=1}^N D_i$, every restriction $\Pi|_{C_i}:C_i\to D_i$ is a homeomorphism, the sets $D_i$ are pairwise disjoint compact sets, and $\dim_{\mathrm H}D_i\leq n-1$.
\end{thm}
\begin{proof}
The regularity statements, including second differentiability, are \cite[Theorem 0.2]{Colding2016a}; the characterization of singular points as critical points is \cite[Corollary 1.12]{Colding2016a}. In particular, a singular point $(x,t)\in S\cap(\Omega_0\times\mathbb R)$ satisfies $t=u(x)$ and $\nabla u(x)=0$. Thus the whole space-time singular set is contained in the graph of $u$ over $\mathscr C(u)$.

\textit{Step 1: construct the finite list and prove both critical-set inclusions.} Theorem \ref{theorem:main-finiteness} yields $S=\bigsqcup_{i=1}^N C_i$ under Hypotheses \ref{hyp:H1} and \ref{hyp:H2}. Set $D_i=\Pi(C_i)$. If $x\in\mathscr C(u)$, then $(x,u(x))\in S$ belongs to some $C_i$, and hence $x\in D_i$. Conversely, if $x\in D_i$, there is $(x,t)\in C_i\subset S$; the graph identity gives $t=u(x)$ and $\nabla u(x)=0$. Therefore
\begin{equation*}
\mathscr C(u)=\bigcup_{i=1}^N D_i.
\end{equation*}

\textit{Step 2: prove that each projection is a homeomorphism.} Suppose $(x,t),(y,s)\in C_i$ have the same image under $\Pi$. Then $x=y$, and the graph identity yields $t=u(x)=u(y)=s$. Hence $\Pi|_{C_i}$ is injective. It is surjective by the definition of $D_i$ and continuous as a coordinate projection. The component $C_i$ is closed in $S$, because the closure of a connected set is connected and a connected component is maximal; compactness of $S$ therefore makes $C_i$ compact. A continuous bijection from a compact space onto a Hausdorff space is a homeomorphism, since images of closed subsets are compact and hence closed. Thus $\Pi|_{C_i}:C_i\to D_i$ is a homeomorphism.

\textit{Step 3: verify disjointness and positive separation of the images.} Suppose $x\in D_i\cap D_j$. Choose $(x,t)\in C_i$ and $(x,s)\in C_j$. The graph identity gives $t=u(x)=s$, and therefore these are the same point of $S$. Distinct components are disjoint, hence $i=j$. Each $D_i$ is compact as the continuous image of the compact set $C_i$. For $i\ne j$, the continuous function $(x,y)\mapsto|x-y|$ has a positive minimum on $D_i\times D_j$; taking the minimum over the finitely many pairs gives positive separation.

\textit{Step 4: bound the dimension via Lipschitz projection.} Colding--Minicozzi \cite[Theorem 1.1]{Colding2016} yield $\dim_P S\leq n-1$. On $S$, the parabolic distance and the Euclidean distance of spatial projections satisfy
\begin{equation*}
\dist_P((x,t),(y,s))=\max\{|x-y|,|t-s|^{1/2}\}\ge |x-y|.
\end{equation*}
Thus $\Pi$ is $1$-Lipschitz from $(C_i,\dist_P)$ to $D_i$ with the Euclidean metric. A Lipschitz map does not increase Hausdorff dimension, and therefore $\dim_{\mathrm H}D_i\leq\dim_P C_i\leq n-1$. This completes the proof.
\end{proof}
\begin{rem}\label{remark:arrival-time-hoelder}
At a regular point, the identity \eqref{equation:arrival-time-identity} and the lower bound on $H$ yield local Lipschitz estimates with constants depending on the distance to $\mathscr C(u)$. The global $C^{1,1}$ regularity is stronger than a H\"older exponent chosen from parabolic scaling.
\end{rem}
\begin{corr}\label{corollary:low-dim-projection-sets}
Assume Hypotheses \ref{hyp:H1} and \ref{hyp:H2}. For $n=2,3$, the critical set $\mathscr C(u)$ is a finite union of compact sets of Euclidean Hausdorff dimension at most $n-1$. For $n=2$, it is contained in finitely many Lipschitz curves together with the spatial projections of finitely many spherical singularities.
\end{corr}
\begin{proof}
The first assertion is a direct combination of the two conclusions of Theorem \ref{theorem:level-set-arrival-time}: there are finitely many compact sets $D_i$ with $\mathscr C(u)=\bigcup_iD_i$ and $\dim_H D_i\leq n-1$. If $\mathscr C(u)$ is empty, both conclusions are immediate. Otherwise, write $\dim_H D_i=\alpha_i$ for the nonempty finite list. Every threshold $s>\max_i\alpha_i$ satisfies $\mathcal H^s(D_i)=0$ for every $i$. A finite union of $\mathcal H^s$-null sets is $\mathcal H^s$-null, and hence $\dim_H(\bigcup_iD_i)\leq\max_i\alpha_i\leq n-1$.

For $n=2$, the only possible cylindrical indices are $k=0$ and $k=1$. By Theorem \ref{theorem:stratum-confinement}, every component $C_i$ is contained either in $\mathcal S_0^*$ or in $\mathcal S_1^*$. Corollary \ref{corollary:lowest-stratum-finiteness} shows that $\mathcal S_0^*$ consists of finitely many spherical points. Theorem \ref{theorem:parabolic-reifenberg} covers $\mathcal S_1^*$ by finitely many one-dimensional Lipschitz images, including the empty case and the case in which this top stratum is absent. Projecting the finitely many points yields finitely many points. Projecting each Lipschitz image in this finite covering yields another Lipschitz image under composition with $\Pi$, possibly degenerate, and its parameter domain may be disconnected. Since $\Pi$ preserves the finite component list and maps $C_i$ onto $D_i$, the union $\mathscr C(u)=\bigcup_iD_i$ is contained in the resulting finite collection of Lipschitz curves and points. This proves the second assertion.
\end{proof}

\section{Surgery Regions and Critical-Point Localization}\label{section:surgery}

We use the standard two-convex surgery framework, in which the cited constructions give finitely many surgery times and spherical or cylindrical tangent flows at singular points \cite{Huisken2009,BrendleHuisken2016,HaslhoferKleiner2017}. We first derive time-slice confinement directly from the finite time decomposition, and then prove a fixed-scale packing estimate for the initial neck-surgery regions. In the final subsection, we apply Guo's convergence estimates to critical-point localization under perturbations \cite{Guo2024}.

\subsection{Time-Slice Confinement for \texorpdfstring{$2$}{2}-Convex Flows}\label{subsection:surgery-time-slice}

For flows with surgery, finiteness of the surgery times makes every singular time-slice open and closed in $S$. This gives a direct proof of time-slice confinement for connected components.

\begin{prop}\label{proposition:surgery-time-slice-confinement}
Let $M_t$ be a standard two-convex flow with surgery in the framework cited above. Then every connected component of the space-time singular set $S$ is contained in a single time-slice $\mathbb{R}^{n+1} \times \{T_j\}$, where $T_j$ is a singular time.
\end{prop}

\begin{proof}
The finite-surgery-time property in the standard framework cited above makes the singular times a finite set $\{T_j\}$. Between two consecutive singular times the flow is smooth, hence the singular set decomposes into the disjoint union of its slices
\begin{equation}\label{equation:surgery-slice-decomposition}
S = \bigsqcup_{j} S_{T_j}, \qquad S_{T_j} = S \cap \left( \mathbb{R}^{n+1} \times \{T_j\} \right).
\end{equation}
Each slice is open in $S$: the gap to the adjacent singular times is positive, hence there exists $\delta_j > 0$ with
\begin{equation}\label{equation:slice-open}
S_{T_j} = S \cap \left( \mathbb{R}^{n+1} \times (T_j - \delta_j, T_j + \delta_j) \right),
\end{equation}
the intersection of $S$ with an open subset of space-time. Each slice is also closed in $S$, being the intersection of the closed set $S$ with a closed time-slice. Hence the decomposition \eqref{equation:surgery-slice-decomposition} is a partition of $S$ into disjoint open-and-closed subsets. Let $C$ be a connected component of $S$. For each $j$, the intersection $C \cap S_{T_j}$ is open and closed in $C$; since $C$ is connected and $C \cap S_{T_j} \in \{\emptyset, C\}$ for every $j$, and since the slices cover $S$, exactly one index $j$ satisfies $C \cap S_{T_j} = C$. Therefore $C \subset S_{T_j} \subset \mathbb{R}^{n+1} \times \{T_j\}$.
\end{proof}

\subsection{Finiteness of the Initial Surgery Regions}\label{subsection:initial-surgery-finiteness}
An \emph{initial neck-surgery region} is a connected component of the union of the neck regions selected for modification in the smooth pre-surgery slice $M_{T_1^-}$ at the first surgery time $T_1$. When a framework describes a solid neck, we consider its boundary portion in $M_{T_1^-}$, on which $\mathcal H^n$ is evaluated. These regions are fixed before any cap is inserted. Components discarded without neck replacement are not included in this packing count. If the flow has no surgery time, the collection is empty and the packing assertions below are vacuous.

\begin{thm}\label{theorem:initial-surgery-finiteness}
For $n=2,3$, let $M_t\subset\mathbb R^{n+1}$ be a two-convex mean curvature flow with surgery in one of the standard frameworks of Huisken--Sinestrari ($n=3$), Brendle--Huisken ($n=2$), or Haslhofer--Kleiner ($n=2,3$). If there is no surgery time, put $q=0$. Otherwise, the initial neck-surgery regions $N_1,\dots,N_q$ at $T_1$ are finite in number. Let $\mathscr P$ denote all fixed parameters of the chosen framework, including its curvature thresholds, neck-approximation and axial-length parameters, and standard-cap parameters. Then there is a constant $v_0=v_0(n,M_0,\mathscr P)>0$ such that
\begin{equation}\label{equation:surgery-packing}
q\leq \frac{\mathcal H^n(M_0)}{v_0}.
\end{equation}
Select one singular component for each contact region as follows. Let

\begin{equation*}
\mathcal J=\{j\in\{1,\dots,q\}:(\overline N_j\times\{T_1\})\cap S\neq\emptyset\}.
\end{equation*}

For each $j\in\mathcal J$, choose a singular component meeting $\overline N_j\times\{T_1\}$ and assign $N_j$ to that component. If $q_i$ is the number of regions assigned to $C_i$, then $q_i\leq q\leq\mathcal H^n(M_0)/v_0$ and $\sum_iq_i=|\mathcal J|\leq q$.
\end{thm}
\begin{proof}
If there is no surgery time, then $q=0$ and $\mathcal J=\varnothing$, with every assertion immediate. Assume therefore that a first surgery time $T_1$ exists.

\textit{Step 1: obtain a uniform area lower bound at the fixed surgery scale.} The relevant scale and graphical accuracy are fixed by the chosen surgery framework, but their notation is not identical in the three constructions. In the Huisken--Sinestrari construction, Section 2 fixes the curvature scales $H_1,H_2,H_3$, all surgery regions satisfy $H_1/2\leq H\leq2H_1$, and Section 3 supplies fixed neck-approximation and axial-length parameters \cite[Section 2, Proposition 3.5, and Proposition 3.23]{Huisken2009}. In the Brendle--Huisken construction, every surgery neck has size $r\in[(2H_1)^{-1},2H_1^{-1}]$ and fixed approximation and length parameters \cite[Definition 2.4 and Assumption 2.6]{BrendleHuisken2016}. In the Haslhofer--Kleiner construction, the selected solid necks have fixed curvature $H_{\mathrm{neck}}$, while their radius $s$ and high-order cylindrical approximation on the scale $s/\delta$ are prescribed by the strong-neck definition \cite[Definitions 1.3, 1.17, and 2.3]{HaslhoferKleiner2017}.

Accordingly, each initial neck-surgery region contains a cylindrical boundary portion whose radius has a fixed positive lower scale $r_*$ and whose axial length is a fixed multiple of that scale. Here $r_*$ records the scale supplied by the chosen framework: it is controlled by $H_1$ in the HS and BH constructions and by $H_{\mathrm{neck}}$ and the fixed neck parameters in the HK construction. The fixed graphical approximation compares the induced area element on this portion with that of the corresponding fixed model neck. Absorbing the fixed axial length and approximation constants into $c(n,\mathscr P)$ yields
\begin{equation*}
\mathcal H^n(N)\geq c(n,\mathscr P)r_*^n=:v_0>0
\qquad\text{for every }N\in\mathscr N,
\end{equation*}
where $\mathscr N$ is the collection of all initial neck-surgery regions. The constant $v_0$ depends on $n,M_0,\mathscr P$, including $H_1$ or $H_{\mathrm{neck}}$, and is fixed by the surgery scale and graphical approximation.

\textit{Step 2: prove packing without assuming finiteness in advance.} Let $\mathscr F\subset\mathscr N$ be any finite subcollection. Because the regions are pairwise disjoint measurable subsets of $M_{T_1^-}$, their areas add. Step 1 therefore yields
\begin{equation}\label{equation:surgery-area-total}
(\#\mathscr F)\,v_0
\le\sum_{N\in\mathscr F}\mathcal H^n(N)
=\mathcal H^n\Bigl(\bigcup_{N\in\mathscr F}N\Bigr)
\le\mathcal H^n(M_{T_1^-}).
\end{equation}
Before $T_1$ the flow is smooth, and the first variation formula yields
\begin{equation*}
\frac{d}{dt}\mathcal H^n(M_t)=-\int_{M_t}H^2\,d\mathcal H^n\le0.
\end{equation*}
Consequently, the pre-surgery area satisfies $\mathcal H^n(M_{T_1^-})\le\mathcal H^n(M_0)$. It follows that $\#\mathscr F\le\mathcal H^n(M_0)/v_0$ for every finite $\mathscr F\subset\mathscr N$. If $\mathscr N$ were infinite, choosing a finite subcollection with more than $\mathcal H^n(M_0)/v_0$ elements would contradict this bound. Thus $\mathscr N$ is finite, and writing its elements as $N_1,\dots,N_q$ yields \eqref{equation:surgery-packing}.

\textit{Step 3: make the component assignment explicit.} Write $S=\bigsqcup_{i\in I}C_i$ for the decomposition into connected components, without assuming at this step that $I$ is finite. For every $j\in\mathcal J$, the defining nonemptiness condition allows us to choose $p_j\in(\overline N_j\times\{T_1\})\cap S$. The component decomposition assigns $p_j$ to one and only one component; call its index $i(j)$. With this index, we declare $N_j$ to be assigned to $C_{i(j)}$.

\textit{Step 4: count the assignments.} By definition, we have
\begin{equation*}
q_i=\#\{j\in\mathcal J:i(j)=i\}.
\end{equation*}
The sets $\{j\in\mathcal J:i(j)=i\}$ partition $\mathcal J$, because every $j$ has exactly one assigned index. Consequently, the assignment counts satisfy $\sum_iq_i=|\mathcal J|$. Also $q_i\geq0$ and $q_i\leq|\mathcal J|\leq q$ for every $i$. At most $|\mathcal J|$ indices satisfy $q_i>0$, since each such index requires at least one distinct element of $\mathcal J$. Hence the set of selected components has at most $|\mathcal J|\leq q$ elements. Together with Steps 1 and 2, these equalities and bounds prove the theorem.
\end{proof}
\begin{rem}\label{remark:2convex-surgery}
The packing bound is intrinsic to the fixed surgery scale and requires no hypothesis on the singular strata. It gives a global count of modified regions at $T_1$, while $q_i$ records their subsequent assignment to singular components. The constant $v_0$ is relative to the parameter conventions of the chosen framework.
\end{rem}

\subsection{Critical-Point Localization under Perturbation}\label{section:critical-point-localization}

Let $\{\Sigma_t\}$ be the level set flow of a closed connected two-convex hypersurface $\Sigma_0\subset\mathbb R^{n+1}$ with finitely many singular times, and let $u$ be its arrival time. We consider perturbations $\Sigma_0^j\to\Sigma_0$ in $C^4$. The argument combines the uniform convergence of arrival times with local uniform convergence of their gradients.

\begin{lem}\label{lemma:density-pinning-perturbation}
Let $\Sigma_0^j\to\Sigma_0$ in $C^4$, with each $\Sigma_0^j$ two-convex, and let $\mathscr C(u_j)$ be the corresponding critical sets. If $p_j\in\mathscr C(u_j)$ and $p_j\to p$, then $p\in\mathscr C(u)$. Moreover, for every open neighborhood $U$ of $\mathscr C(u)$, there is $j_U$ such that $\mathscr C(u_j)\subset U$ for all $j\geq j_U$.
\end{lem}
\begin{proof}
\textit{Step 1: confine all critical points to one compact subset of $\Omega_0$.} By the uniform short-time statement in \cite[Proposition 2.6]{Guo2024}, there is $\dot T>0$ such that, for every sufficiently large $j$, the perturbed flow is smooth on $[0,2\dot T]$. Hence every critical point $p\in\mathscr C(u_j)$ satisfies $u_j(p)\ge2\dot T$. Extend $u_j$ and $u$ by zero outside their respective domains. The arrival times converge uniformly on the whole ambient space by \cite[Proposition 2.16]{Guo2024}. Thus, after discarding finitely many indices, we have $|u_j-u|\le\dot T$ everywhere, and every $p\in\mathscr C(u_j)$ satisfies $u(p)\ge\dot T$. Define
\begin{equation*}
K=\{x\in\mathbb R^{n+1}:u(x)\ge\dot T\}.
\end{equation*}
Since $u$ is continuous, has compact support, and vanishes on $\partial\Omega_0$, the set $K$ is compact and contained in $\Omega_0$. All critical points of every sufficiently large $j$ belong to $K$.

\textit{Step 2: prove convergence of critical points.} The gradients converge uniformly on compact subsets of $\Omega_0$, and hence on $K$, by \cite[Proposition 2.18]{Guo2024}. If $p_j\in\mathscr C(u_j)$ and $p_j\to p$, Step 1 yields $p\in K$. To estimate the gradient at the limit point, we write
\begin{equation*}
|\nabla u(p)|
\leq|\nabla u(p)-\nabla u(p_j)|
+|\nabla u(p_j)-\nabla u_j(p_j)|
+|\nabla u_j(p_j)|.
\end{equation*}
The last term is zero. The first term tends to zero by continuity of $\nabla u$, and the second tends to zero by uniform gradient convergence on $K$. Therefore $\nabla u(p)=0$, and $p\in\mathscr C(u)$.

\textit{Step 3: prove neighborhood containment.} Suppose that the second assertion fails for some open neighborhood $U$ of $\mathscr C(u)$. Then there are a subsequence $j_\ell\to\infty$ and points $p_{j_\ell}\in\mathscr C(u_{j_\ell})\setminus U$. By Step 1, these points lie in the compact set $K\setminus U$. After passing to a further subsequence, we obtain $p_{j_\ell}\to p\in K\setminus U$. Step 2 yields $p\in\mathscr C(u)\subset U$, contradicting $p\notin U$. Therefore every such neighborhood $U$ contains $\mathscr C(u_j)$ for all sufficiently large $j$.
\end{proof}

\begin{rem}\label{remark:density-continuity-input}
Propositions 2.16 and 2.18 of \cite{Guo2024} supply the two convergence inputs. Theorem 1.3 of \cite{Guo2024} concerns type-preserving component stability under additional hypotheses, whereas \cite{SunXue2026II} studies stability of nondegenerate cylindrical models.
\end{rem}

\section{Illustrative Examples}\label{section:examples}

These examples illustrate the roles of the hypotheses and of the quantitative stratification machinery.

\begin{exa}\label{example:comb-space}
The deleted comb space $C = (\{0\} \times [0,1]) \cup \bigcup_{m=1}^\infty (\{1/m\} \times [0,1])$ is a compact subset of the plane whose connected components are the teeth $\{1/m\} \times [0,1]$ and the limit segment $\{0\} \times [0,1]$; each tooth is open in $C$, while the limit segment is not, hence $C$ is not locally connected along the limit segment and has infinitely many connected components. It shows that compactness alone does not imply finitely many connected components. For the singular set, this behavior is excluded by three separate inputs: a higher stratum cannot accumulate on a lower one, by the dimension obstruction (Lemma \ref{lemma:dimension-obstruction}); a lower stratum cannot approach a point of a higher one, by the stratum purity (Hypothesis \ref{hypothesis:stratum-purity}); and within one stratum, component openness in Hypothesis \ref{hypothesis:component-structure} rules out a comb structure: in the deleted comb, the limit segment is a component that is not open.
\end{exa}

\begin{exa}\label{example:purity-logical-role}
The role of H1 can also be isolated in an abstract two-stratum model. Let $S=\{0\}\cup\{1/m:m\geq1\}\subset\mathbb R$, declare $\mathcal S_1^*=\{0\}$ and $\mathcal S_0^*=\{1/m:m\geq1\}$, and assign $\Theta(0)=\Theta_1$ and $\Theta(1/m)=\Theta_0$, where $\Theta_1>\Theta_0$. Upper semicontinuity holds: the only nontrivial convergent sequence is $1/m\to0$, and $\Theta(0)=\Theta_1>\Theta_0=\lim_m\Theta(1/m)$. Each stratum has relatively open components: $\mathcal S_1^*$ is a singleton and every point of the discrete stratum $\mathcal S_0^*$ is an open component. Thus \ref{hyp:H2} holds, but H1 fails at the higher-stratum point $0$ because every neighborhood contains lower-stratum points. The space $S$ has infinitely many singleton components. This abstract topological model is not a mean curvature flow example. It shows that density upper semicontinuity and \ref{hyp:H2}, without H1 or an equivalent closedness input, do not imply the finite-component conclusion.
\end{exa}

\begin{exa}\label{example:topologist-sine}
The topologist's sine curve $\{(x, \sin(1/x)) : 0 < x \leq 1\} \cup (\{0\} \times [-1,1])$ is compact and connected but is not locally connected. Its only connected component is the whole space, which is open in itself. It therefore satisfies Hypothesis \ref{hypothesis:component-structure} while failing local connectedness, proving that component openness is strictly weaker than local connectedness. A uniform local-connectivity modulus requires the separate local-connectedness assumption used in Theorem \ref{theorem:uniform-component-structure}(iii).
\end{exa}

\begin{exa}\label{example:cylindrical-shrinker}
For the cylindrical shrinker $T^{(k)}$ of \eqref{equation:cylinder-Tk}, the singular set is the axis $\Sing(T^{(k)})=\mathbb R^k\times\{0\}$, which is connected and has exactly one component. Within the singular set, the quantitative strata are
\begin{equation}\label{equation:quant-strata-cylinder}
\mathcal S^j_{\eta,r}(T^{(k)})\cap\Sing(T^{(k)})=\emptyset\quad(j<k),
\qquad
\mathcal S^j_{\eta,r}(T^{(k)})\cap\Sing(T^{(k)})=\mathbb R^k\times\{0\}\quad(j\geq k),
\end{equation}
for sufficiently small $\eta$. Indeed, Proposition \ref{proposition:compatibility-strata} applies at every axis point $X\in\mathcal S_k^*$ and yields $X\in\mathcal S^k_{\eta,r}\setminus\mathcal S^{k-1}_{\eta,r}$ for all sufficiently small $r$ after $\eta$ is decreased if necessary. The nesting in \eqref{equation:quantitative-nesting} then yields the assertion for every $j\ge k$. For this exactly self-similar flow, parabolic invariance makes the small-scale membership condition equivalent to the same condition at every admissible scale. Exact scale invariance also explains the exclusion for $j<k$: parabolic dilation about an axis point leaves $T^{(k)}$ invariant and $D(T^{(k)})=k\ge j+1$; exact closeness to a $(j+1)$-self-similar model therefore excludes the point from $\mathcal S^j_{\eta,r}$. The compatibility proposition includes static and quasistatic models as well as cylindrical shrinkers. The restriction to $\Sing(T^{(k)})$ is essential: regular points at earlier times belong to the support of the flow and can satisfy additional quantitative-stratum memberships.
\end{exa}

\begin{exa}\label{example:neckpinch}
A neckpinch singularity in $\mathbb{R}^{n+1}$ has tangent flow $T^{(1)} = \mathbb{R} \times S^{n-1}$ for $n \geq 2$, hence a neckpinch point belongs to the stratum $\mathcal{S}_1^*$; for $n = 2$ this is the top stratum. At a non-degenerate neckpinch, \cite[Theorem 1.7]{SunXue2022} yields a past cylinder $B_{\delta} \times (-\delta^2, 0]$ about the point containing no other singular point, and the full space-time isolation follows from Proposition \ref{proposition:nondegenerate-isolation}; the stratum purity and the component structure of Hypotheses \ref{hypothesis:stratum-purity} and \ref{hypothesis:component-structure} are then trivially satisfied near the point. The stratum $\mathcal{S}_1^*$ may then consist of a single space-time point, whose $1$-dimensional Hausdorff measure vanishes. For a degenerate neckpinch, tangent-flow uniqueness yields cylindrical approximations at sufficiently small scales, while Hypotheses \ref{hyp:H1} and \ref{hyp:H2} require separate verification for the particular flow.
\end{exa}

\begin{exa}\label{example:multiple-neckpinches}
For a mean curvature flow starting from a hypersurface with several necks, each nondegenerate neckpinch is an isolated component of $\mathcal S_1^*$ by Proposition \ref{proposition:nondegenerate-isolation}. Under Hypotheses \ref{hyp:H1} and \ref{hyp:H2}, Theorem \ref{theorem:main-finiteness} yields finiteness of the total component count. Spherical singularities and neckpinches belong to $\mathcal S_0^*$ and $\mathcal S_1^*$, respectively, and their components are separated by Lemma \ref{lemma:uniform-positive-separation}.
\end{exa}

\begin{exa}\label{example:harmonic-maps}
For stationary harmonic maps $u: M \to N$, the singular set decomposes into strata according to the dimension of the symmetry group of the tangent map. The quantitative stratification was first developed in that setting by Cheeger and Naber \cite{CheegerNaber2013}, whose Theorem 2.10 states the quantitative-stratum estimate $\Vol(T_r(\mathcal S^k_{\eta,r})\cap B_1)\leq C r^{n-k-\eta}$, with constants depending on the structural parameters, and used such estimates for effective regularity. The exponent $n-k-\eta$ and the distinction between $\mathcal S^k$ and $\mathcal S^k_{\eta,r}$ are essential. The main difference in the present setting is the parabolic nature of the flow, which requires the parabolic quantitative stratification of Cheeger, Haslhofer and Naber \cite{CheegerHaslhoferNaber2013} and cylindrical tangent flows rather than homogeneous tangent maps.
\end{exa}

\begin{exa}\label{example:minimal-submanifolds}
For minimal submanifolds (or stationary varifolds) in $\mathbb{R}^{n+1}$, the stratification of the singular set is based on the dimension of the tangent cone. In that setting, the tangent cones are static cones rather than cylindrical shrinkers, and the separation of tangent cones relies on their symmetry groups. The mean curvature flow setting is subtler because tangent flows are dynamic objects, and the cylindrical assumption ensures the discreteness of the density values (Lemma \ref{lemma:stratification-gaussian-equivalence}) and the separation of tangent flows (Lemma \ref{lemma:separation-shrinkers}).
\end{exa}

\begin{exa}\label{example:marriage-ring}
The marriage-ring solution is a toroidal mean-convex flow that becomes extinct along a round circle. Every singular point on this circle is modeled on $\mathbb R\times S^{n-1}$, and the resulting cylindrical singular set is degenerate \cite[p.~5]{SunWangXue2025}. Huang and Jiang use the same example to illustrate sharpness of their curvature and singular-set estimates \cite[Remark 1.3]{HJ25}. In the present context, the circle is a smooth closed singular component: its only component is relatively open, every pair of its points is joined by a Lipschitz path within the component, and its points have a single cylindrical index. Thus this non-isolated degenerate example is compatible with the local purity and component-structure hypotheses, whose verification uses only the geometry of the circular component itself.
\end{exa}

\begin{exa}\label{example:quant-strata-neckpinch}
Consider a neckpinch singularity at $X_0 = (0, T_0)$ in $\mathbb{R}^{n+1}$ with tangent flow $T^{(1)} = \mathbb{R} \times S^{n-1}$. For a point $X \in \mathcal{S}_{1}^*$ near $X_0$ and every sufficiently small $\eta>0$, Proposition \ref{proposition:compatibility-strata} yields $X \in \mathcal{S}^{1}_{\eta,r}\setminus\mathcal S^0_{\eta,r}$ for all sufficiently small $r$. More precisely, the recovery formula in the proposition supplies the upper membership, while convergence of small-scale dilations to $T^{(1)}$ supplies a good scale with $D=1$ and hence excludes membership in $\mathcal S^0_{\eta,r}$. If the initial hypersurface has several nondegenerate neckpinches, each one determines a singleton component of $\mathcal S_1^*$. For a flow whose only singularities are spherical points and neckpinches, the absence of spherical singularities yields $S = \mathcal{S}_{1}^*$ and makes separation from higher-index strata vacuous; when spherical singularities coexist and \ref{hyp:H1} holds, Corollary \ref{corollary:lowest-stratum-finiteness} makes the spherical stratum finite; if both strata are nonempty, a positive separation constant can then be chosen using the smallest parabolic distance from a neck point to a spherical singularity.
\end{exa}

\begin{exa}\label{example:explicit-densities}
The closed form \eqref{equation:theta-k-simplified} yields, for the first values of $(n, k)$:
\begin{itemize}
\item $n = 2$: $\Theta_0 = 4/e \approx 1.4715$ (shrinking sphere $S^2$) and $\Theta_1 = \sqrt{2\pi/e} \approx 1.5203$ (shrinking cylinder $\mathbb{R} \times S^1$);
\item $n = 3$: $\Theta_0 = \frac{3\sqrt{6\pi}}{2e^{3/2}} \approx 1.4531$ and $\Theta_1 = 4/e \approx 1.4715$ and $\Theta_2 = \sqrt{2\pi/e} \approx 1.5203$;
\item The ratios satisfy $\Theta_{k+1}/\Theta_k>1$. For $m=n-k$, the exact ratio from \eqref{equation:ratio-simplified} is
\begin{equation*}
\begin{aligned}
R_k={}&\sqrt{2e}\,m^{-1/2}\left(\frac{m-1}{m}\right)^{(m-1)/2}\\
&\times\frac{\Gamma((m+1)/2)}{\Gamma(m/2)}.
\end{aligned}
\end{equation*}
\end{itemize}
The identity $\Theta_k(n) = \Theta_{k-1}(n-1)$ visible in these values reflects the product structure $\mathbb{R}^k \times S^{n-k}$: the entropy of a cylinder depends only on its spherical factor. In particular $\Theta_0(n) = \lambda(S^n)$, the entropy of the shrinking $n$-sphere.
\end{exa}

\appendix

\section{Automatic Verification of \ref{hyp:H1} and \ref{hyp:H2} for the Generic Class}\label{section:appendix-generic-verification}

We first verify \ref{hyp:H1} and \ref{hyp:H2} for any flow with only cylindrical singularities whose singular set is finite and consists of isolated points, and then apply this criterion to the generic class in Corollary \ref{corollary:generic-unconditional}. The finite-point conclusion itself is due to \cite{DanielsHolgateHershkovitsSzekelyhidi2026}.

\begin{lem}\label{lemma:isolated-finite-implies-hypotheses}
Let $M_t\subset\mathbb{R}^{n+1}$ be a mean curvature flow for $t\in[0,T)$ with only cylindrical singularities, with space-time singular set $S$ and strata $\mathcal{S}_0^*,\dots,\mathcal{S}_{n-1}^*$. Assume that $S$ is finite and that each of its points is isolated in $S$. Then \ref{hyp:H1} and \ref{hyp:H2} hold for this flow.
\end{lem}

\begin{proof}
Fix $k\in\{1,\dots,n-1\}$ and $X\in\mathcal{S}_k^*$. Since $X$ is isolated in $S$, there is $\rho>0$ with $S\cap\PB_\rho(X)=\{X\}$. For $j<k$ the stratum $\mathcal{S}_j^*$ is contained in $S$ and does not contain $X$, the strata being pairwise disjoint, hence $S\cap\PB_\rho(X)\cap\mathcal{S}_j^*=\emptyset$. This is \eqref{equation:stratum-purity}, and \ref{hyp:H1} holds.

For \ref{hyp:H2}, fix $k$. The set $\mathcal{S}_k^*$ is finite, and each of its connected components is a singleton $\{X\}$. Such a singleton is open in $\mathcal{S}_k^*$, which verifies component openness. For the additional path condition used in the time-slice results, the constant path at $X$ joins any two points of the component and is parabolic $\beta$-H\"older with constant $0$ for every $\beta\in(1/2,1]$. Thus \ref{hyp:H2} holds; constant paths also verify the additional condition used only in the time-slice results.
\end{proof}

\begin{prop}\label{proposition:generic-class-verification}
Let $M_t$ be obtained by the perturbation theorem of \cite{DanielsHolgateHershkovitsSzekelyhidi2026} from either a generic compact surface in $\mathbb R^3$ or a generic compact mean-convex hypersurface in higher dimensions. The perturbation of the initial condition is arbitrarily small in $C^2$, and the perturbed flow has only nondegenerate spherical and cylindrical singularities. Then the singular set of $M_t$ is finite and each of its points is isolated in space-time, and consequently the two hypotheses hold for $M_t$.
\end{prop}

\begin{proof}
The cited perturbation theorem yields finitely many singular points. Write them as $X_1,\dots,X_N$. If $N=0$, all conclusions are vacuous. If $N>0$, the minimum pairwise parabolic distance
\begin{equation*}
d=\min_{a\ne b}\dist_P(X_a,X_b)
\end{equation*}
is positive. For each $a$, the ball $\PB_{d/2}(X_a)$ contains no other singular point; hence $X_a$ is isolated in $S$. Thus the two assumptions of Lemma \ref{lemma:isolated-finite-implies-hypotheses}, finiteness and pointwise isolation, both hold. That lemma verifies \ref{hyp:H1} by the same isolating ball and \ref{hyp:H2} by the open singleton components; the additional path condition used in the time-slice results also holds by constant paths on the singleton components. Only the finite cardinality of $S$ enters this verification.
\end{proof}

\begin{rem}\label{remark:generic-verification-scope}
For the flows in Proposition \ref{proposition:generic-class-verification}, spherical singularities have density $\Theta_0$, the least admissible value, and belong to $\mathcal S_0^*$; nondegenerate cylindrical singularities belong to the corresponding higher stratum. The verification uses only the finite cardinality of the singular set.
\end{rem}

 \section{Alternative Proofs of the Stratum-Wise Finiteness}\label{section:appendix-alternative-proofs}

The appendix contains a supplementary proof of stratum confinement and two supplementary proofs of stratum-wise finiteness, based respectively on minimal-index exclusion, compact truncation with backward induction, and Blaschke selection.

\subsection{An Alternative Proof of Stratum Confinement}\label{subsection:confinement-alternative}

The confinement of Theorem \ref{theorem:stratum-confinement} also follows from a minimal-index argument using the closedness input of Corollary \ref{corollary:strata-clopen}.

\begin{proof}[Second proof of Theorem \ref{theorem:stratum-confinement}]
Let $C \subset S$ be a connected component. By Definition \ref{definition:stratified-singular-set}, the singular set decomposes as $S = \bigcup_{k=0}^{n-1} \mathcal{S}_k$ with the nesting $\mathcal{S}_k \subset \mathcal{S}_{k+1}$, since $\mathcal{S}_{k+1}$ contains all singularities whose tangent flows split off a Euclidean factor of dimension at most $k+1$, hence all of $\mathcal{S}_k$. Let
\begin{equation}\label{equation:k-min-definition}
k_{\min} = \min \{ k \in \{0, \dots, n-1\} \mid C \cap \mathcal{S}_k \neq \emptyset \}.
\end{equation}

\textit{Step 1: $C \cap \mathcal{S}_{k_{\min}}$ is open and closed in $C$.} By Corollary \ref{corollary:strata-clopen}, the set $\mathcal{S}_{k_{\min}}$ is open and closed in $S$. Indeed, the set $\mathcal{S}_{k_{\min}} = \{\Theta < \Theta_{k_{\min}+1}\}$ is open as the strict sublevel set of the upper semi-continuous density, and it is closed as the finite union $\bigcup_{j \leq k_{\min}} \mathcal{S}_j^*$ of closed strata (Theorem \ref{theorem:strata-closed}). Therefore $C \cap \mathcal{S}_{k_{\min}}$ is open and closed in the subspace $C$.

\textit{Step 2: $C \subset \mathcal{S}_{k_{\min}}$.} The intersection $C \cap \mathcal{S}_{k_{\min}}$ is nonempty by the choice \eqref{equation:k-min-definition}. Since $C$ is connected, its only nonempty open-and-closed subset is $C$ itself, and therefore $C \cap \mathcal{S}_{k_{\min}} = C$.

\textit{Step 3: Confinement to a single stratum.} By the minimality of $k_{\min}$, the intersection $C \cap \mathcal{S}_{k_{\min}-1}$ is empty, with the convention $\mathcal{S}_{-1} = \emptyset$. Since $\mathcal{S}_{k_{\min}}^* = \mathcal{S}_{k_{\min}} \setminus \mathcal{S}_{k_{\min}-1}$ by Definition \ref{definition:stratified-singular-set}, we conclude $C \subset \mathcal{S}_{k_{\min}}^*$.

\textit{Step 4: Components of $S$ and of the strata coincide.} A connected component of $S$ contained in $\mathcal{S}_k^*$ is a maximal connected subset of $\mathcal{S}_k^*$, hence a component of $\mathcal{S}_k^*$; conversely, a component of $\mathcal{S}_k^*$ is a connected subset of $S$, hence contained in a component of $S$, which by Steps 1--3 must be contained in $\mathcal{S}_k^*$, hence the two coincide.
\end{proof}

\begin{rem}\label{remark:two-proofs-confinement}
The two proofs of stratum confinement use the same two inputs in different orders: the proof in Section \ref{subsection:stratum-confinement} first observes that each stratum is open and closed, while the present proof localizes the minimal stratum index met by the component. The closedness of the strata (Theorem \ref{theorem:strata-closed}) is indispensable in both: upper semi-continuity of the density alone permits a downward jump along a convergent sequence within one connected set and therefore does not exclude accumulation of a lower stratum at a higher-stratum point (Remark \ref{remark:theta-upper-semicontinuity}).
\end{rem}

\subsection{An Alternative Proof of Finiteness for Intermediate Strata}\label{subsection:intermediate-alternative}

The finiteness for the intermediate strata (Corollary \ref{corollary:intermediate-stratum-finiteness}) also follows from compact truncation and backward induction on the stratum index. The accumulation inputs are the dimension obstruction of Lemma \ref{lemma:dimension-obstruction} for the lower strata and the higher-stratum separation of Lemma \ref{lemma:higher-stratum-separation} for the higher ones.

\begin{proof}[Second proof of Corollary \ref{corollary:intermediate-stratum-finiteness}]
We then proceed by backward induction on $k$, starting from $k = n-1$.

\textit{Base case $(k=n-1)$.} The top stratum is $\mathcal S_{n-1}^*=\{\Theta\ge\Theta_{n-1}\}$, hence it is closed by upper semicontinuity and compact in $S$. By Hypothesis \ref{hyp:H2}, every component is open. Lemma \ref{lemma:topological-increasing-cover} therefore proves the base case directly.

\textit{Inductive hypothesis.} Fix $k$ with $0 < k < n-1$ and assume that every stratum $\mathcal{S}_j^*$ with $j > k$ has finitely many connected components. Let
\begin{equation}\label{equation:higher-components-family}
\mathfrak{D} = \bigcup_{j=k+1}^{n-1} \{ D \mid D \text{ is a connected component of } \mathcal{S}_j^* \}.
\end{equation}
The inductive hypothesis makes $\mathfrak{D}$ a finite collection $\{D_1, \dots, D_q\}$ of compact connected subsets of $S$, and Theorem \ref{theorem:stratum-confinement} shows that each $D_p$ is also a connected component of $S$.

\textit{Step 1: Components meeting a higher stratum's neighborhood.} Fix $D_p \subset \mathcal{S}_j^*$ with $j > k$. By the higher-stratum separation (Lemma \ref{lemma:higher-stratum-separation}), every point $X \in D_p$ has a radius $r_X>0$ such that $\mathcal{S}_k^* \cap \PB_{r_X}(X) = \emptyset$. The balls $\PB_{r_X/4}(X)$ cover the compact set $D_p$; hence there is a finite subcover with centers $X_1,\dots,X_\ell$. Set
\begin{equation*}
\epsilon_p=\frac14\min\{r_{X_1},\dots,r_{X_\ell}\}>0.
\end{equation*}
We first claim that $\mathcal S_k^*\cap\mathcal{PT}_{\epsilon_p}(D_p)=\emptyset$. Otherwise, choose $Y$ in this intersection and $X\in D_p$ with $\dist_P(Y,X)<\epsilon_p$. Some covering ball yields $\dist_P(X,X_a)<r_{X_a}/4$. The triangle inequality therefore yields
\begin{equation*}
\dist_P(Y,X_a)<\epsilon_p+\frac{r_{X_a}}4
\leq\frac{r_{X_a}}4+\frac{r_{X_a}}4
=\frac{r_{X_a}}2<r_{X_a},
\end{equation*}
and hence $Y\in\PB_{r_{X_a}}(X_a)$, contradicting the choice of that ball. This proves the claim.

If $q>0$, define $\epsilon_0=\min_{1 \leq p \leq q} \epsilon_p > 0$. If $q=0$, there are no higher components and we set $\epsilon_0=1$; the union below is then empty. Since $\mathcal{PT}_{\epsilon_0}(D_p)\subset\mathcal{PT}_{\epsilon_p}(D_p)$ for every $p$, it follows that
\begin{equation}\label{equation:tube-exclusion}
\mathcal{S}_k^* \cap \bigcup_{p=1}^q \mathcal{PT}_{\epsilon_0}(D_p) = \emptyset.
\end{equation}

\textit{Step 2: The whole stratum is a compact truncated set.} If $\mathcal S_k^*$ is empty, it has no components and the inductive step is immediate. We therefore assume it is nonempty. By Theorem \ref{theorem:strata-closed}, the set $\mathcal{S}_k^*$ is closed in $S$. Moreover, the complement $S\setminus\mathcal S_k=\bigcup_{m=k+1}^{n-1}\mathcal S_m^*$ is a finite union of closed strata and is therefore closed. If this latter set is nonempty, the two disjoint closed subsets of the compact set $S$ are compact, and the continuous distance function attains a positive minimum on their product. We may then choose $\epsilon_*>0$ smaller than that minimum. If $S\setminus\mathcal S_k$ is empty, set $\epsilon_*=1$. In either case, we obtain
\begin{equation}\label{equation:stratum-separation-distance}
\operatorname{dist}_P(\mathcal{S}_k^*, S \setminus \mathcal{S}_k) > \epsilon_*,
\end{equation}
with the distance to the empty set understood as $+\infty$. Therefore $\mathcal{S}_k^* = K_{k,\epsilon}$ for every $\epsilon \leq \epsilon_*$, where $K_{k,\epsilon} = \mathcal{S}_k^* \setminus \mathcal{PT}_\epsilon(S \setminus \mathcal{S}_k)$ is the truncated stratum of Lemma \ref{lemma:stratum-compactness}. Indeed, a point removed from $\mathcal S_k^*$ by the truncation would lie at distance strictly less than $\epsilon\leq\epsilon_*$ from $S\setminus\mathcal S_k$, contrary to \eqref{equation:stratum-separation-distance}. For the induction, we note that \eqref{equation:tube-exclusion} is consistent with \eqref{equation:stratum-separation-distance}: after decreasing $\epsilon_0$ if necessary to ensure $\epsilon_0\leq\epsilon_*$, the tubes around the higher-stratum components are included in $\mathcal{PT}_{\epsilon_*}(S \setminus \mathcal{S}_k)$.

\textit{Step 3: Finiteness from compactness and component openness.} Step 2 yields $\mathcal{S}_k^* = K_{k,\epsilon_*}$, which is compact (also directly from Theorem \ref{theorem:strata-closed}), and Hypothesis \ref{hypothesis:component-structure} makes every component relatively open. A compact metric space with open components has finitely many connected components by Lemma \ref{lemma:topological-increasing-cover}: the components form a disjoint open cover, and compactness extracts a finite subcover. Hence $\mathcal{S}_k^*$ has finitely many connected components, completing the inductive step. Component openness from \ref{hyp:H2} is the essential topological input; a Lipschitz covering alone would not suffice for arbitrary subsets, as a Cantor set inside an interval demonstrates.
\end{proof}

\begin{rem}\label{remark:induction-vs-clopen}
The two proofs of finiteness for intermediate strata differ in where the compactness comes from: Proposition \ref{proposition:stratum-finiteness} uses the closedness of the whole stratum (Theorem \ref{theorem:strata-closed}) directly, while the present proof uses the compact truncated sets $K_{k,\epsilon}$ of Lemma \ref{lemma:stratum-compactness}. In the cylindrical setting, the clopen decomposition of Corollary \ref{corollary:strata-clopen} and compactness imply the positive separation \eqref{equation:stratum-separation-distance} between adjacent strata, hence the truncation $K_{k,\epsilon}$ already exhausts $\mathcal{S}_k^*$ at a fixed scale; the induction organizes this argument stratum by stratum, starting from the top.
\end{rem}

\subsection{A Third Proof via Hausdorff Limits}\label{subsection:third-proof-hausdorff}

The finiteness of connected components of each stratum can also be proved directly by contradiction through the Blaschke selection theorem. The argument combines the closedness of the strata supplied by Theorem \ref{theorem:strata-closed} with Blaschke selection and excludes the limit set stratum by stratum.

\begin{proof}[Third proof of Proposition \ref{proposition:stratum-finiteness}]
Fix $k \in \{0, \dots, n-1\}$ and suppose that $\mathcal{S}_k^*$ has infinitely many connected components $\{C_m\}_{m=1}^\infty$. Each $C_m$ is a connected component of $\mathcal{S}_k^*$, hence closed in $\mathcal{S}_k^*$; since $\mathcal{S}_k^*$ is closed in $S$ by Theorem \ref{theorem:strata-closed}, each $C_m$ is closed (hence compact) in $S$. Since $S$ is compact (Proposition \ref{proposition:singular-set-compactness}), the Blaschke selection theorem (Lemma \ref{lemma:blaschke-selection}) yields a subsequence, still denoted $\{C_m\}$, converging in the parabolic Hausdorff metric to a nonempty compact set $C_\infty \subset S$.

To reach the contradiction, we show that $C_\infty \cap \mathcal{S}_j^* = \emptyset$ for every $j \in \{0, \dots, n-1\}$, which contradicts $C_\infty \subset S = \bigsqcup_j \mathcal{S}_j^*$.

\textit{Case 1: $j = k$.} Suppose $X \in C_\infty \cap \mathcal{S}_k^*$, and let $C$ be the connected component of $\mathcal S_k^*$ containing $X$. By Hypothesis \ref{hypothesis:component-structure}, the component $C$ is open in $\mathcal S_k^*$. Write $C = \mathcal{S}_k^* \cap W$ with $W$ open in the ambient space. Since $X \in C_\infty$ and $C_m \to C_\infty$ in Hausdorff distance, for sufficiently large $m$ there exists $Y_m \in C_m \cap W$; then $Y_m \in C_m \subset \mathcal{S}_k^*$, and hence $Y_m \in C$. Thus the distinct components $C_m$ and $C$ intersect, which forces $C_m=C$ for all sufficiently large $m$. This contradicts the choice of infinitely many distinct components. Hence $C_\infty \cap \mathcal{S}_k^* = \emptyset$.

\textit{Case 2: $j > k$.} Suppose $X \in C_\infty \cap \mathcal{S}_j^*$ for some $j > k$. Since $C_m \to C_\infty$, there exist $Y_m \in C_m$ with $Y_m \to X$, and $Y_m \in \mathcal{S}_k^*$. By Lemma \ref{lemma:higher-stratum-separation}, the point $X$ has a neighborhood disjoint from $\mathcal{S}_k^*$, contradicting $Y_m \to X$ with $Y_m \in \mathcal{S}_k^*$. Hence $C_\infty \cap \mathcal{S}_j^* = \emptyset$ for $j > k$.

\textit{Case 3: $j < k$.} Suppose $X \in C_\infty \cap \mathcal{S}_j^*$ for some $j < k$. By the dimension obstruction (Lemma \ref{lemma:dimension-obstruction}), there exists $r_X > 0$ with $\mathcal{S}_k^* \cap \PB_{r_X}(X) = \emptyset$. Since $C_m \to C_\infty$ and $X \in C_\infty$, for sufficiently large $m$ there exists $Y_m \in C_m \cap \PB_{r_X/2}(X)$, and $Y_m \in C_m \subset \mathcal{S}_k^*$, contradicting $\mathcal{S}_k^* \cap \PB_{r_X}(X) = \emptyset$. Hence $C_\infty \cap \mathcal{S}_j^* = \emptyset$ for $j < k$.

Cases 1--3 show that $C_\infty \cap \mathcal{S}_j^* = \emptyset$ for all $j$, hence $C_\infty = \emptyset$, contradicting that the Blaschke limit is nonempty. Therefore $\mathcal{S}_k^*$ has finitely many connected components.
\end{proof}

\begin{rem}\label{remark:third-proof-input}
The third proof uses the three mechanisms separately: component openness handles the same stratum, the separation property (through Lemma \ref{lemma:higher-stratum-separation}) handles higher strata, and the dimension obstruction handles lower strata. The compactness of the components entering the Blaschke selection is supplied by Theorem \ref{theorem:strata-closed}.
\end{rem}

\section*{Declaration of Generative AI and AI-Assisted Technologies in the Writing Process}
By June 2025, the author had completed most of the initial draft of this paper without using generative AI or AI-assisted technologies. The research was developed through continuing discussions between the author and his students. No generative AI or AI-assisted technologies were used at any stage of the research or manuscript preparation before September 2026. The author began using Kimi 3.1 pro and Doubao (ByteDance) in September 2026 to assist with the further development of the manuscript, attempting to construct many examples and counterexamples and repeatedly assess the plausibility of Hypotheses H1–H2. These examples were used to examine the scope of the hypotheses. The complete research idea and mathematical approach were conceived by the author. These technologies were also used for language polishing and assistance with the organization of the paper. The author reviewed and edited all AI-assisted output and takes full responsibility for the content of this publication. All scientific contributions of this work are solely attributable to the author.

\section*{Acknowledgments}
The author thanks his master's student Ziyi Zhou for participating in discussions during the development of this work. This research was supported in part by the National Natural Science Foundation of China (NSFC) (Grant No. 12461007) and by the Key Project of Jiangxi Provincial Natural Science Foundation (Grant No. 20252BAC250003). It was also supported by the Project of Jiangxi Provincial Natural Science Foundation (Grant No. 20262BAC240205).

\section*{Data availability}
Data sharing is not applicable to this article as no datasets were generated or analysed during the current study.

\end{document}